\documentclass[11pt,a4paper,reqno]{amsart}
\usepackage[T1]{fontenc}
\usepackage{lmodern,amsmath,amssymb,amsthm,mathtools,mathrsfs}
\usepackage[hmargin=24mm,vmargin=20mm,nohead,footskip=8mm]{geometry}
\usepackage{enumitem,microtype}
\usepackage{xcolor}
\usepackage[hypertexnames=false,colorlinks=true,linkcolor=blue,citecolor=blue,urlcolor=blue]{hyperref}

\makeatletter
\renewcommand{\subsection}{\@startsection{subsection}{2}{\z@}
    {.7\linespacing\@plus.3\linespacing}{.3\linespacing}
    {\normalfont\bfseries}}
\makeatother
\numberwithin{equation}{section}

\theoremstyle{plain}
\newtheorem{theorem}{Theorem}[section]
\newtheorem{proposition}[theorem]{Proposition}
\newtheorem{lemma}[theorem]{Lemma}
\newtheorem{corollary}[theorem]{Corollary}

\theoremstyle{remark}
\newtheorem*{remark}{Remark}

\setlist[enumerate,1]{label=\textup{(\roman*)},leftmargin=2.3em}
\allowdisplaybreaks[2]
\hypersetup{pdftitle={Global classification and asymptotics for the CR Yamabe equation with an isolated singularity}}

\newcommand{\R}{\mathbb R}
\newcommand{\C}{\mathbb C}
\newcommand{\HH}{\mathbb H}
\newcommand{\B}{\mathbb B}
\newcommand{\sph}{\mathbb S}
\newcommand{\cL}{\mathcal L}
\newcommand{\cD}{\mathcal D}
\newcommand{\cK}{\mathcal K}
\newcommand{\cA}{\mathcal A}
\newcommand{\ip}[2]{\langle #1,#2\rangle}
\newcommand{\dd}{\,\mathrm{d}}
\renewcommand{\Re}{\operatorname{Re}}
\renewcommand{\Im}{\operatorname{Im}}

\newcommand{\ud}{\mathrm{d}}

\title[Isolated singularities for the CR Yamabe equation]{Global classification and asymptotics for the\\
    CR Yamabe equation with an isolated singularity}
\author{Yuxuan Liao}
\author{Ning Zhou}
\thanks{N. Zhou is partially supported by NSFC grant~12601198.}
\hypersetup{pdfauthor={Yuxuan Liao and Ning Zhou}}
\date{}

\begin{document}

    \begin{abstract}
        We classify all positive solutions of the CR Yamabe equation on $\mathbb H^n\setminus\{0\}$ for $n\ge1$. Every global singular solution is $U(n)$-invariant and uniquely determined up to dilation by its Pohozaev invariant. Besides a unique homogeneous solution, we obtain a one-parameter family of periodic Fowler profiles. Near a nonremovable isolated singularity, every positive solution is asymptotic to a unique global singular solution with relative error $O(\rho^\beta)$ for some $\beta>0$. We prove symmetry by constructing a nonlinear extension to the complex unit ball with plurisubharmonic logarithm and decomposing the quadratic form for its derivatives into two squares and a nonnegative curvature term.
    \end{abstract}

    \maketitle
    \pagestyle{plain}
    \thispagestyle{plain}

    \section{Introduction}

    We study positive $C^2$ solutions of the critical CR Yamabe equation
    \begin{equation}\label{eq:cr-yamabe}
        -\Delta_{\HH} u=4n^2u^p,\quad p=\frac{Q+2}{Q-2}=1+\frac{2}{n},
    \end{equation}
    on the Heisenberg group $\HH^n=\C^n\times\R$ of homogeneous dimension $Q=2n+2$, $n\ge1$. The sub-Laplacian $\Delta_{\HH}$ is the sum of squares of the horizontal vector fields defined in Section~\ref{sec:cayley}, where we also recall the geometric interpretation of \eqref{eq:cr-yamabe} in terms of the Tanaka--Webster scalar curvature. The Kor\'anyi gauge, group dilations and critical rescalings are defined by
    \begin{equation}\label{eq:scalings}
        \rho(z,t)=(|z|^4+t^2)^{1/4},\quad
        \delta_r(z,t)=(rz,r^2t),\quad
        u_r(\xi)=r^n u(\delta_r\xi)\quad\text{for }r>0.
    \end{equation}
    We write $B_r=\{\rho<r\}$ and $\Sigma=\partial B_1$. An isolated singularity is \emph{removable} if $u$ extends across it as a smooth positive solution. We call a solution on $\HH^n\setminus\{0\}$ a \emph{global solution} and, if the singularity at $0$ is nonremovable, a \emph{global singular solution}.

    For the Euclidean Yamabe equation, Caffarelli, Gidas and Spruck \cite{CGS89} proved radial symmetry of global singular solutions and asymptotic radial symmetry near an isolated singularity. In the radial case the equation reduces to the autonomous ordinary differential equation studied by Fowler \cite{Fowler31}. Korevaar, Mazzeo, Pacard and Schoen \cite{KMPS99} subsequently proved convergence to a Fowler solution at a power rate. Related asymptotic results were obtained by Jin and Xiong \cite{refJXisolated} for higher-order conformally invariant equations and by Yang \cite{ref19} for the critical $p$-Laplace equation.

    On $\HH^n$, Jerison and Lee \cite{JL88} classified the positive entire solutions of finite energy. The finite-energy assumption was removed by Catino, Li, Monticelli
    and Roncoroni \cite{CLMR23} for $n=1$ and, independently, by
    Jungang Li \cite{Li26} and Li, Liu and Ma
    \cite[Corollary~1.3]{LLM26} for $n\ge2$.
    We give an alternative proof in Appendix~\ref{app:entire}. Thus every positive entire solution of \eqref{eq:cr-yamabe} is a Jerison--Lee bubble of the form
    \begin{equation}\label{eq:jl-bubbles}
        u_{\lambda,\eta}(\xi)
        =\lambda^{-n}u_{1,0}\left(\delta_{1/\lambda}(\eta^{-1}\circ\xi)\right)
        =\left[\frac{\lambda^2}{(\lambda^2+|\widetilde z|^2)^2+\widetilde t^{\,2}}\right]^{n/2},
    \end{equation}
    where $\lambda>0$, $\eta\in\HH^n$ and $(\widetilde z,\widetilde t)=\eta^{-1}\circ\xi$. The bubble $u_{\lambda,\eta}$ attains its maximum only at $\eta$ and is $U(n)$-invariant if and only if $\eta$ lies on the vertical axis.

    On $\HH^n\setminus\{0\}$, Afeltra \cite{Afeltra20,Afeltra26} constructed global singular solutions satisfying $u_r=u$ for some $r>1$ and studied local bifurcation from a homogeneous singular solution. It is natural to ask whether every global singular solution has this dilation symmetry and whether its Pohozaev invariant determines it up to dilation.

    To establish the sharp upper bound near a singularity, one must rule out concentration on scales much smaller than the distance to the singularity. A further difficulty arises in moving planes in the $t$ direction. Ordinary reflection across $t=\lambda$ fails to preserve $\Delta_{\HH}$, while the Heisenberg reflection does not fix the plane pointwise. Even under $U(n)$-invariance, the reduced equation in $|z|$ and $t$ is a degenerate elliptic equation in two variables, and Fowler's ordinary differential equation analysis no longer applies directly.

    We classify all positive solutions of \eqref{eq:cr-yamabe} on $\HH^n\setminus\{0\}$ and determine the asymptotic behavior of positive solutions in a punctured ball, without assuming symmetry, integrability or a priori growth bounds.

    \begin{theorem}\label{thm:growth}
        Suppose that $u$ solves \eqref{eq:cr-yamabe} in $B_R\setminus\{0\}$. Then either the singularity at $0$ is removable, or there exists a constant $C\ge1$ such that
        \begin{equation}\label{eq:two-sided}
            C^{-1}\le \rho(\xi)^n u(\xi)\le C
            \quad\text{for all sufficiently small }\rho(\xi)>0.
        \end{equation}
    \end{theorem}

    In particular, the singularity at $0$ is removable if and only if $\liminf_{\xi\to0}\rho(\xi)^n u(\xi)=0$, or equivalently if $u\in L^{p+1}(B_\varepsilon)$ for some $0<\varepsilon<R$. Indeed, in the nonremovable case \eqref{eq:two-sided} and $n(p+1)=Q$ imply that the integral of $u^{p+1}$ diverges logarithmically at $0$. For global singular solutions, \eqref{eq:two-sided} holds throughout $\HH^n\setminus\{0\}$ by Corollary~\ref{cor:two-ends}.

    In concurrent work, Xu and Yang \cite[Theorem~1.1 and Corollary~1.1]{XY26} obtained both bounds, using two successive normalizations and the Pohozaev flux to prove the upper bound. We give an independent proof in Section~\ref{sec:entire}.

    \begin{theorem}\label{thm:global-symmetry}
        Every global singular solution $u$ of \eqref{eq:cr-yamabe} satisfies
        \begin{equation}\label{eq:unitary}
            u(Az,t)=u(z,t)\quad\text{for all }A\in U(n).
        \end{equation}
        Moreover, $u(z,-t)=u(z,t)$ and $u_t(z,t)<0$ whenever $t>0$.
    \end{theorem}

    \begin{remark}
Prajapat and Varghese \cite[Theorem~1.11, (1.17) and (1.42)]{PV25}
stated cylindrical symmetry and evenness in $t$ under two growth
assumptions, both of which follow from Corollary~\ref{cor:two-ends}.
There appears to be a gap in their moving-plane argument.
Although the reflection $(z,t)\mapsto(\bar z,2\lambda-t)$
preserves $\Delta_{\HH}$, it does not fix the plane
$t=\lambda$ pointwise.
The boundary comparison thus presupposes the identity
$u(\bar z,\lambda)=u(z,\lambda)$, which has yet to be proved.
    \end{remark}

    When $S_0\subset\HH^n$ is finite with at least one nonremovable singularity, a universal upper bound and partial unitary symmetry for solutions on $\HH^n\setminus S_0$ follow from Propositions~\ref{prop:finite-bound} and~\ref{prop:symmetry}, respectively.

    With $I=(-\pi/2,\pi/2)$, the cylindrical profile $v$ of a $U(n)$-invariant function $u$ is defined by
    \begin{equation*}
    (|z|^2,t)=e^x(\cos\theta,\sin\theta),\quad
    x=2\log\rho,\quad v(x,\theta)=\rho^n u(z,t),
    \end{equation*}
    where $\theta=\pm\pi/2$ correspond to the two halves of the punctured vertical axis $\{z=0\}$ and dilation by $r>0$ translates $x$ by $2\log r$. A positive solution $v\in C^\infty(\R\times\overline I)$ of \eqref{eq:cylinder} that is either stationary or nonconstant and periodic in $x$ will be called a \emph{Fowler profile}, and its lift $u=\rho^{-n}v$ a \emph{Fowler solution}.

    For any solution $u$ of \eqref{eq:cr-yamabe} on an annulus, the normalized Pohozaev invariant $\mathscr H(u)$ defined in \eqref{eq:energy-full} is independent of the radius by \eqref{eq:pohozaev-flux} and coincides for $U(n)$-invariant solutions with the Hamiltonian $H(v)$ in \eqref{eq:hamiltonian}; we denote by $V\in C^\infty(\overline I)$ the unique positive stationary solution of \eqref{eq:cylinder} and put $H_c=H(V)<0$ (Proposition~\ref{lem:stationary}).

    \begin{theorem}\label{thm:classification}
        The range of $\mathscr H$ on the global solutions of \eqref{eq:cr-yamabe} is $[H_c,0]$. For each $E$ in this interval, the solutions of energy $E$ are precisely
        \begin{equation*}
        u(z,t)=
        \begin{cases}
            \rho^{-n}V(\theta), & E=H_c,\\[2pt]
            \rho^{-n}v_E(x+\alpha,\theta),\quad \alpha\in\R/T(E)\mathbb Z,
            & H_c<E<0,\\[2pt]
            u_{\lambda,\eta}(z,t),\quad \lambda>0,\ \eta\in\HH^n, & E=0.
        \end{cases}
        \end{equation*}
        For $H_c<E<0$, $v_E$ is the unique nonstationary Fowler profile of energy $E$ for which $v_E(\cdot,0)$ attains its maximum at $x=0$. Its least period is $T(E)$, and the phase $\alpha$ is unique modulo $T(E)$. For every $\theta\in\overline I$,
        \begin{equation*}
        v_E(-x,\theta)=v_E(x,\theta)\quad\text{for }x\in\R,\quad
        \partial_xv_E(x,\theta)<0\quad\text{for }0<x<T(E)/2.
        \end{equation*}
        For every integer $k\ge0$, the map
        \begin{equation}\label{eq:centered-analytic}
            E\longmapsto \left(T(E),U_E\right),\quad
            U_E(\tau,\theta)=v_E\left(\frac{T(E)}{2\pi}\tau,\theta\right),
        \end{equation}
        is real analytic from $(H_c,0)$ into $\R\times C^k\left((\R/2\pi\mathbb Z)\times\overline I\right)$.
    \end{theorem}

    Consequently, two global singular solutions differ by a critical dilation if and only if they share the same Pohozaev invariant, and $\mathscr H(u)=0$ characterizes removability at $0$ among all global solutions.

    Let $A_v(x)=\int_I m(\theta)v(x,\theta)\dd\theta$ with $m(\theta)=(\cos\theta)^n$, as in \eqref{eq:angular-mean}. By Proposition~\ref{prop:extremal-means}, both $\max A_{v_E}$ and $\min A_{v_E}$ are global real-analytic parameters for the centered periodic family, the former strictly increasing and the latter strictly decreasing with $E$.

    Let $-\nu_c^2$ be the lowest eigenvalue of the linearized angular operator $\mathscr A_V$ in \eqref{eq:angular-linearization}, with $\nu_c>0$ as in Lemma~\ref{lem:stationary-spectrum}. As $E\downarrow H_c$, $U_E\to V$ smoothly and $T(E)\to2\pi/\nu_c$. At the other endpoint, as $E\uparrow0$, the period tends to infinity and $v_E$ converges locally to the profile $v_0$ of the bubble $u_{1,0}$. More precisely, by Propositions~\ref{prop:extremal-means} and~\ref{prop:period-law},
    \begin{equation}\label{eq:endpoint-zero}
        \begin{gathered}
            v_E(x,\theta)\to v_0(x,\theta)=\left[2(\cosh x+\cos\theta)\right]^{-n/2}
            \quad\text{in }C^\infty_\mathrm{loc}(\R\times\overline I),\\
            \lim_{E\uparrow0}(-E)e^{nT(E)/2}=\frac{n^2}{2}\int_I m(\theta)\dd\theta.
        \end{gathered}
    \end{equation}

    All rescaling limits at a nonremovable singularity share the same Pohozaev invariant and therefore lie in a single dilation orbit by Theorem~\ref{thm:classification}, leaving the asymptotic phase to be fixed in the periodic case.

    \begin{theorem}\label{thm:local}
        Let $u$ solve \eqref{eq:cr-yamabe} in $B_R\setminus\{0\}$ and suppose that the singularity at $0$ is nonremovable. Then $E=\mathscr H(u)\in[H_c,0)$, and there exists a unique global singular solution $u_\infty$ such that $u(\xi)/u_\infty(\xi)\to1$ as $\xi\to0$. Moreover, $\mathscr H(u_\infty)=E$ and there exists $\beta>0$ such that
        \begin{equation}\label{eq:local-asymptotic}
            u(\xi)=u_\infty(\xi)\left(1+O(\rho(\xi)^\beta)\right)
            \quad\text{as }\xi\to0,
        \end{equation}
        and, for every compact $K\Subset\HH^n\setminus\{0\}$ and every integer $k\ge0$,
        \begin{equation}\label{eq:rate}
            \left\|r^n(u-u_\infty)\circ\delta_r\right\|_{C^k(K)}
            \le C_kr^\beta\quad\text{as }r\downarrow0,
        \end{equation}
        where $C_k$ depends only on $u,\beta,K$ and $k$. If $E>H_c$, the phase of $u_\infty$ is uniquely determined modulo $T(E)$.
    \end{theorem}

    The example obtained by Kelvin inversion at the end of Section~\ref{sec:local} shows that in general $\beta$ cannot exceed $1$.

    The proof of Theorem~\ref{thm:local} uses the classification of slowly growing Jacobi fields along Fowler solutions. A \emph{Jacobi field} at a global solution $u$ is a smooth real-valued solution of
    \begin{equation*}
    \left(-\Delta_{\HH}-4n^2p\,u^{p-1}\right)h=0
    \quad\text{in }\HH^n\setminus\{0\}.
    \end{equation*}
    Let $\phi_c$ be the positive first eigenfunction of $\mathscr A_V$, normalized by
    \begin{equation*}
        \mathscr A_V\phi_c=-\nu_c^2\phi_c,\quad
        \|\phi_c\|_{L^2(I,m\dd\theta)}=1.
    \end{equation*}

    \begin{theorem}\label{thm:linearized}
        Let $u=\rho^{-n}P(x,\theta)$ be a Fowler solution. Every Jacobi field $h$ at $u$ satisfying
        \begin{equation*}
        \rho^n|h|\le C(1+|x|)^d\quad\text{in }\HH^n\setminus\{0\}
        \end{equation*}
        for some $C,d>0$ is $U(n)$-invariant and even in $t$. The rescaled Jacobi fields $\rho^n h$ form the two-dimensional space
        \begin{equation*}
        \left\{\rho^n h\right\}=
        \begin{cases}
            \operatorname{span}\left\{\phi_c(\theta)\cos(\nu_c x),\,\phi_c(\theta)\sin(\nu_c x)\right\}, & P=V,\\[3pt]
            \operatorname{span}\left\{P_x,\,(\partial_E v_E)(\cdot+\alpha,\cdot)\right\}, & P=v_E(\cdot+\alpha,\cdot),
        \end{cases}
        \end{equation*}
        where $H_c<E<0$ and $\partial_E v_E$ is taken at fixed $(x,\theta)$. The same conclusion holds under the weaker bound $\rho^n|h|\le Ce^{\sigma|x|}$ for $0<\sigma<\sigma_P$, where $\sigma_P$ is defined in \eqref{eq:sigma-P}. For $U(n)$-invariant fields one may take $\sigma_P=1$.
    \end{theorem}

    \subsection*{Outline of the proof}

    In Section~\ref{sec:extension} we construct a nonlinear extension to the complex unit ball whose logarithm is plurisubharmonic and derive a quadratic identity for its derivatives. Combining this identity with the growth estimates of Section~\ref{sec:entire}, we prove $U(n)$-invariance in Section~\ref{sec:profiles}. Symmetry and strict monotonicity in $t$ then follow by the method of moving spheres.

    In Sections~\ref{sec:sections}--\ref{sec:local} we adapt the method developed by Jin, Liao and Xiong \cite{JLX26a} for the boundary Yamabe equation. Using a spectral gap and a weighted energy estimate, we show that the angular mean and its derivative at a single section determine the profile. This uniqueness property allows us to parametrize the profiles, up to translation, by their Hamiltonian. Finally, we use the classification of slowly growing Jacobi fields to prove convergence to a single translate near the singularity.

    \section{Preliminaries}\label{sec:extension}

    Let $S_0\subset\HH^n$ be a finite, possibly empty set and $\kappa>0$. For each positive solution of $-\Delta_{\HH}u=\kappa u^p$ on $\HH^n\setminus S_0$, we construct an extension to the complex unit ball, or equivalently to the Siegel domain, whose logarithm is plurisubharmonic. We then derive a factorization of the quadratic form associated with the complex derivatives of the extension. Throughout the paper, $C$ and $c$ denote positive constants that may vary from line to line.

    \subsection{The sub-Laplacian and the Cayley transform}\label{sec:cayley}

    On $\HH^n=\C^n\times\R$ with coordinates $z=(z_1,\dots,z_n)\in\C^n$, $z_j=x_j+iy_j$, and $t\in\R$, we use the group law
    \begin{equation*} (z,t)\circ(w,\tau)=\left(z+w,\,t+\tau+2\operatorname{Im}(z\cdot\overline w)\right),
    \quad z\cdot\overline w=\sum_{j=1}^n z_j\overline w_j.
    \end{equation*}
    The left-invariant horizontal vector fields are
    \begin{equation*}
    X_j=\partial_{x_j}+2y_j\partial_t,\quad
    Y_j=\partial_{y_j}-2x_j\partial_t,\quad 1\le j\le n.
    \end{equation*}
    We use the horizontal gradient and sub-Laplacian
    \begin{equation*}
    \nabla_H=(D_1,\dots,D_{2n})=(X_1,Y_1,\dots,X_n,Y_n),\quad
    \Delta_{\HH}=\sum_{j=1}^n(X_j^2+Y_j^2)=\sum_{i=1}^{2n}D_i^2.
    \end{equation*}
    Up to a dimensional constant, \eqref{eq:cr-yamabe} prescribes constant positive Tanaka--Webster scalar curvature for the conformal contact form $u^{2/n}\Theta_0$, where $\Theta_0=\ud t+2\sum_{j=1}^n(x_j\dd y_j-y_j\dd x_j)$.

    We equip $\HH^n$ with Lebesgue measure $\ud\xi=\ud x\dd y\dd t$ and the left-invariant Kor\'anyi metric \cite{Cygan81}
    \begin{equation*}
    d_H(\xi,\eta)=\rho(\xi^{-1}\circ\eta),\quad
    B_r(\eta)=\{\xi\in\HH^n:d_H(\xi,\eta)<r\}.
    \end{equation*}
    The gauge satisfies $|\nabla_H\rho|=|z|/\rho$ on $\HH^n\setminus\{0\}$.

    \begin{lemma}\label{lem:interior-reg}
        Let $K_0\subset\HH^n$ be open. Every positive $w\in C(K_0)$ satisfying $-\Delta_{\HH}w=\kappa w^p$ in $\mathscr D'(K_0)$ with $\kappa\ge0$ belongs to $C^\infty(K_0)$. Moreover, if $K\Subset K_0$ are connected open sets and $0<w\le M$ in $K_0$, then for every integer $k\ge0$,
        \begin{equation}\label{eq:annular-estimates}
            \|w\|_{C^k(K)}\le C_k\inf_K w,
        \end{equation}
        where $C_k$ depends only on $n,k,K,K_0$ and an upper bound for $\kappa M^{p-1}$.

        For the linear equation, let $b\in C^\infty(K_0)$ and let $h\in C^2(K_0)$ satisfy $-\Delta_{\HH}h=bh$ in $K_0$. Then $h\in C^\infty(K_0)$ and
        \begin{equation}\label{eq:linear-annulus}
            \|h\|_{C^k(K)}\le C_k\|h\|_{L^2(K_0)},
        \end{equation}
        uniformly for $b$ in bounded subsets of $C^\infty_{\mathrm{loc}}(K_0)$.

    \end{lemma}
    \begin{proof}
        Fix $q>Q$. As $w^p$ is locally bounded, it follows from the subelliptic estimate of Rothschild and Stein \cite[Theorem~16(d)]{RS76} that $w\in S^{2,q}_{\mathrm{loc}}(K_0)$. Since $w$ is bounded away from zero on compact subsets, we may iterate this estimate, using the chain rule and Sobolev embedding, to conclude that $w\in C^\infty(K_0)$.

        To obtain \eqref{eq:annular-estimates}, fix a connected neighborhood $U\Subset K_0$ of $\overline K$ and write $-\Delta_{\HH}w=bw$ with $b=\kappa w^{p-1}$. By homogeneity, for all sufficiently small $r$,
        \begin{equation*}
        \sup_{\xi\in U}\int_{B_r(\xi)}
        \frac{|b(\eta)|}{d_H(\xi,\eta)^{Q-2}}\dd\eta
        \le \kappa M^{p-1}\int_{B_r}\rho^{2-Q}\dd\xi
        =C_n\kappa M^{p-1}r^2.
        \end{equation*}
        In view of this uniform Kato bound, we may apply the Harnack inequality \cite[Theorem~1.1]{CGL93} along a finite chain of balls in $K_0$ to obtain $\sup_U w\le C\inf_U w$. Thus $f=w/\inf_K w$ satisfies on $U$
        \begin{equation*}
        C^{-1}\le f\le C,\quad
        -\Delta_{\HH} f=\lambda f^p,\quad
        \lambda=\kappa(\inf_K w)^{p-1}\le\kappa M^{p-1}.
        \end{equation*}
        Smoothness of $t^p$ on $[C^{-1},C]$ and the same iteration in the Folland--Stein spaces $S^{m,q}$ with $q>Q$ then imply that $\|f\|_{C^k(K)}\le C_k$, proving \eqref{eq:annular-estimates}.

        For $-\Delta_{\HH}h=bh$, we iterate \cite[Theorem~16(d)]{RS76} with $q=2$ on nested subdomains to bound each interior $S^{m,2}$ norm of $h$ by $C_m\|h\|_{L^2(K_0)}$, uniformly for $b$ in bounded subsets of $C^\infty_{\mathrm{loc}}(K_0)$. By the formulas for $X_j,Y_j$ and the identity $\partial_t=-\frac14[X_1,Y_1]$, every Euclidean derivative of order $m$ is a linear combination, with smooth coefficients, of horizontal derivatives of order at most $2m$. Taking an integer $m>k+(2n+1)/2$ and applying Sobolev embedding on $K\Subset U\Subset K_0$, we obtain
        \begin{equation*}
        \|h\|_{C^k(K)}\le C_k\|h\|_{W^{m,2}(U)}
        \le C_k\|h\|_{S^{2m,2}(U)}\le C_k\|h\|_{L^2(K_0)} .\qedhere
        \end{equation*}
    \end{proof}

    \noindent\emph{The operator on the ball.}\enspace
    Let $\B\subset\C^{n+1}$ be the unit ball and $\sph=\partial\B$. For $Z=(Z',Z_{n+1})\in\C^{n+1}$, write $\ip{Z}{W}=\sum_{i=1}^{n+1} Z_i\overline{W_i}$ and $\partial_i=\frac12(\partial_{\Re Z_i}-i\partial_{\Im Z_i})$.

    For $Z\in\B$, set
    \begin{equation*}
    \tau(Z)=1-|Z|^2,\quad M_{ij}=\delta_{ij}-Z_i\bar Z_j,\quad
    \cD f=\sum_{i,j=1}^{n+1} M_{ij} f_{i\bar j}.
    \end{equation*}
    In view of $MZ=\tau Z$ and $M|_{Z^\perp}=\operatorname{Id}$, $M$ projects onto the complex tangent space at each point of $\sph$. With $\mathcal E=\sum_{i=1}^{n+1}Z_i\partial_i$ denoting the holomorphic Euler field, define for $b\in\R$
    \begin{equation*}
    \cL_b=(\mathcal E+b)(\overline{\mathcal E}+b)-\sum_{i=1}^{n+1}\partial_i\partial_{\bar i}
    =-\cD+b(\mathcal E+\overline{\mathcal E})+b^2.
    \end{equation*}
    Commuting $\partial_i\partial_{\bar j}$ through $\cL_b$ raises $b$ by one as in \eqref{eq:ball-commutators} below; writing $\mathcal T=i(\mathcal E-\overline{\mathcal E})$ for the generator of Hopf rotations and substituting $2\mathcal E=R\partial_R-i\mathcal T$ together with $4\sum_{i=1}^{n+1}\partial_i\partial_{\bar i}=\Delta_{\R^{2n+2}}$, it follows that
    \begin{equation}\label{polar}
        \cL_b=-\frac{1-R^2}{4}\partial_{RR}
        +\Big[\Big(b+\frac14\Big)R-\frac{2n+1}{4R}\Big]\partial_R
        -\frac{1}{4R^2}\Delta_{\sph}+\frac14\mathcal T^2+b^2.
    \end{equation}
    At $R=1$, the radial part reduces to $(b-n/2)\partial_R$. On $\sph$, the CR Yamabe operator $\cA=\cL_{n/2}|_\sph$ and the horizontal gradient are given by
    \begin{equation*}
    \cA=-\frac14(\Delta_{\sph}-\mathcal T^2)+\frac{n^2}{4},\quad \nabla_H f=\nabla_\sph f-(\mathcal Tf)\mathcal T.
    \end{equation*}

    In the Siegel domain
    \begin{equation*}
    \Omega=\{(z,w)\in\C^n\times\C:\Re w>|z|^2\},\quad w=|z|^2+s-it,\quad s>0,
    \end{equation*}
    we use coordinates $(z,t,s)$. At $s=0$ the map $(z,t)\mapsto(z,|z|^2-it)$ identifies $\HH^n$ with $\partial\Omega$. The Cayley transform $\mathscr C:\Omega\to\B$ satisfies
    \begin{equation*}
    \mathscr C(z,w)
    =\Big(\frac{2z}{1+w},\frac{1-w}{1+w}\Big),\quad \Lambda=\frac{2}{|1+w|},\quad
    \tau\circ\mathscr C
    =1-|\mathscr C(z,w)|^2
    =\Lambda^2 s.
    \end{equation*}

    In $\Omega$ we take $\partial_{z_i}$ at fixed $w$ and write $\partial_{n+1}=\partial_w$. Set
    \begin{equation*}
    M^\Omega=\begin{pmatrix}I_n&2z\\2\bar z^{\,t}&4\Re w\end{pmatrix},\quad
    \cD_\Omega=\sum_{i,j=1}^{n+1}M^\Omega_{ij}\partial_i\partial_{\bar j}.
    \end{equation*}
    For $1\le i\le n$ we have
    \begin{gather*}
    W_i=\partial_{z_i}+2\bar z_i\partial_w=\frac12(X_i-iY_i),
    \quad 2\partial_w=\partial_s+i\partial_t,\\
    W_i\overline{W_i}U
    =U_{i\bar i}+2z_iU_{i\bar w}+2\bar z_iU_{w\bar i}
    +4|z_i|^2U_{w\bar w}+2U_{\bar w}.
    \end{gather*}
    Reversing the order replaces $2U_{\bar w}$ by $2U_w$. Using $|z|^2=\Re w-s$ and summing over $i$, one obtains
    \begin{equation*}
    \frac14 \Delta_{\HH} U
    =\frac12\sum_{i=1}^n(W_i\overline{W_i}+\overline{W_i}W_i)U
    =\cD_\Omega U-4s U_{w\bar w}+n(U_w+U_{\bar w}).
    \end{equation*}
    Using $4\partial_w\partial_{\bar w}=\partial_{ss}+\partial_{tt}$, it follows that
    \begin{equation*}
    \cL_\Omega:=-\cD_\Omega-n(\partial_w+\partial_{\bar w})
    =-\frac14\Delta_{\HH}-s(\partial_{ss}+\partial_{tt}).
    \end{equation*}

    The operators $\cL_{n/2}$ on $\B$ and $\cL_\Omega$ on $\Omega$ have the common form
    \begin{equation}\label{eq:domain-operators}
        \mathcal L=-\cD+\frac n2(\mathcal E+\overline{\mathcal E})
        +\frac{\nu n^2}{4},
    \end{equation}
    where in $\Omega$ we write $M,\cD$ for $M^\Omega,\cD_\Omega$. Writing $d$ for the defining function of the respective domain, we have
    \begin{equation*}
    (d,\mathcal E,\nu)=
    \begin{cases}
        (\tau,\sum_{i=1}^{n+1} Z_i\partial_i,1) &\text{in }\B,\\
        (s,-2\partial_w,0) &\text{in }\Omega.
    \end{cases}
    \end{equation*}
    For $\gamma\in\R$, direct multiplication and the product rule imply that
    \begin{gather*}
    \cD d=-n-\nu d,\quad
    \sum_{i,j}M_{ij}d_{\bar j}\partial_i=-d\mathcal E,\quad
    \sum_{i,j}M_{ij}d_i d_{\bar j}=d(1-\nu d),\\
        \cD(d^\gamma F)
        =d^\gamma\cD F-\gamma d^\gamma(\mathcal E+\overline{\mathcal E})F
        +\gamma d^{\gamma-1}(\gamma-n-1-\nu\gamma d)F .
    \end{gather*}
    Setting $\gamma=n/2$ implies that
    \begin{equation}\label{eq:conjugation}
        \Big(-d\cD-\frac{n(n+2)}4\Big)(d^{n/2}F)
        =d^{(n+2)/2}\mathcal L F.
    \end{equation}
    For the K\"ahler form $\omega_d=i\partial\bar\partial(-\log d)$, the inverse metric and the trace are given by
    \begin{equation}\label{eq:kahler-trace}
        \sum_j d M_{ij}(-\log d)_{k\bar j}=\delta_{ik},\quad
        \operatorname{tr}_{\omega_d}(i\partial\bar\partial f)=d\cD f.
    \end{equation}
    In view of $-\log(\tau\circ\mathscr C)=-\log s-2\log\Lambda$ and the pluriharmonicity of $\log\Lambda$, $\mathscr C$ intertwines these trace operators, and applying \eqref{eq:conjugation} shows that
    \begin{equation}\label{eq:cayley-interior}
        \cL_\Omega\left(\Lambda^n(F\circ\mathscr C)\right)
        =\Lambda^{n+2}(\cL_{n/2}F)\circ\mathscr C.
    \end{equation}

    Let $\ud V_S$ denote Euclidean surface measure on $\sph$, normalized as $\ud\sigma_S=|\sph|^{-1}\dd V_S$ (with respect to which all $L^q$ norms on $\sph$ and its subsets are taken). At $s=0$ the Cayley transform restricts to $\mathscr C:\HH^n\to\sph\setminus\{P_-\}$ with $\mathscr C(0)=P_+$, where $P_\pm=\pm e_{n+1}$, and retaining $\Lambda$ for the boundary conformal factor, the boundary identities \cite[Section~2]{JL88} for $G\in C^2(\sph\setminus\{P_-\})$ read
    \begin{equation}\label{eq:cayley-intertwining}
        \mathscr C^*\dd V_S=\frac12 \Lambda^Q\dd\xi,\quad
        -\Delta_{\HH}\left(\Lambda^n(G\circ\mathscr C)\right)=4\Lambda^{n+2}\,(\cA G)\circ\mathscr C.
    \end{equation}
    The first identity follows from $\mathscr C^*\alpha_S=\frac12\Lambda^2\Theta_0$, where $\alpha_S=\operatorname{Im}\sum_{j=1}^{n+1}\bar Z_j\dd Z_j$, and
    \begin{equation*}
    \alpha_S\wedge(\dd\alpha_S)^n=2^n n!\dd V_S,\quad
    \Theta_0\wedge(\dd\Theta_0)^n=4^n n!\dd\xi.
    \end{equation*}
    The second identity follows by applying \eqref{eq:cayley-interior} to a local $C^2$ extension of $G$ and restricting to $s=0$, where $\cL_\Omega$ and $\cL_{n/2}$ reduce to $-\frac14\Delta_{\HH}$ and $\cA$; noting that $\Lambda^n=2^n u_{1,0}$ on $\HH^n$ and $\cA(1)=n^2/4$, taking $G=1$ verifies \eqref{eq:cr-yamabe} for $u_{1,0}$ and therefore for every $u_{\lambda,\eta}$ by left translation and dilation.

    For a positive solution $u$ of $-\Delta_{\HH}u=\kappa u^p$ in $\HH^n\setminus S_0$, put $\Sigma_0=\mathscr C(S_0)\cup\{P_-\}$ and define $v_S$ on $\sph\setminus\Sigma_0$ by $v_S\circ\mathscr C=\Lambda^{-n}u$. By \eqref{eq:cayley-intertwining} and $np=n+2$,
    \begin{equation*}
        4\Lambda^{n+2}(\cA v_S)\circ\mathscr C
        =-\Delta_{\HH}u
        =\kappa\Lambda^{n+2}(v_S^p\circ\mathscr C),
    \end{equation*}
    from which it follows that
    \begin{equation*}
        \cA v_S=\frac{\kappa}{4}v_S^p
        \quad\text{on }\sph\setminus\Sigma_0.
    \end{equation*}

    \subsection{Finite singular sets and the spherical Green operator}\label{sec:green}

    On $\sph$ we use the Kor\'anyi-type quasi-distance and spherical caps
    \begin{equation*}
    d_S(Z,W)=|1-\ip{Z}{W}|^{1/2},\quad
    B_s^S(W)=\{Z\in\sph:d_S(Z,W)<s\}.
    \end{equation*}
    The triangle inequality for $d_S$ follows from the identity
    \begin{equation*}
    1-\ip{Z}{W}=1-\ip{Z}{Y}+1-\ip{Y}{W}
    -\ip{Z-Y}{W-Y},
    \quad |Z-Y|\le\sqrt2\,d_S(Z,Y),
    \end{equation*}
    and near $e_{n+1}$ one has $d_S(Z,e_{n+1})^2\asymp |Z'|^2+|\arg Z_{n+1}|$, from which $\sigma_S(B_s^S(W))\asymp s^Q$ uniformly in $W\in\sph$ for small $s>0$.

    \begin{lemma}\label{caps}
        Let $\kappa>0$ and let $\Sigma_0\subset\sph$ be finite. If $v_S>0$ satisfies $\cA v_S=\frac{\kappa}{4}v_S^p$ on $\sph\setminus\Sigma_0$, then
        \begin{equation*}
        v_S\in L^p(\sph),\quad
        \cA v_S=\frac{\kappa}{4}v_S^p\quad\text{in }\mathscr D'(\sph).
        \end{equation*}
        For every $W\in\sph$ and $0<s\le s_0(n)$,
        \begin{equation}\label{morrey}
            \|v_S\|_{L^p(B_s^S(W))}^p+s^{-2}\|v_S\|_{L^1(B_s^S(W))}
            \le C s^n,
        \end{equation}
        where $C$ depends only on $n$ and $\kappa$ and is uniform in $\Sigma_0$.

        Likewise, if $w>0$ solves $-\Delta_{\HH} w=\kappa w^p$ off a finite set in an open set $O\subset\HH^n$, then $w\in L^p_{\mathrm{loc}}(O)$ and the equation holds in $\mathscr D'(O)$. Estimate \eqref{morrey} holds with respect to Lebesgue measure on every gauge ball $B_s(\eta)$ with $0<s\le1$ and $B_{2s}(\eta)\Subset O$, with the same dependence on $n$ and $\kappa$.
    \end{lemma}
    \begin{proof}
        Writing $Dw=\kappa w^p$ with $D=4\cA$ on $\sph$ and $D=-\Delta_{\HH}$ on $\HH^n$, let $B_s$ denote a ball of radius $s\le1$ in either space and choose $\chi_s\in C_c^\infty(B_{2s})$ satisfying
        \begin{equation*}
        0\le\chi_s\le1,\quad \chi_s|_{B_s}=1,\quad
        s|\nabla_H\chi_s|+s^2|D\chi_s|\le C_n,
        \end{equation*}
        obtained on $\HH^n$ by translating and dilating a fixed cutoff, and on $\sph$ by setting
        \begin{equation*}
        \chi_s(Z)=\phi\Big(\frac{|1-\ip{Z}{W}|^2}{s^4}\Big),
        \quad \phi\in C_c^\infty((-1,16)),\quad
        0\le\phi\le1,\quad \phi|_{[0,1]}=1.
        \end{equation*}
        For any unit horizontal vector $X$ at $Z\in B_{2s}^S(W)$ one has $|\ip{X}{W}|=|\ip{X}{W-Z}|\le |W-Z|\le Cs$ and $|1-\ip{Z}{W}|\le4s^2$, which together with the uniform boundedness of the second horizontal derivatives of $\ip{Z}{W}$ implies that
        \begin{equation*}
        \left|\nabla_H\left(|1-\ip{Z}{W}|^2\right)\right|\le Cs^3,\quad
        \left|\nabla_H^2\left(|1-\ip{Z}{W}|^2\right)\right|\le Cs^2,
        \end{equation*}
        and the bounds for $\chi_s$ follow by the chain rule.

        For any smooth cutoff $0\le\chi\le1$ compactly supported in the regular set, $D(1)\ge0$ and the chain rule show that
        \begin{equation*}
        \begin{aligned}
            D(\chi^{n+2})
            &=(n+2)\chi^{n+1}D\chi-(n+2)(n+1)\chi^n|\nabla_H\chi|^2-(n+1)\chi^{n+2}D(1)\\
            &\le(n+2)\chi^{n+1}D\chi\le(n+2)\chi^n|D\chi|,
        \end{aligned}
        \end{equation*}
        and hence, testing the equation against $\chi^{n+2}$ and using $np=n+2$ and H\"older's inequality with $p'=p/(p-1)=(n+2)/2$, we obtain
        \begin{equation}\label{eq:cutoff-test}
                \kappa\|w\chi^n\|_p^p
                =\int (Dw)\chi^{n+2}=\int w\,D(\chi^{n+2})\le(n+2)\int w\chi^n|D\chi|\le(n+2)\|w\chi^n\|_p\|D\chi\|_{p'}.
        \end{equation}

        Centering the balls at an exceptional point with $s$ sufficiently small that $B_{2s}$ lies in the domain and contains no other exceptional point, the difference $\chi=\chi_s-\chi_\epsilon$ ($0<2\epsilon<s$) is admissible due to $\chi_s=1$ on $\operatorname{supp}\chi_\epsilon$, and \eqref{eq:cutoff-test} combined with $|B_r|\le Cr^Q$ shows that
        \begin{equation*}
            \|w\chi^n\|_p^p
            \le C\|D\chi\|_{p'}^{p'}\le C\left(\|D\chi_s\|_{p'}^{p'}+\|D\chi_\epsilon\|_{p'}^{p'}\right)
        \le C\left(s^{Q-2p'}+\epsilon^{Q-2p'}\right)
            =C(s^n+\epsilon^n).
        \end{equation*}
        Letting $\epsilon\downarrow0$ via Fatou's lemma implies that
        \begin{equation*}
        \|w\|_{L^p(B_s)}^p\le Cs^n,\quad
        \|w\|_{L^1(B_s)}\le |B_s|^{1/p'}\|w\|_{L^p(B_s)}
        \le Cs^{Q/p'+n/p}=Cs^{n+2}.
        \end{equation*}
        For $\varphi\in C_c^\infty(B_s)$, testing against $(1-\chi_\epsilon)\varphi$ shows that
        \begin{equation*}
        \int w\,D\left((1-\chi_\epsilon)\varphi\right)
        =\kappa\int w^p(1-\chi_\epsilon)\varphi,
        \end{equation*}
        where
        \begin{equation*}
        \Big|\int w\,D(\chi_\epsilon\varphi)\Big|
        \le C_\varphi\epsilon^{-2}\|w\|_{L^1(B_{2\epsilon})}
        \le C_\varphi\epsilon^n\to0
        \end{equation*}
        and $\int w^p\chi_\epsilon\varphi\to0$ by local integrability; $Dw=\kappa w^p$ therefore holds distributionally across each exceptional point, and taking $\chi=\chi_s$ in \eqref{eq:cutoff-test} on any ball whose double lies in the domain proves \eqref{morrey}.
    \end{proof}

    \noindent\emph{The spherical Green operator.}\enspace
    Writing $K_W(Z)=|1-\ip{Z}{W}|^{-n}$ for $Z,W\in\overline\B$ off the boundary diagonal, one has $K_W(Z)=d_S(Z,W)^{-2n}$ on $\sph$, and in view of $\sigma_S(B_s^S(W))\asymp s^Q$ uniformly in $W$, summing over the annuli $2^{-j-1}s\le d_S(Z,W)<2^{-j}s$ shows for small $s>0$ that
    \begin{equation}\label{eq:kernel-cap}
        \sup_{W\in\sph}\|K_W\|_{L^1(B_s^S(W))}
        \le C_n\sum_{j=0}^\infty(2^{-j}s)^{Q-2n}\le C_n' s^2.
    \end{equation}
    In particular, $K_W\in L^1(\sph)$ with norm independent of $W\in\sph$ by unitary invariance; setting $C_{\sph}^{-1}=\frac{n^2}{4}\|K_W\|_{L^1(\sph)}$, define for $f\in L^1(\sph)$
    \begin{equation*}
        \cK f(Z)=C_{\sph}\int_{\sph}K_W(Z)f(W)\dd\sigma_S(W),
        \quad Kf=(\cK f)|_\sph.
    \end{equation*}
    By Tonelli's theorem,
    \begin{align*}
        \|Kf\|_{L^1(\sph)}
        &\le C_\sph\int_\sph\int_\sph K_W(Z)|f(W)|\dd\sigma_S(W)\dd\sigma_S(Z)\\
        &=C_\sph\int_\sph |f(W)|\,\|K_W\|_{L^1(\sph)}\dd\sigma_S(W)
        =\frac4{n^2}\|f\|_{L^1(\sph)},
    \end{align*}
    and approximating $K$ by the continuous-kernel operators $K_\varepsilon$ with kernel $C_\sph\max(d_S,\varepsilon)^{-2n}$, for which \eqref{eq:kernel-cap} implies that
    \begin{equation*}
    \|K-K_\varepsilon\|_{L^1\to L^1}
    \le C_\sph\sup_{W\in\sph}\int_{B_\varepsilon^S(W)} K_W\dd\sigma_S
    \le C_n\varepsilon^2,
    \end{equation*}
    it follows that $K$ is compact on $L^1(\sph)$.

    The kernel equation follows from an identity reused in Lemma~\ref{flat}: for any nowhere-vanishing holomorphic function $g$ on $\B$, writing $|g|^{-n}=|g^{-n/2}|^2$ via a local holomorphic branch and using
    \begin{equation*}
    \cL_{n/2}|H|^2=|(\mathcal E+\frac n2)H|^2-|\partial H|^2
    \quad\text{for holomorphic }H,
    \end{equation*}
    the chain rule implies that
    \begin{equation}\label{eq:holomorphic-power}
        \cL_{n/2}|g|^{-n}
        =\frac{n^2}{4}|g|^{-n-2}\left(|g-\mathcal E g|^2-|\partial g|^2\right).
    \end{equation}
    Taking $g(Z)=1-\ip{Z}{W}$ with $W\in\overline\B$, where $g-\mathcal E g=1$ and $\partial g=-\overline W$, one finds that
    \begin{equation*}
    \cL_{n/2} K_W(Z)=\frac{n^2}{4}(1-|W|^2)|1-\ip{Z}{W}|^{-n-2},
    \end{equation*}
    and as the derivatives of $K_W(Z)$ for $Z$ in a compact subset of $\B$ are uniformly bounded in $W\in\sph$, differentiating under the integral shows that
    \begin{equation}\label{eq:green-interior}
        \cL_{n/2}\cK f(Z)
        =C_\sph\int_\sph(\cL_{n/2}K_W)(Z)f(W)\dd\sigma_S(W)=0.
    \end{equation}
    Moreover, for $Z,W\in\sph$ and $1/2<R<1$,
    \begin{equation*}
        |1-R\ip{Z}{W}|\ge R|1-\ip{Z}{W}|,\quad
        K_W(RZ)=K_{RW}(Z)\le 2^n K_W(Z),
    \end{equation*}
    from which dominated convergence and unitary invariance imply that $\|K_{RW}-K_W\|_{L^1(\sph)}\to0$ independently of $W$ as $R\uparrow1$, and consequently
    \begin{equation}\label{eq:green-trace}
    \|\cK f(R\,\cdot)-Kf\|_{L^1(\sph)}
    \le C_\sph\int_\sph |f(W)|\,\|K_{RW}-K_W\|_{L^1(\sph)}\dd\sigma_S(W)
    \to0\quad\text{as }R\uparrow1.
    \end{equation}

    \noindent\emph{Inversion on the sphere.}\enspace
    For $W\in\sph$ and $0<r<1$, the restriction $C_{\sph}\cA K_{rW}\ge0$ of $C_{\sph}\cL_{n/2}K_{rW}$ to $\sph$ tends uniformly to zero outside each cap around $W$ as $r\uparrow1$, whereas self-adjointness and $\cA(1)=n^2/4$ show that
    \begin{equation*}
    C_\sph\int_\sph\cA K_{rW}\dd\sigma_S
    =\frac{n^2 C_\sph}{4}\int_\sph K_{rW}\dd\sigma_S\to1.
    \end{equation*}
    Weak convergence $C_{\sph}\cA K_{rW}\dd\sigma_S\rightharpoonup\delta_W$ combined with $K_{rW}\to K_W$ in $L^1$ then implies for every $\varphi\in C^\infty(\sph)$ that
    \begin{equation*}
    C_{\sph}\int_\sph K_W\cA\varphi\dd\sigma_S
    =\lim_{r\uparrow1}C_{\sph}\int_\sph\varphi\,\cA K_{rW}\dd\sigma_S
    =\varphi(W),
    \end{equation*}
    and Fubini's theorem shows that
    \begin{equation*}
    \begin{aligned}
        \int_\sph Kf\,\cA\varphi\dd\sigma_S
        =C_\sph\int_\sph f(W)
        \Big(\int_\sph K_W(Z)\cA\varphi(Z)\dd\sigma_S(Z)\Big)\dd\sigma_S(W)
        =\int_\sph f\varphi\dd\sigma_S.
    \end{aligned}
    \end{equation*}
    It follows that $\cA Kf=f$ in $\mathscr D'(\sph)$ for every $f\in L^1(\sph)$. Whenever $w,\cA w\in L^1(\sph)$, one has $\cA(K\cA w-w)=0$; for any spherical harmonic $Y$ of bidegree $(j,k)$, \eqref{polar} implies that
    \begin{equation}\label{eq:sphere-eigenvalue}
        \cA Y=\frac14\left((j+k)(j+k+2n)-(j-k)^2+n^2\right)Y
        =(j+\frac n2)(k+\frac n2)Y,
    \end{equation}
    and testing $\cA(K\cA w-w)=0$ against $\bar Y$ shows that
    \begin{equation*}
    0=\int_\sph(K\cA w-w)\cA\bar Y\dd\sigma_S
    =(j+\frac n2)(k+\frac n2)\int_\sph(K\cA w-w)\bar Y\dd\sigma_S.
    \end{equation*}
    Uniform density of the span of spherical harmonics in $C(\sph)$, via harmonic decomposition of polynomials and the Stone--Weierstrass theorem, then implies that
    \begin{equation}\label{eq:boundary-inverse}
        \cA Kf=f\quad\text{in }\mathscr D'(\sph)\text{ for }f\in L^1(\sph),\quad K\cA w=w\quad\text{a.e. for }w,\cA w\in L^1(\sph).
    \end{equation}

    \noindent\emph{Plurisubharmonicity of the logarithm.}\enspace
    If $H$ is a holomorphic map into a complex Hilbert space, then $\log\|H\|$ is plurisubharmonic wherever $H\ne0$. Indeed, fixing $Z_0$ with $H(Z_0)\ne0$ and taking $\psi=H(Z_0)/\|H(Z_0)\|$, we have $\log|\langle H(Z),\psi\rangle|\le\log\|H(Z)\|$ with equality at $Z_0$. The submean inequality for the left-hand side on each complex line through $Z_0$ therefore holds for $\log\|H\|$ at $Z_0$ as well.

    Given $0\le f\in L^1(\sph)$ with $f\not\equiv0$, set $\mathcal H=L^2(\sph,f\dd\sigma_S)$ and define $H:\B\to\mathcal H$ by $H(Z)(W)=(1-\ip{Z}{W})^{-n/2}$; uniform convergence of the binomial series on compact subsets of $\B$ in $Z$ and for $W\in\sph$ ensures that $H$ is holomorphic, and from $\cK f(Z)=C_\sph\|H(Z)\|_{\mathcal H}^2>0$ it follows that $\log\cK f$ is plurisubharmonic in $\B$.

    \subsection{Positivity and covariance of the inverse on the ball}

    The nonlinear iteration uses the positivity and covariance of the inverse of $\cL_{n/2}$.

    Recall that for $\beta\in\B$ the involution of $\B$ interchanging $0$ and $\beta$ is given by
    \begin{equation*}
    \Phi_\beta(Z)=\frac{\beta-P_\beta Z-\sqrt{1-|\beta|^2}(I-P_\beta)Z}{1-\ip{Z}{\beta}},\quad
    J_\beta(Z)=\frac{\sqrt{1-|\beta|^2}}{|1-\ip{Z}{\beta}|},
    \end{equation*}
    where $P_\beta$ denotes orthogonal projection onto $\C\beta$ (with $P_0=0$). Every biholomorphic automorphism of $\B$ has the form $\Phi=U\circ\Phi_\beta$ with $U\in U(n+1)$ and $\beta\in\B$.

    \begin{lemma}\label{lem:Bb}
        For $b\ge n/2$, $\cL_b$ is invertible on polynomials, and its inverse extends uniquely to a bounded linear operator $B_b$ on $C(\overline\B)$ satisfying $\cL_b(B_bS)=S$ in $\mathscr D'(\B)$ for all $S\in C(\overline\B)$. Moreover,
        \begin{enumerate}
            \item For all $S\in C(\overline\B)$,
            \begin{equation}\label{inverseorder}
                B_b S\ge0\quad\text{if }S\ge0,\quad
                \|B_b S\|_{C(\overline\B)}\le b^{-2}\|S\|_{C(\overline\B)}.
            \end{equation}
            If $S\in C^\infty(\B)$, then $B_b S\in C^\infty(\B)$. For $b=n/2$ one has $\cA((B_{n/2} S)|_{\sph})=S|_{\sph}$ in $\mathscr D'(\sph)$ and $B_{n/2}\cL_{n/2} f=f$ for every $f\in C^\infty(\overline\B)$.
            \item If $S\in C^2(\overline\B)$ and $e\in\C^{n+1}$, then with $\partial_e=\sum_{i=1}^{n+1} e_i\partial_i$ and $\bar\partial_e=\sum_{i=1}^{n+1}\bar e_i\partial_{\bar i}$,
            \begin{equation}\label{commutation}
                \partial_e\bar\partial_e B_{n/2} S=B_{(n+2)/2}(\partial_e\bar\partial_e S)\quad\text{in }\B.
            \end{equation}
            \item For every automorphism $\Phi=U\circ\Phi_\beta$ of $\B$,
            \begin{equation}\label{covariance}
                \cL_{n/2}(J_\beta^n F\circ\Phi)=J_\beta^{n+2}(\cL_{n/2} F)\circ\Phi,\quad
                B_{n/2}(J_\beta^{n+2}S\circ\Phi)=J_\beta^n(B_{n/2} S)\circ\Phi
            \end{equation}
            for all $F\in C^2(\B)$ and $S\in C(\overline\B)$.
        \end{enumerate}
    \end{lemma}
    \begin{proof}
        \textup{(i)} On any bihomogeneous polynomial $P$ of bidegree $(j,k)$,
        \begin{equation*}
        \cL_b P=(j+b)(k+b)P-\sum_{i=1}^{n+1}\partial_i\partial_{\bar i}P,
        \end{equation*}
        where the sum lowers both degrees by one, making $\cL_b$ triangular with positive diagonal on polynomials of degree at most $m$ for each $m$; denote its inverse by $B_b$.

        At a minimum point $Z_0$ of a real polynomial $f$ on $\overline\B$, either $Z_0\in\B$ with $\nabla f(Z_0)=0$ and $\cD f(Z_0)\ge0$, or $Z_0\in\sph$, in which case $\mathcal T(Z_0)=iZ_0$ is a unit tangent vector and
        \begin{gather*}
        \partial_R f(Z_0)\le0,\quad \nabla_\sph f(Z_0)=0,\quad
        \operatorname{Hess}_\sph f(Z_0)\ge0,\\
        \mathcal T^2 f(Z_0)
        =\operatorname{Hess}_\sph f(Z_0)(iZ_0,iZ_0)
        \le\Delta_\sph f(Z_0),
        \end{gather*}
        whence by \eqref{polar}, at $Z_0$,
        \begin{equation*}
        \cL_b f-b^2 f=(b-\frac n2)\partial_R f
        -\frac14(\Delta_\sph-\mathcal T^2)f\le0.
        \end{equation*}
        In either case $\cL_b f(Z_0)\le b^2 f(Z_0)$, ruling out a negative minimum when $\cL_b f\ge0$. Thus $B_b$ preserves positivity. As $B_b(1)=b^{-2}$, for every polynomial $S$ and $\theta\in\R$ we have
        \begin{equation*}
        \Re(e^{i\theta}B_b S)
        =B_b\left(\Re(e^{i\theta}S)\right)
        \le b^{-2}\|S\|_\infty,
        \end{equation*}
        whose supremum over $\theta$ proves \eqref{inverseorder}.

        By Stone--Weierstrass, $B_b$ extends uniquely to $C(\overline\B)$ with \eqref{inverseorder}; approximating $S\in C(\overline\B)$ uniformly by polynomials $S_j$, for which $B_bS_j\to B_bS$ uniformly, it follows that
        \begin{equation*}
        \cL_b B_bS=\lim_{j\to\infty}\cL_b B_bS_j
        =S\quad\text{in }\mathscr D'(\B),
        \end{equation*}
        with interior elliptic regularity ensuring smoothness for smooth data. When $b=n/2$, restricting \eqref{polar} to $R=1$ and passing to the limit in $\mathscr D'(\sph)$ shows that
        \begin{equation*}
        \cA\left((B_{n/2}S)|_\sph\right)
        =\lim_{j\to\infty}\cA\left((B_{n/2}S_j)|_\sph\right)
        =\lim_{j\to\infty}S_j|_\sph=S|_\sph,
        \end{equation*}
        and for polynomials $f_j\to f$ in $C^2(\overline\B)$, \eqref{inverseorder} implies that
        \begin{equation*}
        B_{n/2}\cL_{n/2}f
        =\lim_{j\to\infty}B_{n/2}\cL_{n/2}f_j
        =\lim_{j\to\infty}f_j=f.
        \end{equation*}

        \textup{(ii)} The commutators $[\partial_i,\mathcal E]=\partial_i$ and $[\partial_{\bar j},\overline{\mathcal E}]=\partial_{\bar j}$ imply on polynomials that
        \begin{gather}\label{eq:ball-commutators}
        \partial_i\cL_b=(\cL_b+\overline{\mathcal E}+b)\partial_i,\quad
        \partial_i\partial_{\bar j}\cL_b=\cL_{b+1}\partial_i\partial_{\bar j},\\
        \partial_e\bar\partial_e B_b P
        = B_{b+1}\cL_{b+1}\partial_e\bar\partial_e B_b P
        = B_{b+1}\partial_e\bar\partial_e\cL_b B_b P
        = B_{b+1}(\partial_e\bar\partial_e P),\notag
        \end{gather}
        where we now take $b=n/2$ and $P=P_j\to S$ in $C^2(\overline\B)$. By \eqref{inverseorder}, the left-hand side converges to $\partial_e\bar\partial_e B_{n/2}S$ in $\mathscr D'(\B)$ and the right-hand side converges uniformly to $B_{(n+2)/2}(\partial_e\bar\partial_e S)$. This proves \eqref{commutation}.

        \textup{(iii)} In view of $\tau\circ\Phi=J_\beta^2\tau$ and the pluriharmonicity of $\log J_\beta$, $\Phi$ preserves $\tau\cD$, and combining $\tau^{n/2}J_\beta^n(F\circ\Phi)=(\tau^{n/2}F)\circ\Phi$ with \eqref{eq:conjugation} shows that
        \begin{equation*}
        \tau^{(n+2)/2}\cL_{n/2}\left(J_\beta^n(F\circ\Phi)\right)
        =\left(\tau^{(n+2)/2}\cL_{n/2}F\right)\circ\Phi
        =\tau^{(n+2)/2}J_\beta^{n+2}(\cL_{n/2}F)\circ\Phi.
        \end{equation*}
        For polynomial $S$, smoothness of $J_\beta^n(B_{n/2}S)\circ\Phi$ on $\overline\B$ and \textup{(i)} imply that
        \begin{equation*}
        B_{n/2}\left(J_\beta^{n+2}(S\circ\Phi)\right)
        =B_{n/2}\cL_{n/2}\left(J_\beta^n((B_{n/2}S)\circ\Phi)\right)
        =J_\beta^n((B_{n/2}S)\circ\Phi),
        \end{equation*}
        from which uniform approximation and \eqref{inverseorder} verify \eqref{covariance} for continuous $S$.
    \end{proof}

    By \eqref{inverseorder} and \eqref{commutation}, $B_{n/2}$ preserves plurisubharmonicity. To obtain the same conclusion for the logarithm, we use \eqref{covariance} to cancel the first derivative at a prescribed point.

    \begin{lemma}\label{logpsh}
        Let $S\in C(\overline\B)\cap C^\infty(\B)$ be strictly positive on $\overline\B$. If $\log S$ is plurisubharmonic in $\B$, then $F=B_{n/2} S$ is strictly positive on $\overline\B$ and $\log F$ is plurisubharmonic in $\B$.
    \end{lemma}
    \begin{proof}
        Suppose first that $S\in C^\infty(\overline\B)$. By \eqref{inverseorder}, $F\ge \frac{4}{n^2}\min_{\overline\B}S>0$. As $\log S$ is plurisubharmonic, so is $S$, and it follows from \eqref{commutation} and \eqref{inverseorder} that $\partial\bar\partial F\ge0$ in $\B$.

        Since $\log J_\beta$ is pluriharmonic, the same argument applies to $J_\beta^{n+2}(S\circ\Phi_\beta)$. By \eqref{covariance}, $J_\beta^n(F\circ\Phi_\beta)$ is therefore plurisubharmonic. Composing with $\Phi_\beta$ and using $J_\beta(\Phi_\beta(Z))=1/J_\beta(Z)$, we conclude that
        \begin{equation*}
        G_\beta(Z):=|1-\ip{Z}{\beta}|^n F(Z)
        \quad\text{is plurisubharmonic in }\B\text{ for every }\beta\in\B.
        \end{equation*}

        With $\gamma=\partial\log F(0)$, we have for every $\beta\in\B$
        \begin{equation}\label{eq:hessian-zero}
            \begin{aligned}
                0\le\frac{\partial\bar\partial G_\beta(0)}{F(0)}
                &=\partial\bar\partial\log G_\beta(0)
                +\partial\log G_\beta(0)\left(\partial\log G_\beta(0)\right)^*\\
                &=\partial\bar\partial\log F(0)
                +(\gamma-\frac n2\bar\beta)(\gamma-\frac n2\bar\beta)^*.
            \end{aligned}
        \end{equation}
        Using
        \begin{equation*}
        S(0)=\cL_{n/2}F(0)=-\sum_{i=1}^{n+1}F_{i\bar i}(0)+\frac{n^2}{4}F(0),
        \end{equation*}
        taking the trace of \eqref{eq:hessian-zero} and extending to $\beta\in\overline\B$ by continuity shows that
        \begin{equation*}
        0\le \sum_{i=1}^{n+1}(\log F)_{i\bar i}(0)+|\gamma-\frac n2\bar\beta|^2
        =\frac{n^2}{4}-|\gamma|^2-\frac{S(0)}{F(0)}+|\gamma-\frac n2\bar\beta|^2
        \quad\text{for }\beta\in\overline\B.
        \end{equation*}
        Were $|\gamma|\ge n/2$, setting $\bar\beta=\gamma/|\gamma|\in\partial\B$ would produce the contradiction
        \begin{equation*}
        0\le n\left(\frac n2-|\gamma|\right)-\frac{S(0)}{F(0)}<0;
        \end{equation*}
        hence $|\gamma|<n/2$. We may thus take $\beta=2\bar\gamma/n\in\B$ in \eqref{eq:hessian-zero}, obtaining $\partial\bar\partial\log F(0)\ge0$.

        For any $\beta\in\B$, we apply the conclusion at $0$ to $J_\beta^n(F\circ\Phi_\beta)$, which by \eqref{covariance} corresponds to the datum $J_\beta^{n+2}(S\circ\Phi_\beta)$. As $\log J_\beta$ is pluriharmonic,
        \begin{equation*}
        0\le\partial\bar\partial\log\left(J_\beta^n(F\circ\Phi_\beta)\right)(0)
        =\left(\Phi_\beta^*\partial\bar\partial\log F\right)(0),
        \end{equation*}
        and hence $\partial\bar\partial\log F(\beta)\ge0$, since $\Phi_\beta(0)=\beta$ and $d\Phi_\beta(0)$ is invertible. For general $S$, we apply this result to $S(r\,\cdot)$ and let $r\uparrow1$. By \eqref{inverseorder} and the uniform positive lower bound, $\log B_{n/2}(S(r\,\cdot))$ converges uniformly to $\log F$, which is therefore plurisubharmonic.
    \end{proof}

    \subsection{Nonlinear extension and boundary estimates}

    We construct the nonlinear extension by iteration between $\cK(\cA v_S)$ and the Poisson--Szeg\H{o} integral of $v_S$. For $f\in L^1(\sph)$, define
    \begin{equation*}
        \mathcal P_\B f(Z)=\int_\sph\frac{\tau(Z)^{n+1}}{|1-\ip{Z}{W}|^{2n+2}}f(W)\dd\sigma_S(W)
        \quad\text{for }Z\in\B.
    \end{equation*}
    For fixed $Z\in\B$, the identities $\alpha_S=-\operatorname{Im}\partial\tau$ on $\sph$ and $\tau\circ\Phi_Z=J_Z^2\tau$ imply that
    \begin{equation*}
    \Phi_Z^*\alpha_S=J_Z^2\alpha_S,\quad
    \Phi_Z^*\left(\alpha_S\wedge(\dd\alpha_S)^n\right)
    =J_Z^{2n+2}\alpha_S\wedge(\dd\alpha_S)^n,
    \end{equation*}
    from which $\Phi_Z^*\dd\sigma_S=J_Z^Q\dd\sigma_S$, and changing variables via the involution $\Phi_Z$ shows that
    \begin{equation*}
    \mathcal P_\B f(Z)
    =\int_\sph f(W)J_Z(W)^Q\dd\sigma_S(W)
    =\int_\sph f(\Phi_Z(W))\dd\sigma_S(W),
    \end{equation*}
    with $\mathcal P_\B(1)=1$ in particular. Symmetry of the kernel at $RZ$ in $Z,W\in\sph$ shows, for $0<R<1$ and $f\in L^1(\sph)$, that
    \begin{equation}\label{eq:poisson-mass}
    \int_\sph\mathcal P_\B f(RZ)\dd\sigma_S(Z)=\int_\sph f\dd\sigma_S,\quad
    \|\mathcal P_\B f(R\,\cdot)\|_{L^1(\sph)}\le\|f\|_{L^1(\sph)}.
    \end{equation}
    As $R\uparrow1$ the kernel vanishes uniformly off any neighborhood of the diagonal, implying that $\mathcal P_\B f(R\,\cdot)\to f$ uniformly for continuous data and in $L^1$ for $L^1$ data by density; moreover, for $g\in C(\overline\B)$ plurisubharmonic in $\B$, the mean-value inequality for $g\circ\Phi_Z$ at $0$ reads
    \begin{equation*}
    g(Z)=g(\Phi_Z(0))
    \le\int_\sph g(\Phi_Z(W))\dd\sigma_S(W)
    =\mathcal P_\B(g|_\sph)(Z).
    \end{equation*}

    Under the hypotheses of Lemma~\ref{caps}, $\cA v_S=\frac{\kappa}{4}v_S^p\in L^1(\sph)$ holds distributionally, and setting
    \begin{equation*}
        F_0=\cK(\cA v_S)=\cK\left(\frac{\kappa}{4}v_S^p\right),
    \end{equation*}
    positivity of $v_S^p$ almost everywhere together with \eqref{eq:green-interior} and the plurisubharmonicity result of Section~\ref{sec:green} shows that
    \begin{equation*}
        \cL_{n/2}F_0=0,\quad F_0>0,\quad \partial\bar\partial\log F_0\ge0\quad\text{in }\B.
    \end{equation*}
    By \eqref{eq:green-trace} and \eqref{eq:boundary-inverse},
    \begin{equation*}
    F_0(R\,\cdot)\to K(\frac{\kappa}{4}v_S^p)
    =K\cA v_S=v_S\quad\text{in }L^1(\sph),
    \end{equation*}
    and applying the mean-value inequality to $F_0(R\,\cdot)$ while noting that the Poisson kernel is bounded for fixed $Z\in\B$ shows that
    \begin{equation*}
    F_0(RZ)\le\mathcal P_\B\left(F_0(R\,\cdot)|_\sph\right)(Z)
    \to\mathcal P_\B v_S(Z),
    \end{equation*}
    whence $F_0\le\mathcal P_\B v_S$. At each $\zeta\in\sph\setminus\Sigma_0$, $\mathcal P_\B v_S$ tends to $v_S(\zeta)$ by concentration of the Poisson kernel. To verify the same boundary limit for $F_0$, let $R>1/2$ and $Z\in B_s^S(\zeta)$ with $s$ small. By $B_s^S(\zeta)\subset B_{2s}^S(Z)$ and \eqref{eq:kernel-cap},
    \begin{equation*}
    \int_{B_s^S(\zeta)} K_W(RZ)v_S(W)^p\dd\sigma_S(W)
    \le 2^n\sup_{B_s^S(\zeta)}v_S^p
    \int_{B_{2s}^S(Z)}K_Z(W)\dd\sigma_S(W)
    \le C_\zeta s^2;
    \end{equation*}
    continuity of the complementary integral at $\zeta$ then ensures that $F_0$ has continuous trace $v_S$ there by the $L^1$ limit.

    \begin{proposition}\label{extension}
        Under the hypotheses of Lemma~\ref{caps}, there exists a positive function $F\in C^\infty(\B)\cap C(\overline\B\setminus\Sigma_0)$ satisfying
        \begin{equation*}
        \begin{dcases}
            \cL_{n/2}F=\frac{\kappa}{4}F^p & \text{in }\B,\\
            F=v_S & \text{on }\sph\setminus\Sigma_0.
        \end{dcases}
        \end{equation*}
        Moreover,
        \begin{equation*}
        \partial\bar\partial\log F\ge0,\quad F_0\le F\le\mathcal P_\B v_S\quad\text{in }\B.
        \end{equation*}
    \end{proposition}
    \begin{proof}
        \noindent\emph{The regularized equation.}\enspace
        To regularize the possibly unbounded boundary data, fix $0<r<1$ and for smooth $H$ on $\B$ with $\partial\bar\partial\log H\ge0$ and $F_0\le H\le\mathcal P_\B v_S$, set
        \begin{equation*}
        S_r(Z)=\frac{\kappa}{4} H(rZ)^p\quad\text{for }Z\in\overline\B,\quad
        s_r=S_r|_\sph,\quad
        T_rH=B_{n/2} S_r.
        \end{equation*}
        For $Z\in\sph$, the bound $H\le\mathcal P_\B v_S$ and Jensen's inequality for the probability measure $\dd\sigma_S$ show that
        \begin{equation*}
            0<\frac4\kappa s_r(Z)=H(rZ)^p
            \le\left(\int_\sph v_S(\Phi_{rZ}(W))\dd\sigma_S(W)\right)^p\le\int_\sph v_S(\Phi_{rZ}(W))^p\dd\sigma_S(W)
            =\mathcal P_\B(v_S^p)(rZ).
        \end{equation*}
        In view of $F_0\le H\le\mathcal P_\B v_S$ and the fact that both bounds have trace $v_S$ off $\Sigma_0$, one has $s_r\to\frac{\kappa}{4}v_S^p$ almost everywhere; combining
        \begin{equation*}
        \int_\sph s_r\dd\sigma_S\le\frac{\kappa}{4}\int_\sph\mathcal P_\B(v_S^p)(rZ)\dd\sigma_S(Z)
        =\frac{\kappa}{4}\int_\sph v_S^p\dd\sigma_S
        \end{equation*}
        from \eqref{eq:poisson-mass} with $v_S^p\in L^1(\sph)$ (Lemma~\ref{caps}), dominated convergence implies that
        \begin{equation*}
        \left\|s_r-\frac{\kappa}{4}v_S^p\right\|_{L^1(\sph)}
        \le 2\int_\sph\left(\frac{\kappa}{4}v_S^p-s_r\right)_+\dd\sigma_S
        \to0.
        \end{equation*}

        Plurisubharmonicity of $\log S_r=p\log H(r\,\cdot)+\log(\kappa/4)$ and Lemmas~\ref{lem:Bb} and~\ref{logpsh} ensure that $T_rH\in C(\overline\B)\cap C^\infty(\B)$ satisfies $T_rH>0$, $\partial\bar\partial\log(T_rH)\ge0$ in $\B$, and the interior and induced boundary equations
        \begin{equation*}
        \begin{dcases}
            \cL_{n/2}(T_rH)=S_r & \text{in }\B,\\
            \cA((T_rH)|_\sph)=s_r & \text{in }\mathscr D'(\sph).
        \end{dcases}
        \end{equation*}
        By \eqref{eq:boundary-inverse} and continuity of $\cK s_r$ up to $\sph$, one has $(T_rH)|_\sph=K\cA((T_rH)|_\sph)=Ks_r=(\cK s_r)|_\sph$; noting that $\cL_{n/2}\cK s_r=0$, any negative interior minimum of $T_rH-\cK s_r$ would satisfy
        \begin{equation*}
        0<S_r=\cL_{n/2}(T_rH-\cK s_r)
        \le\frac{n^2}{4}(T_rH-\cK s_r)<0,
        \end{equation*}
        which combines with the mean-value inequality for the plurisubharmonic function $T_rH$ to show that
        \begin{equation*}
        \cK s_r\le T_rH\le\mathcal P_\B(Ks_r)\quad\text{in }\B.
        \end{equation*}
        By \eqref{eq:boundary-inverse} and the $L^1$ bound for $K$,
        \begin{equation*}
        \|Ks_r-v_S\|_{L^1(\sph)}
        \le \frac4{n^2}\left\|s_r-\frac{\kappa}{4}v_S^p\right\|_{L^1(\sph)}
        \to0,
        \end{equation*}
        and both kernels are uniformly bounded for $Z$ in compact subsets of $\B$ and $W\in\sph$. It follows that $\cK s_r\to F_0$ and $\mathcal P_\B(Ks_r)\to\mathcal P_\B v_S$ locally uniformly in $\B$. As $S_r\to\frac{\kappa}{4}H^p$ smoothly on compact subsets, interior elliptic estimates allow us to pass to a subsequence along which $T_rH\to G$ in $C^\infty_{\mathrm{loc}}(\B)$. Every such limit satisfies
        \begin{equation*}
        F_0\le G\le\mathcal P_\B v_S,\quad
        \partial\bar\partial\log G\ge0,\quad
        \cL_{n/2}G=\frac{\kappa}{4}H^p.
        \end{equation*}

        \par\medskip\noindent\emph{Monotone iteration.}\enspace
        Starting from $F^{(0)}=F_0$, whose logarithm is plurisubharmonic by Section~\ref{sec:green}, let $F^{(1)}$ be a subsequential limit of $T_rF^{(0)}$ as $r\uparrow1$, for which $\cK s_r\le T_rF^{(0)}$ implies that $F^{(1)}\ge F_0=F^{(0)}$.

        Given $F^{(k)}\ge F^{(k-1)}$ for some $k\ge1$, pass to a further subsequence $r_j\uparrow1$ of the radii defining $F^{(k)}$ along which $T_{r_j}F^{(k)}\to F^{(k+1)}$; order preservation of each $T_{r_j}$ in \eqref{inverseorder} shows that
        \begin{equation*}
        F^{(k)}=\lim_{j\to\infty}T_{r_j}F^{(k-1)}
        \le\lim_{j\to\infty}T_{r_j}F^{(k)}=F^{(k+1)},
        \end{equation*}
        and inductively for all $k\ge0$,
        \begin{equation*}
        F_0\le F^{(k)}\le F^{(k+1)}\le\mathcal P_\B v_S,\quad
        \cL_{n/2} F^{(k+1)}=\frac{\kappa}{4}\left(F^{(k)}\right)^p.
        \end{equation*}
        For $D\Subset D'\Subset\B$ and $q>2n+2$, interior estimates imply that
        \begin{equation*}
        \|F^{(k+1)}\|_{W^{2,q}(D)}
        \le C\left(\|F^{(k+1)}\|_{L^q(D')}
        +\|(F^{(k)})^p\|_{L^q(D')}\right)\le C_q\quad\text{uniformly in }k,
        \end{equation*}
        and $\inf_{D'}F_0>0$. By Sobolev embedding and successive Schauder estimates, the iterates are uniformly bounded in every local $C^m$ norm. As they increase pointwise to a limit $F$, every convergent subsequence has the same limit, and hence $F^{(k)}\to F$ in $C^\infty_{\mathrm{loc}}(\B)$. Passing to the limit, we obtain $\cL_{n/2}F=\frac{\kappa}{4}F^p$ and $\partial\bar\partial\log F\ge0$. The boundary trace follows from $F_0\le F\le\mathcal P_\B v_S$, both bounds having trace $v_S$ at each regular point.
    \end{proof}

    \noindent\emph{Normal monotonicity in the Siegel domain.}\enspace
    Given $u>0$ solving $-\Delta_{\HH}u=\kappa u^p$ in $\HH^n\setminus S_0$ with $S_0$ finite, apply Proposition~\ref{extension} to its spherical representative $v_S$ with $\Sigma_0=\mathscr C(S_0)\cup\{P_-\}$ and set $U=\Lambda^n(F\circ\mathscr C)$ in $\Omega$ for the resulting extension $F$. By \eqref{eq:cayley-interior} and $np=n+2$,
    \begin{equation*}
        \cL_\Omega U=\Lambda^{n+2}(\cL_{n/2}F)\circ\mathscr C
        =\frac{\kappa}{4}\Lambda^{n+2}(F^p\circ\mathscr C)
        =\frac{\kappa}{4}U^p,
    \end{equation*}
    and continuity of $F$ at $\mathscr C(\xi)$ for $\xi\notin S_0$ shows that
    \begin{equation*}
        \lim_{s\downarrow0}U(\xi,s)=\Lambda(\xi)^n F(\mathscr C(\xi))
        =\Lambda(\xi)^n v_S(\mathscr C(\xi))=u(\xi),
    \end{equation*}
    so that $U$ solves
    \begin{equation}\label{siegeleq}
        \begin{dcases}
            \cL_\Omega U=\frac{\kappa}{4}U^p & \text{in }\Omega,\\
            U=u & \text{on }\HH^n\setminus S_0,
        \end{dcases}
    \end{equation}
    with $\partial\bar\partial\log U\ge0$ due to holomorphicity of $\mathscr C$ and pluriharmonicity of $\log\Lambda$.

    Writing $\xi=(z,t)$ and $\dd V=\dd\xi\dd s$ in $\Omega$, the gradient quadratic form entering the barrier and cutoff estimates is, for real $\chi\in C^1(\Omega)$,
    \begin{equation}\label{gammaomega}
        \Gamma_\Omega(\chi):=\sum_{i,j=1}^{n+1} M^\Omega_{ij}\chi_i\chi_{\bar j}
        =\sum_{i=1}^n|W_i\chi|^2+4s|\chi_w|^2
        =\frac14|\nabla_H\chi|^2+s(\chi_s^2+\chi_t^2).
    \end{equation}

    Any positive solution of the interior equation in \eqref{siegeleq} with plurisubharmonic logarithm satisfies $\cD_\Omega U=U\left(\cD_\Omega\log U+\Gamma_\Omega(\log U)\right)\ge0$, and \eqref{eq:domain-operators}, \eqref{siegeleq} and $\partial_w+\partial_{\bar w}=\partial_s$ imply that
    \begin{equation}\label{normalmono}
        -nU_s=\cD_\Omega U+\frac{\kappa}{4}U^p\ge\frac{\kappa}{4}U^p>0.
    \end{equation}
    In particular, $U_w=\frac12(U_s+iU_t)$ is nowhere vanishing, and for $0<\varepsilon<s$ one has
    \begin{equation*}
    (U^{-2/n})_s=-\frac2n U^{-p}U_s\ge\frac{\kappa}{2n^2},
    \quad
    U(\xi,s)^{-2/n}\ge U(\xi,\varepsilon)^{-2/n}
    +\frac{\kappa}{2n^2}(s-\varepsilon);
    \end{equation*}
    dropping $U(\xi,\varepsilon)^{-2/n}>0$ and letting $\varepsilon\downarrow0$ bounds $U$ independently of the trace, whereas $U_s<0$ and continuity at $s=0$ apply at regular trace points, showing for $s>0$ that
    \begin{equation}\label{eq:extension-upper}
        U(\xi,s)\le\left(\frac{2n^2}{\kappa s}\right)^{n/2}\quad\text{for all }\xi\in\HH^n,\quad
        U(\xi,s)\le u(\xi)\quad\text{at regular trace points}.
    \end{equation}

    Group translations and dilations lift holomorphically to $\Omega$. The corresponding rescaling of $U$ about $\eta$ at scale $r$ preserves the interior equation in \eqref{siegeleq} and $\partial\bar\partial\log U\ge0$ and is given by
    \begin{equation}\label{rescaleomega}
        U_{\eta,r}(\xi,s)=r^n U(\eta\circ\delta_r\xi,r^2s)
        \quad\text{for }\eta\in\HH^n,\ r>0.
    \end{equation}

    \begin{lemma}\label{regomega}
        Suppose $U>0$ satisfies the interior equation in \eqref{siegeleq} and $\partial\bar\partial\log U\ge 0$. Assume that $U$ has continuous trace $0<u\le C_0$ on $B_1\times\{0\}$ and that $-\Delta_{\HH} u=\kappa u^p$ in $B_1$. Then there exist $r_1,s_1\in(0,1)$ and $C>0$, depending only on $n,\kappa,C_0$, such that
        \begin{equation*}
        0\le u(\xi)-U(\xi,s)\le Cs,\quad |\nabla_{\xi,s}U(\xi,s)|\le C
        \quad\text{for all }\xi\in B_{r_1},\ 0<s<s_1.
        \end{equation*}
        Moreover, $|U_w(\xi,s)|\le C's^{-(n+2)/2}$ throughout $\Omega$, where $C'$ depends only on $n$ and $\kappa$.
    \end{lemma}
    \begin{proof}
        Put $G(\xi,s)=u(\xi)-U(\xi,s)$. By \eqref{eq:extension-upper}, the interior equation in \eqref{siegeleq} and Lemma~\ref{lem:interior-reg}, we have on $B_{1/2}\times(0,1)$
        \begin{equation*}
        0\le G\le C_0,\quad G(\xi,0)=0,\quad
        \cL_\Omega G=\frac{\kappa}{4}(u^p-U^p)-su_{tt}=O(G+s),
        \end{equation*}
        and we shall prove successively that $G=O(\sqrt s)$ and $G=O(s)$ on smaller cylinders.

        For $\xi_0\in B_{1/4}$ put $q(\xi)=|\xi-\xi_0|^2$ in $\R^{2n+1}$. Choose $r>0$ independent of $\xi_0$ such that $\{q\le r^2\}\subset B_{1/2}$ and, whenever $\xi_0\in B_{1/8}$, $\{q\le r^2\}\subset B_{1/4}$. On the cylinder $\{q<r^2,\ 0<s<1/4\}$ we have $|\cL_\Omega q|\le C$, $\cL_\Omega G=O(1)$ and
        \begin{equation*}
        \cL_\Omega(A\sqrt s+Bq)
        =\frac{A}{4\sqrt s}+B\cL_\Omega q
        \ge\frac A2-CB.
        \end{equation*}
        Choose $B$ with $Br^2\ge C_0$, then $A$ with $A/2\ge C_0$ and $A/2-CB>\sup\cL_\Omega G$. The barrier dominates $G$ on the sides and top of the cylinder, while $G=0$ at the bottom. By the maximum principle, $G(\xi,s)\le A\sqrt s+Bq(\xi)$. Evaluating at $\xi_0$, we obtain $G\le C\sqrt s$ on $B_{1/4}\times(0,1/4)$.

        Consequently $\cL_\Omega G=O(\sqrt s)$ there. For $\xi_0\in B_{1/8}$ we now use
        \begin{equation*}
        \cL_\Omega\left(A(s-s^{3/2})+Bq\sqrt s\right)
        =\frac34 A\sqrt s+B\left(\frac{q}{4\sqrt s}
          +\sqrt s\,\cL_\Omega q\right)
        \ge\left(\frac34 A-CB\right)\sqrt s.
        \end{equation*}
        The preceding bound on $G$ allows us to choose $B$ such that $Bq\sqrt s\ge G$ on $q=r^2$. Taking $A$ large enough to dominate $G$ at $s=1/4$ and to make the differential inequality strict, we obtain by comparison at $\xi_0$
        \begin{equation*}
        0\le G(\xi_0,s)\le A(s-s^{3/2})\le As.
        \end{equation*}

        Setting $r_1=1/16$ and $s_1=r_1^2=1/256$ ensures $B_{\sqrt{s_*}}(\xi_0)\subset B_{1/8}$ whenever $\xi_0\in B_{r_1}$ and $0<s_*<s_1$, for which the rescaled difference $\widetilde G(\xi,s)=G\left(\xi_0\circ\delta_{\sqrt{s_*}}\xi,s_*s\right)$ on $B_1\times(1/2,2)$ satisfies $|\widetilde G|\le Cs_*$ and, by homogeneity,
        \begin{equation*}
        \cL_\Omega\widetilde G(\xi,s)
        =s_*(\cL_\Omega G)\left(\xi_0\circ\delta_{\sqrt{s_*}}\xi,s_*s\right)
        =O(s_*^2).
        \end{equation*}
        Uniform ellipticity of $\cL_\Omega$ on this fixed cylinder, interior $W^{2,q}$ estimates with $q>2n+2$, Sobolev embedding and rescaling then show that
        \begin{gather*}
        |\nabla_{\xi,s}\widetilde G(0,1)|
        \le C\left(\|\widetilde G\|_\infty+\|\cL_\Omega\widetilde G\|_\infty\right)
        \le C(s_*+s_*^2)\le Cs_*,\\
        |\nabla_HG(\xi_0,s_*)|\le C\sqrt{s_*},\quad
        |G_t(\xi_0,s_*)|+|G_s(\xi_0,s_*)|\le C .
        \end{gather*}
        Writing $\xi_0=(z_0,t_0)$ with $z_0=x_0+iy_0$, we have at $(\xi_0,s_*)$
        \begin{equation*}
        \begin{gathered}
            G_{x_j}=X_jG-2y_{0,j}G_t,\quad G_{y_j}=Y_jG+2x_{0,j}G_t,\\
            |\nabla_{\xi,s}G|\le|\nabla_HG|+(1+2|z_0|)|G_t|+|G_s|\le C,
        \end{gathered}
        \end{equation*}
        which together with $U=u-G$ and boundedness of $\nabla_\xi u$ on $B_{1/2}$ proves the first two estimates.

        Finally, for arbitrary $\xi_0\in\HH^n$ and $s_*>0$, uniform boundedness of $U_{\xi_0,\sqrt{s_*}}$ on $B_1\times(1/2,2)$ from \eqref{eq:extension-upper}, interior $W^{2,q}$ estimates for \eqref{siegeleq} with $q>2n+2$, Sobolev embedding and \eqref{rescaleomega} imply that
        \begin{equation*}
        s_*^{(n+2)/2}|U_w(\xi_0,s_*)|=|(\partial_w U_{\xi_0,\sqrt{s_*}})(0,1)|\le C'.
        \end{equation*}
    \end{proof}

    \subsection{Factorization of the quadratic form and rigidity}

    Plurisubharmonicity of $\log W$ controls the complex derivatives of the extension $W$: writing $W=F$ in $\B$ and $W=U$ in $\Omega$ in the notation of \eqref{eq:domain-operators}, one has in both domains
    \begin{equation*}
    \partial_i\mathcal L
    =\left(\mathcal L+\overline{\mathcal E}+\frac{\nu n}{2}\right)\partial_i
    \quad\text{for }1\le i\le n+1,
    \end{equation*}
    following in $\B$ from \eqref{eq:ball-commutators} with $b=n/2$, and in $\Omega$ from
    \begin{equation*}
    [\partial_i,\cD_\Omega]W
    =\sum_{j,k=1}^{n+1}(\partial_i M^\Omega_{jk})W_{j\bar k}
    =2\partial_{\bar w}(\partial_i W)
    =-\overline{\mathcal E}\partial_i W.
    \end{equation*}
    Differentiating $\mathcal L W=\frac{\kappa}{4} W^p$ therefore implies that
    \begin{equation}\label{derivjac}
        \mathcal J(\partial_i W)=0,\quad
        \mathcal J=\mathcal L+\overline{\mathcal E}+\frac{\nu n}{2}
        -\frac{p\kappa}{4}W^{p-1}.
    \end{equation}

    Let $\dd V$ denote Euclidean volume. For a complex-valued function $g$, define the weighted $(1,0)$ and $(0,1)$ gradient norms
    \begin{equation*}
    |\partial g|_M^2=\sum_{i,j=1}^{n+1} M_{ij}g_i\overline{g_j},\quad
    |\bar\partial g|_M^2=\sum_{i,j=1}^{n+1} M_{ij}g_{\bar j}\overline{g_{\bar i}}.
    \end{equation*}
    For real $g$ their common value is $\Gamma_M(g)=\sum_{i,j}M_{ij}g_i g_{\bar j}$, denoted by $\Gamma_\Omega(g)$ in \eqref{gammaomega}.

    \begin{proposition}\label{prop:square}
        Suppose $W>0$ satisfies $\mathcal L W=\frac{\kappa}{4} W^p$ and $\partial\bar\partial\log W\ge 0$ in either $\B$ or $\Omega$. Then for every complex-valued $g\in C_c^\infty$ supported in that domain,
        \begin{align}
            \int\bar g\,\mathcal J g\dd V
            ={}&\frac{n+2}{Q}\int|\bar\partial g-g\bar\partial\log W|_M^2\dd V
            +\frac{n}{Q}\int|\partial g-pg\partial\log W|_M^2\dd V\notag\\
            &+\frac{p}{n+1}\int(\cD\log W)|g|^2\dd V.\label{square}
        \end{align}
        Each of the three terms on the right-hand side is nonnegative. Moreover, for any smooth complex-valued $h$ and any real-valued cutoff $\chi\in C_c^\infty$,
        \begin{equation}\label{localize}
            \int\overline{\chi h}\,\mathcal J(\chi h)\dd V
            =\operatorname{Re}\int\chi^2\bar h\,\mathcal J h\dd V
            +\int\Gamma_M(\chi)|h|^2\dd V.
        \end{equation}
        In particular, $\mathcal J(\partial_i W)=0$ by \eqref{derivjac}.

        For $g=\chi h$, both identities remain valid if the real-valued cutoff $\chi$ is smooth and compactly supported in the closure of the domain, $h$ is smooth in the interior, and $h$ and $\mathcal J h$ are bounded on the interior portion of $\operatorname{supp}\chi$. In this case all integrals converge absolutely.
    \end{proposition}
    \begin{proof}
        \noindent\emph{Interior identities.}\enspace
        Setting $a=(n+2)/Q$, $b=n/Q$ and $\phi=\log W$, the divergence formulas
        \begin{equation*}
            \sum_{i,j}\partial_i(M_{ij}f_{\bar j})
            =\cD f-(n+1)\overline{\mathcal E}f,\quad
            \sum_{i,j}\partial_{\bar j}(M_{ij}f_i)
            =\cD f-(n+1)\mathcal E f
        \end{equation*}
        hold in both domains, and combining them with \eqref{eq:domain-operators} and \eqref{derivjac} shows that
        \begin{equation*}
        \mathcal J g=-\sum_{i,j}\big[a\,\partial_i(M_{ij}g_{\bar j})
                    +b\,\partial_{\bar j}(M_{ij}g_i)\big]+V_W g,
        \quad V_W=\frac{\nu n(n+2)}4-\frac{p\kappa}4W^{p-1}.
        \end{equation*}
        In particular, $\mathcal J$ is formally self-adjoint and
        \begin{equation}\label{eq:kinetic-J}
            \int\bar g\,\mathcal J g\dd V
            =\int\left(a|\bar\partial g|_M^2+b|\partial g|_M^2+V_W|g|^2\right)\dd V.
        \end{equation}

        To complete the squares, rewrite the drift in the equation for $\phi$ via the same divergence formulas and $W=e^\phi$:
        \begin{equation*}
        \begin{aligned}
            V_W&=p\left(\frac{\nu n^2}4-\frac{\mathcal L W}{W}\right)
             =p\,\Gamma_M(\phi)+p\,\cD\phi
                 -\frac{n+2}{2}(\mathcal E+\overline{\mathcal E})\phi\\
             &=p\,\Gamma_M(\phi)+\frac{p}{n+1}\cD\phi
                 +2a\operatorname{Re}\sum_{i,j}\partial_{\bar j}(M_{ij}\phi_i),
        \end{aligned}
        \end{equation*}
        where $p-2a=p/(n+1)$. Noting that $a/b$ equals the critical exponent $p$, integration by parts produces the two mixed terms
        \begin{equation*}
        \begin{aligned}
            2a\operatorname{Re}\int\sum_{i,j}\partial_{\bar j}(M_{ij}\phi_i)|g|^2\dd V
            &=-2a\operatorname{Re}\int\sum_{i,j}M_{ij}\phi_i(|g|^2)_{\bar j}\dd V\\
            &=-2\operatorname{Re}\int\sum_{i,j}M_{ij}\phi_i
               (a\bar g\,g_{\bar j}+bp\,g\,\overline{g_j})\dd V,
        \end{aligned}
        \end{equation*}
        and substituting this into \eqref{eq:kinetic-J} via $a+bp^2=p$ proves \eqref{square}, whose curvature term is nonnegative due to $M>0$ and $\partial\bar\partial\phi\ge0$.

        For any real cutoff $\chi$, the product rule shows that
        \begin{equation*}
        2\chi\,\mathcal J(\chi h)-\mathcal J(\chi^2h)-\chi^2\mathcal J h
        =\left(\cD(\chi^2)-2\chi\cD\chi\right)h=2\Gamma_M(\chi)h,
        \end{equation*}
        and integrating against $\bar h/2$ implies that
        \begin{equation*}
        \int\overline{\chi h}\,\mathcal J(\chi h)\dd V-\int\Gamma_M(\chi)|h|^2\dd V
        =\frac12\int\left(\bar h\,\mathcal J(\chi^2h)+\chi^2\bar h\,\mathcal J h\right)\dd V,
        \end{equation*}
        from which formal self-adjointness proves \eqref{localize}.

        \par\medskip\noindent\emph{Extension to the boundary.}\enspace
        Let $g=\chi h$ and set $\eta=\eta_L(d)$ for a smooth function $0\le\eta_L\le1$ satisfying
        \begin{equation*}
        \eta_L(t)=
        \begin{cases}
            0 & t\le e^{-2L},\\
            1 & t\ge e^{-L},
        \end{cases}
        \quad |t\eta_L'(t)|\le C/L.
        \end{equation*}
        Near $d=0$ on $\operatorname{supp}\chi$, the level sets of $d$ have uniformly bounded area and $|\nabla d|$ is bounded away from zero; combining $\Gamma_M(d)=d(1-\nu d)\le d$ from the calculation preceding \eqref{eq:conjugation} with the coarea formula shows that
        \begin{equation*}
        \int_{\operatorname{supp}\chi}\Gamma_M(\eta)\dd V
        \le\frac{C}{L^2}\int_{e^{-2L}}^{e^{-L}}\frac{\dd t}{t}=\frac{C}{L}.
        \end{equation*}

        Applying \eqref{eq:kinetic-J} to $\eta\chi$ shows that
        \begin{equation*}
        \int\eta\chi\,\mathcal J(\eta\chi)\dd V
        +\frac{p\kappa}4\int W^{p-1}(\eta\chi)^2\dd V
        =\int\left(\Gamma_M(\eta\chi)+\frac{\nu n(n+2)}4(\eta\chi)^2\right)\dd V
        \le C,
        \end{equation*}
        where both terms on the left are nonnegative by \eqref{square}, and using
        \begin{equation*}
        (\eta\chi)^2\Gamma_M(\phi)
        \le 2|\bar\partial(\eta\chi)-\eta\chi\bar\partial\phi|_M^2
           +2\Gamma_M(\eta\chi),
        \end{equation*}
        Fatou's lemma implies that
        \begin{equation*}
        \int\chi^2\left(W^{p-1}+\Gamma_M(\phi)+\cD\phi\right)\dd V<\infty.
        \end{equation*}
        Furthermore, \eqref{localize} and boundedness of $h$ and $\mathcal J h$ show that
        \begin{equation*}
        \int\overline{\eta g}\,\mathcal J(\eta g)\dd V
        =\operatorname{Re}\int(\eta\chi)^2\bar h\,\mathcal J h\dd V
         +\int\Gamma_M(\eta\chi)|h|^2\dd V\le C,
        \end{equation*}
        from which $|g|\le C|\chi|$, \eqref{eq:kinetic-J} and Fatou's lemma imply $\int\left(|\bar\partial g|_M^2+|\partial g|_M^2\right)\dd V<\infty$; in particular $\bar g\,\mathcal J g\in L^1$, as the product rule and $\chi\partial h=\partial g-h\partial\chi$ on $\operatorname{supp}\chi$ imply that
        \begin{equation*}
        |\bar g\,\mathcal J g|\le C(1+|\partial g|_M+|\bar\partial g|_M).
        \end{equation*}

        For $f=g,\chi$ one has
        \begin{equation*}
        \int|\partial(\eta f)-\partial f|_M^2\dd V
        \le 2\int(1-\eta)^2|\partial f|_M^2\dd V
           +2\int |f|^2\Gamma_M(\eta)\dd V\to0,
        \end{equation*}
        and similarly for $\bar\partial$. Since $|g|^2\Gamma_M(\phi)$ is
        integrable, the two first-order expressions inside the norms in
        \eqref{square}, with $g$ replaced by $\eta g$, converge strongly
        in the corresponding weighted $L^2$ spaces. Their squared norms
        therefore converge in $L^1(\ud V)$. The potential and curvature
        terms converge by dominated convergence, since $|V_W||g|^2$ and
        $(\cD\phi)|g|^2$ are integrable. Testing the divergence form of $\mathcal J g$ against $\eta^2\bar g$ shows that
        \begin{equation*}
        \begin{aligned}
        \int\eta^2\bar g\,\mathcal J g\dd V
        &=\int\eta^2\left(a|\bar\partial g|_M^2+b|\partial g|_M^2+V_W|g|^2\right)\dd V\\
        &\quad+2\int\eta\bar g\sum_{i,j}M_{ij}\left(a\eta_i g_{\bar j}+b g_i\eta_{\bar j}\right)\dd V,
        \end{aligned}
        \end{equation*}
        and Cauchy--Schwarz followed by passage to the limit implies that
        \begin{gather*}
        \left|\int\eta\bar g\sum_{i,j}M_{ij}\left(a\eta_i g_{\bar j}+b g_i\eta_{\bar j}\right)\dd V\right|^2
        \le\int |g|^2\Gamma_M(\eta)\dd V\int\left(a|\bar\partial g|_M^2+b|\partial g|_M^2\right)\dd V\to0,\\
        \begin{aligned}
        \int\bar g\,\mathcal J g\dd V
        &=\lim_{L\to\infty}\int\eta^2\bar g\,\mathcal J g\dd V\\
        &=\int\left(a|\bar\partial g|_M^2+b|\partial g|_M^2+V_W|g|^2\right)\dd V
        =\lim_{L\to\infty}\int\overline{\eta g}\,\mathcal J(\eta g)\dd V,
        \end{aligned}
        \end{gather*}
        where the last equality follows from \eqref{eq:kinetic-J}.
    \end{proof}

    \begin{remark}
        Endowing the trivial holomorphic line bundle with the Hermitian metric $H_W=W^{1-p}$ in the standard frame, its Chern connection has components $\nabla'=\partial+\partial\log H_W$ and $\nabla''=\bar\partial$, in terms of which
        \begin{equation*}
        W\nabla''(g/W)=\bar\partial g-g\bar\partial\log W,\quad
        W\nabla'(g/W)=\partial g-pg\partial\log W,
        \end{equation*}
        and by \eqref{eq:kahler-trace} the curvature $\Theta_W=-\partial\bar\partial\log H_W$ satisfies
        \begin{equation*}
        i\Theta_W=(p-1)i\partial\bar\partial\log W,\quad
        \operatorname{tr}_{\omega_d}(i\Theta_W)=(p-1)d\,\cD\log W.
        \end{equation*}
        Both squares in \eqref{square} vanish if and only if $g/W$ is parallel, in which case its squared norm $|g|^2/W^{p+1}$ is constant; moreover, the curvature is compatible with the Cayley transform in view of $H_U=|(1+w)/2|^2(H_F\circ\mathscr C)$, which implies that $\Theta_U=\mathscr C^*\Theta_F$.
    \end{remark}

    \begin{lemma}\label{flat}
        Under the hypotheses of Proposition~\ref{prop:square}, suppose $\cD\log W\equiv0$. Then the boundary trace on $\HH^n$, taken in the Siegel coordinates of \eqref{eq:cayley-interior}, has the form
        \begin{equation}\label{bubbles}
            u=\left(\frac{4n^2}{\kappa}\right)^{n/2}u_{\lambda,\eta}
            \quad\text{for }\lambda>0,\ \eta\in\HH^n,
        \end{equation}
        where $u_{\lambda,\eta}$ is given by \eqref{eq:jl-bubbles}.
    \end{lemma}
    \begin{proof}
        From $M>0$ and $\partial\bar\partial\log W\ge0$, the condition $\cD\log W=0$ implies $\partial\bar\partial\log W\equiv0$, which in either domain means that $\log F$ is pluriharmonic on $\B$ via $U=\Lambda^n(F\circ\mathscr C)$ and the pluriharmonicity of $\log\Lambda$. Writing $F=|g|^{-n}$ for a nowhere-vanishing holomorphic function $g$ on $\B$, \eqref{eq:holomorphic-power} and $np=n+2$ turn $\cL_{n/2}F=\frac{\kappa}{4}F^p$ into
        \begin{equation*}
        |g-\mathcal E g|^2=|\partial g|^2+\frac{\kappa}{n^2}.
        \end{equation*}
        Holomorphicity of $g$ and application of $\sum_k\partial_k\partial_{\bar k}$ show that
        \begin{equation*}
        \sum_{i,k}|g_{ik}|^2
        =\sum_k|\partial_k(g-\mathcal E g)|^2
        =\sum_k\left|\sum_i Z_i g_{ik}\right|^2
        \le |Z|^2\sum_{i,k}|g_{ik}|^2,
        \end{equation*}
        from which $|Z|<1$ implies that all $g_{ik}$ vanish, making $g$ affine of the form
        \begin{equation*}
        g(Z)=g(0)(1-\beta\cdot Z),\quad
        |g(0)|^2(1-|\beta|^2)=\frac{\kappa}{n^2},\quad |\beta|<1.
        \end{equation*}
        With $w(z,t)=|z|^2-it$, setting
        \begin{gather*}
        \bar a=\frac{\beta'}{1+\beta_{n+1}},\quad
        \lambda=\frac{\sqrt{1-|\beta|^2}}{|1+\beta_{n+1}|},\quad
        \eta=\left(a,\,\Im\frac{1-\beta_{n+1}}{1+\beta_{n+1}}\right)\in\HH^n,\\
        (1+w(\xi))(1-\beta\cdot\mathscr C(\xi))
        =(1+\beta_{n+1})\left(\lambda^2+w(\eta^{-1}\circ\xi)\right)
        \end{gather*}
        and noting that $|g(0)(1+\beta_{n+1})|=\sqrt{\kappa}/(n\lambda)$, substitution into $u(\xi)=\Lambda(\xi)^n|g(\mathscr C(\xi))|^{-n}$ proves \eqref{bubbles}.
    \end{proof}

    \section{Two-sided bounds and removability}\label{sec:entire}

    The upper bound in Theorem~\ref{thm:growth} is proved below by ruling out concentration at a Jerison--Lee bubble: following Jungang Li \cite{Li26}, we test the equation on $\sph$ against a first spherical harmonic and control the cutoff error introduced by localization on a punctured ball, after which the Pohozaev identity and B\^ocher's theorem imply the lower bound at a nonremovable singularity.

    \subsection{Modulation and the first spherical harmonics}

    By translation and dilation we may take $u_{1,0}$ as the reference bubble, and using $\Lambda^n=2^n u_{1,0}$ we normalize $u$ by
    \begin{equation*}
        g\circ\mathscr C:=\frac{u}{u_{1,0}}
        =\frac{\Lambda^n}{u_{1,0}}(v_S\circ\mathscr C)=2^n(v_S\circ\mathscr C),
    \end{equation*}
    so that $g=2^n v_S$ and $g\equiv1$ for the reference bubble. Using $Q=n(p+1)$ and $2^{n(p-1)}=4$ in \eqref{eq:cayley-intertwining}, we obtain
    \begin{equation}\label{eq:bubble-intertwining}
        \mathscr C^*\dd\sigma_S=\frac{2^{Q-1}}{|\sph|}u_{1,0}^{p+1}\dd\xi,\quad -\Delta_{\HH}u-4n^2u^p=4u_{1,0}^p\left(4\cA g-n^2g^p\right)\circ\mathscr C.
    \end{equation}

    Writing $\|\cdot\|_q=\|\cdot\|_{L^q(\sph)}$ throughout this subsection, let $\mathcal H_1$ denote the real span of the real and imaginary parts of $Z_1,\dots,Z_{n+1}$ restricted to $\sph$; the eigenvalue $pn^2/4$ in \eqref{eq:sphere-eigenvalue} occurs if and only if $(j,k)=(1,0),(0,1)$, and the density argument of \eqref{eq:boundary-inverse} shows that
    \begin{equation}\label{eq:sph-kernel}
        \ker(4\cA-pn^2)=\mathcal H_1
    \end{equation}
    in the space of real-valued $L^1(\sph)$ functions in the distributional sense.

    \begin{lemma}\label{lem:modulate}
        Suppose $u_j\ge0$ converges locally uniformly to $u_{1,0}$ on $\HH^n$. Define $g_j(\mathscr C(\eta))=u_j(\eta)/u_{1,0}(\eta)$ and assume
        \begin{equation}\label{eq:modulation-input}
            \|g_j-1\|_{L^1(\sph)}\to0.
        \end{equation}
        Then there exist $\xi_j\to0$ in $\HH^n$ and $r_j\to1$ such that, after replacing $u_j$ by $r_j^n u_j(\xi_j\circ\delta_{r_j}\,\cdot)$, the corresponding quotients $g_j$ still converge to $1$ locally uniformly on $\sph\setminus\{P_-\}$ and satisfy
        \begin{equation}\label{eq:orthogonality}
            \int_{\sph}(g_j-1)Y\dd\sigma_S=0\quad\text{for all }Y\in\mathcal H_1
        \end{equation}
        for all sufficiently large $j$.
    \end{lemma}
    \begin{proof}
        By \eqref{eq:modulation-input} and the change of variables in \eqref{eq:bubble-intertwining}, for all large $j$,
        \begin{equation*}
            \int_{\HH^n}u_j u_{1,0}^p\dd\xi
            =\frac{|\sph|}{2^{Q-1}}\|g_j\|_1<\infty.
        \end{equation*}
        Fix a compact neighborhood $K$ of $(0,0)$ in $\HH^n\times\R$ and write $(\widetilde z,\widetilde t)=\eta^{-1}\circ\xi$. Uniformly for $(\eta,\tau)\in K$, the quantity $(e^{2\tau}+|\widetilde z|^2)^2+\widetilde t^{\,2}$ is comparable to $1+\rho(\xi)^4$ and its parameter derivatives are $O_K(1+\rho(\xi)^4)$. Differentiating \eqref{eq:jl-bubbles}, we obtain
        \begin{equation*}
            u_{e^\tau,\eta}^p+|\nabla_{\eta,\tau}(u_{e^\tau,\eta}^p)|\le C_K u_{1,0}^p.
        \end{equation*}
        For $(\eta,\tau)\in K$ with $\eta=(a,s)$, put
        \begin{equation*}
        J_j(\eta,\tau)=\int_{\HH^n}u_j u_{e^\tau,\eta}^p\dd\xi,\quad
        J_0(\eta,\tau)=\int_{\HH^n}u_{1,0} u_{e^\tau,\eta}^p\dd\xi.
        \end{equation*}
        The preceding bound justifies differentiation under the integral sign by dominated convergence. Thus $J_j,J_0\in C^1(K)$, and by \eqref{eq:modulation-input},
        \begin{equation*}
        \sup_K|J_j-J_0|
        \le C_K\int_{\HH^n}|u_j-u_{1,0}|u_{1,0}^p\dd\xi
        =\frac{C_K|\sph|}{2^{Q-1}}\|g_j-1\|_1\to0.
        \end{equation*}
        All bubbles have the same $L^{p+1}(\HH^n)$ norm. Hence by H\"older's inequality, $J_0(\eta,\tau)\le J_0(0,0)$, with equality only if the two bubbles are proportional and thus identical. Comparing their centers and maximum values, we find $\eta=0$ and $e^{-n\tau}=1$.

        Let $(\xi_j,\log r_j)$ be a maximum point of $J_j$ on $K$. As $J_j\to J_0$ uniformly on $K$ and $J_0$ attains its maximum only at $(0,0)$, we have $(\xi_j,\log r_j)\to(0,0)$. In particular, the maximum is attained in the interior of $K$ for all large $j$.

        With $\xi=(z,t)$, $w=|z|^2-it$ and $Z=\mathscr C(\xi)$, the group law and \eqref{eq:jl-bubbles} imply that
        \begin{equation*}
        \frac1n\log u_{e^\tau,\eta}(\xi)
        =\tau-\log\left|e^{2\tau}+w+|a|^2-2z\cdot\bar a+is\right|,
        \end{equation*}
        and substituting $Z'=2z/(1+w)$ and $Z_{n+1}=2/(1+w)-1$ produces the first variation
        \begin{equation*}
        \left.\frac1n\frac{d}{d\varepsilon}\right|_{\varepsilon=0}
        \log u_{e^{\varepsilon\tau},(\varepsilon a,\varepsilon s)}(\xi)
        =\tau-\Re\frac{2\tau-2z\cdot\bar a+is}{1+w}
        =\Re(Z'\cdot\bar a)+\frac{s}{2}\Im Z_{n+1}-\tau\Re Z_{n+1},
        \end{equation*}
        which ranges over $\mathcal H_1$ as $a,s,\tau$ vary. Setting $\widetilde u_j(\xi)=r_j^n u_j(\xi_j\circ\delta_{r_j}\xi)$, a change of variables shows that
        \begin{equation*}
        \int_{\HH^n}\widetilde u_j u_{e^\tau,\eta}^p\dd\xi
        =J_j\left(\xi_j\circ\delta_{r_j}\eta,\log r_j+\tau\right),
        \end{equation*}
        whose right-hand side has a local maximum at $(0,0)$; differentiating the left-hand side along the direction associated with $Y\in\mathcal H_1$ and applying \eqref{eq:cayley-intertwining} to the new quotient implies that
        \begin{equation*}
        0=np\int_{\HH^n}\widetilde u_j u_{1,0}^p(Y\circ\mathscr C)\dd\xi
        =\frac{np|\sph|}{2^{Q-1}}\int_\sph g_jY\dd\sigma_S,
        \end{equation*}
        which proves \eqref{eq:orthogonality} due to $\int_\sph Y\dd\sigma_S=0$, and $\xi_j\to0$ together with $r_j\to1$ preserves local uniform convergence to $1$ on $\sph\setminus\{P_-\}$.
    \end{proof}

    In both applications of Lemma~\ref{lem:modulate}, the nonnegative quotients $g_j$ converge to $1$ locally uniformly off $P_-$ and satisfy
    \begin{equation}\label{eq:spherical-source}
        4\cA g_j=n^2g_j^p+E_j\quad\text{in }\mathscr D'(\sph),\quad
        g_j\in L^p(\sph),\quad E_j\in L^1(\sph).
    \end{equation}
    When $\sup_j\|E_j\|_1<\infty$, \eqref{eq:modulation-input} follows automatically: testing \eqref{eq:spherical-source} against $1$ shows that
    \begin{gather*}
    n^2\int_\sph g_j\dd\sigma_S=4\int_\sph g_j\cA(1)\dd\sigma_S
    =\int_\sph(n^2g_j^p+E_j)\dd\sigma_S,\\
    \|g_j\|_p^p=\|g_j\|_1-\frac1{n^2}\int_\sph E_j\dd\sigma_S
    \le\|g_j\|_p+\frac1{n^2}\|E_j\|_1,
    \end{gather*}
    implying $\sup_j\|g_j\|_p<\infty$ via $p>1$, after which H\"older's inequality bounds
    \begin{equation}\label{eq:modulation-cap}
    \|g_j-1\|_{L^1(B_s^S(P_-))}\le C s^{Q(1-1/p)},
    \end{equation}
    and uniform convergence on the complement proves \eqref{eq:modulation-input} upon letting $j\to\infty$ and then $s\downarrow0$.

    \begin{lemma}\label{lem:remainder}
        Suppose $g_j\ge0$ satisfies \eqref{eq:spherical-source} and \eqref{eq:orthogonality}, and $g_j\to1$ locally uniformly on $\sph\setminus\{P_-\}$. Set
        \begin{equation*}
        Y_*(Z)=-\Re Z_{n+1},\quad R_j=g_j^p-1-p(g_j-1).
        \end{equation*}
        Then there exist $\epsilon_j\to0$ such that for all large $j$,
        \begin{equation}\label{eq:moment-balance}
            \left|n^2\|R_j\|_1+\int_{\sph}Y_*E_j\dd\sigma_S\right|\le\epsilon_j\|E_j\|_1.
        \end{equation}
        In particular, if $E_j=0$ for every $j$, then $g_j=1$ almost everywhere on $\sph$ for all sufficiently large $j$.
    \end{lemma}
    \begin{proof}
        We first claim that
        \begin{equation}\label{eq:l1-coercivity}
            \|w\|_1\le C\|(4\cA-pn^2)w\|_1
            \quad\text{for }w\perp\mathcal H_1\text{ with }w,\cA w\in L^1(\sph).
        \end{equation}
        By Section~\ref{sec:green}, $K$ is compact on $L^1(\sph)$. To see that it preserves the closed subspace $\mathcal H_1^\perp$, take $f\perp\mathcal H_1$ and test $\cA Kf=f$ in \eqref{eq:boundary-inverse} against $Y\in\mathcal H_1$. We obtain
        \begin{equation*}
        \frac{pn^2}{4}\int_\sph (Kf)Y\dd\sigma_S
        =\int_\sph (Kf)\cA Y\dd\sigma_S=\int_\sph fY\dd\sigma_S=0.
        \end{equation*}
        If $w\perp\mathcal H_1$ and $w=\frac{pn^2}{4}Kw$, then $4\cA w=pn^2w$, whence $w=0$ by \eqref{eq:sph-kernel}. By the Fredholm alternative \cite[Theorem~6.6]{Brezis11}, $\operatorname{Id}-\frac{pn^2}{4}K$ has a bounded inverse on $\mathcal H_1^\perp$. Now \eqref{eq:l1-coercivity} follows by writing, in view of \eqref{eq:boundary-inverse},
        \begin{equation*}
        \left(\operatorname{Id}-\frac{pn^2}{4}K\right)w=\frac14 K(4\cA-pn^2)w.
        \end{equation*}

        Rewriting \eqref{eq:spherical-source} as
        \begin{equation}\label{eq:linearized-defect}
            (4\cA-pn^2)(g_j-1)=n^2R_j+E_j,
        \end{equation}
        it follows from \eqref{eq:orthogonality} and \eqref{eq:l1-coercivity} that
        \begin{equation*}
        \|g_j-1\|_1\le C\left(\|R_j\|_1+\|E_j\|_1\right).
        \end{equation*}
        Testing \eqref{eq:linearized-defect} against $Y_*\in\mathcal H_1$ shows that
        \begin{equation*}
        \int_\sph Y_*(n^2R_j+E_j)\dd\sigma_S
        =\int_\sph(g_j-1)(4\cA-pn^2)Y_*\dd\sigma_S=0,
        \end{equation*}
        and convexity ensures $R_j\ge0$, from which
        \begin{equation*}
        n^2\|R_j\|_1+\int_\sph Y_*E_j\dd\sigma_S
        =n^2\int_\sph(1-Y_*)R_j\dd\sigma_S.
        \end{equation*}
        Observing that $1-Y_*(Z)=1+\Re Z_{n+1}\ge0$ vanishes only at $P_-$, fix $0<\tau<1/2$: uniform convergence to $1$ and Taylor's formula imply $R_j\le o_\tau(1)|g_j-1|$ on $\{1-Y_*\ge\tau\}$, whereas $(1-Y_*)R_j\le\tau R_j$ on the remaining cap, showing that
        \begin{equation*}
        0\le\int_\sph(1-Y_*)R_j\dd\sigma_S
        \le \tau\|R_j\|_1+o_\tau(1)\left(\|R_j\|_1+\|E_j\|_1\right).
        \end{equation*}
        Setting $\tau=1/4$ and using $|Y_*|\le1$ bounds $\|R_j\|_1\le C\|E_j\|_1$ for large $j$ by absorption, after which for arbitrary $0<\tau<1/2$ one has
        \begin{equation*}
        0\le n^2\|R_j\|_1+\int_\sph Y_*E_j\dd\sigma_S
        =n^2\int_\sph(1-Y_*)R_j\dd\sigma_S
        \le \left(C\tau+o_\tau(1)\right)\|E_j\|_1;
        \end{equation*}
        letting $j\to\infty$ and then $\tau\downarrow0$ proves \eqref{eq:moment-balance}, and when $E_j=0$ one has $\|R_j\|_1=0$ for large $j$, implying $g_j=1$ almost everywhere by strict convexity.
    \end{proof}

\begin{corollary}[Isolation of bubbles]\label{isolation}
    Let $S_k\subset\HH^n$ be finite sets with
    \begin{equation*}
    \inf_{\xi\in S_k}\rho(\xi)\to\infty,
    \quad \inf\varnothing=\infty.
    \end{equation*}
    Suppose $u_k>0$ solves \eqref{eq:cr-yamabe} in $\HH^n\setminus S_k$ and
    \begin{equation*}
    u_k\to u_{\lambda,\eta}
    \quad\text{locally uniformly in }\HH^n.
    \end{equation*}
    Then, for all sufficiently large $k$,
    \begin{equation*}
    u_k=u_{\lambda_k,\eta_k}
    \quad\text{in }\HH^n\setminus S_k
    \end{equation*}
    for some $\lambda_k>0$ and $\eta_k\in\HH^n$. In particular, every point of $S_k$ is removable.
\end{corollary}
\begin{proof}
    After translating and dilating to normalize the limit to $u_{1,0}$, define $g_k\circ\mathscr C=u_k/u_{1,0}$, which converges to $1$ locally uniformly on $\sph\setminus\{P_-\}$; finiteness of $\{P_-\}\cup\mathscr C(S_k)$ and Lemma~\ref{caps} applied to $2^{-n}g_k$ verify \eqref{eq:spherical-source} with $E_k=0$, and \eqref{eq:modulation-cap} together with local uniform convergence implies that $\|g_k-1\|_1\to0$.

    Choosing $\xi_k\to0$ and $r_k\to1$ from Lemma~\ref{lem:modulate} and setting
    \begin{equation*}
    \widetilde u_k(\eta)=r_k^n u_k(\xi_k\circ\delta_{r_k}\eta),\quad
    \widetilde S_k=\delta_{1/r_k}(\xi_k^{-1}\circ S_k),\quad
    \widetilde g_k\circ\mathscr C=\frac{\widetilde u_k}{u_{1,0}},
    \end{equation*}
    each $\widetilde u_k$ solves \eqref{eq:cr-yamabe} off the finite set $\widetilde S_k$, where
    \begin{equation*}
    \inf_{\eta\in\widetilde S_k}\rho(\eta)
    \ge\frac{\inf_{\xi\in S_k}\rho(\xi)-\rho(\xi_k)}{r_k}\to\infty.
    \end{equation*}
    By Lemma~\ref{lem:modulate} one has $\widetilde g_k-1\perp\mathcal H_1$ and $\widetilde g_k\to1$ locally uniformly off $P_-$, and applying Lemma~\ref{caps} to $2^{-n}\widetilde g_k$ shows that
    \begin{equation*}
    \widetilde g_k\in L^p(\sph),\quad 4\cA\widetilde g_k=n^2\widetilde g_k^p\quad\text{in }\mathscr D'(\sph);
    \end{equation*}
    hence $\widetilde g_k=1$ almost everywhere for all large $k$ by Lemma~\ref{lem:remainder}. By continuity, $\widetilde u_k=u_{1,0}$ off $\widetilde S_k$. Undoing the translation and dilation proves the assertion.
\end{proof}

    \subsection{Upper bounds near singularities}

    \begin{proposition}\label{prop:finite-bound}
        Let $S_0\subset\HH^n$ be finite and nonempty, and let $u>0$ solve $-\Delta_{\HH} u=\kappa u^p$ in $\HH^n\setminus S_0$ with $\kappa>0$. If at least one point of $S_0$ is a nonremovable singularity, then
        \begin{equation}\label{eq:finite-upper}
            u(\xi)\le C\,d_H(\xi,S_0)^{-n}
            \quad\text{for all }\xi\in\HH^n\setminus S_0,\quad
            d_H(\xi,S_0):=\min_{\eta\in S_0}\rho(\eta^{-1}\circ\xi),
        \end{equation}
        where $C$ depends only on $n$ and $\kappa$ and is independent of the cardinality and configuration of $S_0$.
    \end{proposition}
    \begin{proof}
        Multiplying $u$ by $(\kappa/(4n^2))^{n/2}$ reduces the claim to \eqref{eq:cr-yamabe}. If the bound fails, there are solutions $u_j$ as above with singular sets $S_j$ and points $\xi_j\in\HH^n\setminus S_j$ such that
        \begin{equation*}
        d_j u_j(\xi_j)^{1/n}\to\infty,\quad d_j=d_H(\xi_j,S_j).
        \end{equation*}

        Applying the point-selection lemma of Pol\'a\v{c}ik, Quittner and Souplet \cite[Lemma~5.1]{PQS07}, let $y_j$ maximize
        \begin{equation*}
        f_j(y)=\left(d_j/2-d_H(\xi_j,y)\right)u_j(y)^{1/n}
        \quad\text{on }\overline{B_{d_j/2}(\xi_j)}.
        \end{equation*}
        Vanishing of $f_j$ on the boundary implies $r_j=d_j/2-d_H(\xi_j,y_j)>0$, and with $\mu_j=u_j(y_j)^{-1/n}$ one has
        \begin{equation*}
        \frac{r_j}{\mu_j}=f_j(y_j)\ge f_j(\xi_j)=\frac{d_j}{2}u_j(\xi_j)^{1/n}\to\infty,
        \end{equation*}
        from which $\mu_j=o(r_j)$ and $\mu_j=o(d_j)$. For any fixed $R>0$ and large $j$, one has $\mu_j R<r_j$ and
        \begin{equation*}
        (r_j-\mu_j R)u_j(y_j\circ\delta_{\mu_j}\xi)^{1/n}
        \le f_j(y_j\circ\delta_{\mu_j}\xi)\le r_j u_j(y_j)^{1/n}
        \quad\text{for }\xi\in B_R,
        \end{equation*}
        so the rescaled function $\widetilde u_j(\xi)=\mu_j^n u_j(y_j\circ\delta_{\mu_j}\xi)$ solves \eqref{eq:cr-yamabe} on $B_R$ and satisfies
        \begin{equation*}
        1=\widetilde u_j(0)\le\sup_{B_R}\widetilde u_j
        \le\left(1-\frac{\mu_jR}{r_j}\right)^{-n}\to1.
        \end{equation*}
        By \eqref{eq:annular-estimates} on $B_R\Subset B_{2R}$, $\inf_{B_R}\widetilde u_j\ge c_R>0$ and $\|\widetilde u_j\|_{C^k(B_R)}\le C_k$ hold uniformly in $j$ for each $k$, and a diagonal subsequence satisfies
        \begin{equation}\label{eq:blowup-limit}
            \mu_j^n u_j(y_j\circ\delta_{\mu_j}\,\cdot)\to u_\infty
            \quad\text{in }C^\infty_{\mathrm{loc}}(\HH^n),\quad
            u_\infty(0)=\sup_{\HH^n}u_\infty=1,
        \end{equation}
        where $u_\infty$ solves \eqref{eq:cr-yamabe} on $\HH^n$.

        By the classification of positive entire solutions \cite{CLMR23,Li26,LLM26}, $u_\infty$ is a Jerison--Lee bubble $u_{\lambda,\eta}$, whose unique maximum $\lambda^{-n}$ at $\eta$ combines with \eqref{eq:blowup-limit} to fix $\eta=0$, $\lambda=1$ and $u_\infty=u_{1,0}$; meanwhile the rescaled singular sets escape every compact set in view of
        \begin{equation*}
        \inf_{\eta\in S_j}\rho\left(\delta_{1/\mu_j}(y_j^{-1}\circ\eta)\right)
        =\frac{d_H(y_j,S_j)}{\mu_j}
        \ge\frac{d_j-d_H(y_j,\xi_j)}{\mu_j}
        \ge\frac{d_j}{2\mu_j}\to\infty,
        \end{equation*}
        and Corollary~\ref{isolation} then implies that every point of $S_j$ is removable for large $j$, a contradiction.
    \end{proof}

    \begin{proposition}\label{prop:upper}
        Every positive solution $u$ of \eqref{eq:cr-yamabe} in $B_2\setminus\{0\}$ satisfies
        \begin{equation*}
        \sup_{0<\rho(\xi)<1}\rho(\xi)^n u(\xi)<\infty.
        \end{equation*}
    \end{proposition}
    \begin{proof}
        Suppose that $\rho(\xi_j)u(\xi_j)^{1/n}\to\infty$ along a sequence $\xi_j\to0$. Choose $\chi_0\in C_c^\infty(B_{3/2})$ with $0\le\chi_0\le1$ and $\chi_0=1$ near $\overline{B_1}$, and put $\chi=\chi_0^n$ so that $\chi^p=\chi_0^{n+2}$ is smooth. Extending $u_\chi=\chi u$ by zero and applying Lemma~\ref{caps} at $0$, we obtain
        \begin{equation}\label{eq:forced-equation}
            \begin{gathered}
                -\Delta_{\HH} u_\chi=4n^2u_\chi^p+f\quad\text{in }\mathscr D'(\HH^n),\\
                f=4n^2(\chi-\chi^p)u^p-u\Delta_{\HH}\chi-2\nabla_H\chi\cdot\nabla_Hu
                \in C_c^\infty(B_{3/2}\setminus\overline{B_1}).
            \end{gathered}
        \end{equation}

        Taking $d_j=\rho(\xi_j)/2$, for which $u_\chi=u$ on $B_{d_j}(\xi_j)$ when $j$ is large, repeating the selection argument of \eqref{eq:blowup-limit} on $B_{d_j}(\xi_j)$ together with the entire classification \cite{CLMR23,Li26,LLM26} produces $y_j\in B_{d_j/2}(\xi_j)$ and $\mu_j=o(d_j)$ along a subsequence for which
        \begin{equation}\label{eq:normalized-bubble}
            \mu_j^n u_\chi(y_j\circ\delta_{\mu_j}\,\cdot)
            \to u_{1,0}
            \quad\text{in }C^\infty_{\mathrm{loc}}(\HH^n),
        \end{equation}
        with $\rho(y_j)\asymp d_j\to0$ in particular.

        For $a\in\HH^n$ and $\lambda>0$, put $\mathscr C_{\lambda,a}(\xi)=\mathscr C(\delta_{1/\lambda}(a^{-1}\circ\xi))$ and define $g_{\lambda,a},E_{\lambda,a}$ vanishing near $P_-$ by
        \begin{equation*}
        g_{\lambda,a}\circ\mathscr C_{\lambda,a}=\frac{u_\chi}{u_{\lambda,a}},\quad
        E_{\lambda,a}\circ\mathscr C_{\lambda,a}=\frac{f}{4u_{\lambda,a}^p}.
        \end{equation*}
        Translating and dilating \eqref{eq:bubble-intertwining} shows that $\mathscr C_{\lambda,a}^*\dd\sigma_S=\frac{2^{Q-1}}{|\sph|}u_{\lambda,a}^{p+1}\dd\xi$, and integrability $u_\chi^p\in L^1(\HH^n)$ from Lemma~\ref{caps} implies that
        \begin{equation}\label{eq:localized-norms}
        \begin{aligned}
        \frac{|\sph|}{2^{Q-1}}\|g_{\lambda,a}\|_{L^p(\sph)}^p
        &=\int_{\HH^n}\left(\frac{u_\chi}{u_{\lambda,a}}\right)^p u_{\lambda,a}^{p+1}\dd\xi
        =\int_{\HH^n}u_{\lambda,a}u_\chi^p\dd\xi<\infty,\\
        \frac{4|\sph|}{2^{Q-1}}\|E_{\lambda,a}\|_{L^1(\sph)}
        &=\int_{\HH^n}u_{\lambda,a}|f|\dd\xi=O(\lambda^n),
        \end{aligned}
        \end{equation}
        uniformly for $a\in B_{1/2}$ and $0<\lambda\le1$ by \eqref{eq:jl-bubbles}, as $\rho(a^{-1}\circ\xi)\ge1/2$ on $\operatorname{supp}f$. Applying the operator identity in \eqref{eq:bubble-intertwining} by duality to \eqref{eq:forced-equation} shows that
        \begin{equation*}
        4u_{\lambda,a}^p\left(4\cA g_{\lambda,a}-n^2g_{\lambda,a}^p\right)\circ\mathscr C_{\lambda,a}
        =-\Delta_{\HH}u_\chi-4n^2u_\chi^p=f,
        \end{equation*}
        from which it follows that
        \begin{equation}\label{eq:localized-equation}
        4\cA g_{\lambda,a}=n^2g_{\lambda,a}^p+E_{\lambda,a}\quad\text{in }\mathscr D'(\sph).
        \end{equation}

        By \eqref{eq:normalized-bubble},
        \begin{equation*}
        g_{\mu_j,y_j}(\mathscr C(\eta))
        =\frac{\mu_j^n u_\chi(y_j\circ\delta_{\mu_j}\eta)}{u_{1,0}(\eta)}
        \to1\quad\text{locally uniformly for }\eta\in\HH^n,
        \end{equation*}
        and $\|E_{\mu_j,y_j}\|_{L^1(\sph)}=O(\mu_j^n)$ combined with \eqref{eq:modulation-cap} implies that $\|g_{\mu_j,y_j}-1\|_{L^1(\sph)}\to0$. Applying Lemma~\ref{lem:modulate} to \eqref{eq:normalized-bubble} produces $\xi'_j\to0$ and $r_j\to1$; setting $a_j=y_j\circ\delta_{\mu_j}\xi'_j$ and $\lambda_j=\mu_j r_j$, the group law $y_j\circ\delta_{\mu_j}(\xi'_j\circ\delta_{r_j}\eta)=a_j\circ\delta_{\lambda_j}\eta$ ensures that $g_j=g_{\lambda_j,a_j}$ satisfies
        \begin{equation*}
        g_j\to1\quad\text{locally uniformly on }\sph\setminus\{P_-\},\quad
        \int_\sph(g_j-1)Y\dd\sigma_S=0\quad\text{for all }Y\in\mathcal H_1.
        \end{equation*}
        Due to $d_H(a_j,y_j)=o(\mu_j)$ and $\lambda_j/\mu_j\to1$, both $a_j$ and $\lambda_j$ tend to $0$, and \eqref{eq:localized-norms} together with \eqref{eq:localized-equation} verifies \eqref{eq:spherical-source} with $E_j=E_{\lambda_j,a_j}$ and $\|E_j\|_{L^1(\sph)}=O(\lambda_j^n)$.

        Writing $u_j=u_{\lambda_j,a_j}$ and $\mathscr C_j=\mathscr C_{\lambda_j,a_j}$, let $\Gamma$ be Folland's fundamental solution \cite[Theorem~2]{Folland73},
        \begin{equation}\label{eq:fundamental-solution}
            \Gamma(\xi)=\gamma_n\rho(\xi)^{-2n},\quad
            -\Delta_{\HH}\Gamma=\delta_0\quad\text{in }\mathscr D'(\HH^n),
        \end{equation}
        for which \eqref{eq:jl-bubbles} and the definition of $\mathscr C_j$ imply that $\lambda_j^{-n}u_j\to\Gamma/\gamma_n$ and $\mathscr C_j\to P_-$ locally uniformly off $0$. Applying Lemma~\ref{lem:remainder} with $R_j=g_j^p-1-p(g_j-1)\ge0$ and $Y_*(Z)=-\Re Z_{n+1}$, \eqref{eq:moment-balance} and the substitution $Z=\mathscr C_j(\xi)$ show that
        \begin{equation*}
        \frac{4|\sph|}{2^{Q-1}}\int_\sph\left(n^2R_j+Y_*E_j\right)\dd\sigma_S
        =\int_{\HH^n}u_j\big[4n^2u_j^p(R_j\circ\mathscr C_j)
          +(Y_*\circ\mathscr C_j)f\big]\dd\xi=o(\lambda_j^n).
        \end{equation*}
        Uniform convergence of $\lambda_j^{-n}u_j\to\Gamma/\gamma_n$ and $Y_*\circ\mathscr C_j\to Y_*(P_-)=1$ on $\operatorname{supp}f$ implies that
        \begin{equation*}
        \lim_{j\to\infty}\int_{\HH^n}\frac{u_j}{\lambda_j^n}(Y_*\circ\mathscr C_j)f\dd\xi
        =\frac1{\gamma_n}\int_{\HH^n}\Gamma f\dd\xi,
        \end{equation*}
        whereas on $\HH^n\setminus\{0\}$ one has $0\le u_j^p(R_j\circ\mathscr C_j)=u_\chi^p-pu_j^{p-1}u_\chi+(p-1)u_j^p\to u_\chi^p$, and Fatou's lemma implies that
        \begin{gather}
        \frac{4n^2}{\gamma_n}\int_{\HH^n}\Gamma u_\chi^p\dd\xi
        \le\liminf_{j\to\infty}4n^2\int_{\HH^n}
        \frac{u_j^{p+1}}{\lambda_j^n}(R_j\circ\mathscr C_j)\dd\xi
        =-\frac1{\gamma_n}\int_{\HH^n}\Gamma f\dd\xi,\notag\\
            \int_{\HH^n}\Gamma\left(4n^2u_\chi^p+f\right)\dd\xi\le0.
        \label{eq:weighted-source}
        \end{gather}

        Choosing a smooth concave function $\psi$ on $[0,\infty)$ with $\psi(t)=t$ for $t\le\gamma_n$ and $\psi$ constant for $t\ge2\gamma_n$, the truncation $\widetilde\Gamma=\psi(\Gamma)$ is constant near $0$ and satisfies
        \begin{equation*}
        \begin{gathered}
        0\le\widetilde\Gamma\le\Gamma,\quad
        \widetilde\Gamma=\Gamma\quad\text{on }\HH^n\setminus B_1\supset\operatorname{supp}f,\\
        -\Delta_{\HH}\widetilde\Gamma=-\psi''(\Gamma)|\nabla_H\Gamma|^2\ge0
        \quad\text{on }\HH^n\setminus\{0\};
        \end{gathered}
        \end{equation*}
        compact support of $u_\chi$ permits testing \eqref{eq:forced-equation} against $\widetilde\Gamma$, and noting that $\widetilde\Gamma<\Gamma$ near $0$ (where $u_\chi=u>0$) whereas $\widetilde\Gamma=\Gamma$ on $\operatorname{supp}f$, it follows that
        \begin{equation*}
        0\le\int_{\HH^n}u_\chi(-\Delta_{\HH}\widetilde\Gamma)\dd\xi
        =4n^2\int_{\HH^n}\widetilde\Gamma u_\chi^p\dd\xi+\int_{\HH^n}\Gamma f\dd\xi
        <\int_{\HH^n}\Gamma(4n^2u_\chi^p+f)\dd\xi,
        \end{equation*}
        contradicting \eqref{eq:weighted-source}.
    \end{proof}

    \subsection{The Pohozaev invariant and removability}

    The infinitesimal generator of the dilations in \eqref{eq:scalings} is
    \begin{equation*}
    \mathcal Z=\sum_{j=1}^n(x_j\partial_{x_j}+y_j\partial_{y_j})+2t\partial_t,
    \quad \left.\frac{d}{dr}u_r\right|_{r=1}=\mathcal Zu+nu.
    \end{equation*}
    In view of $2(n+1)=n(p+1)=Q$, one has
    \begin{equation*}
    D_i u_r=r^{n+1}(D_i u)\circ\delta_r,\quad
    u_r^{p+1}=r^Q u^{p+1}\circ\delta_r,\quad
    \det D\delta_r=r^Q,
    \end{equation*}
    and consequently on any annulus $A$ with $u$ smooth near $\delta_r\overline A$,
    \begin{equation*}
    \int_A\left(\frac12|\nabla_Hu_r|^2-\frac{4n^2}{p+1}u_r^{p+1}\right)\dd\xi
    =\int_{\delta_r A}\left(\frac12|\nabla_Hu|^2-\frac{4n^2}{p+1}u^{p+1}\right)\dd\xi.
    \end{equation*}
    For a positive $C^1$ function $u$ defined near $\{\rho=r\}$, set
    \begin{equation}\label{eq:energy-full}
        \begin{gathered}
            J[u]=(\mathcal Zu+nu)\sum_{i=1}^{2n}(D_iu)D_i
            -\left(\frac12|\nabla_Hu|^2-\frac{4n^2}{p+1}u^{p+1}\right)\mathcal Z,\\
            \mathscr H_r(u)=\frac{1}{4|S^{2n-1}|}
            \int_{\rho=r}J[u]\cdot\frac{\nabla\rho}{|\nabla\rho|}\dd S,
        \end{gathered}
    \end{equation}
    where $\ud S$ denotes Euclidean surface measure on $\{\rho=r\}$ and $\nabla\rho/|\nabla\rho|$ is the outward unit normal.

    For any solution $u$ of \eqref{eq:cr-yamabe} on a gauge annulus, $\operatorname{div}D_i=0$ and $[D_i,\mathcal Z]=D_i$ imply that
    \begin{equation*}
    \begin{aligned}
    &\operatorname{div}\left((\mathcal Zu+nu)\sum_{i=1}^{2n}(D_iu)D_i\right)\\
    &\quad=(\mathcal Zu+nu)\Delta_{\HH}u+\sum_{i=1}^{2n}D_iu\left(\mathcal Z(D_iu)+(n+1)D_iu\right)\\
    &\quad=(\mathcal Zu+nu)\Delta_{\HH}u+\frac12\mathcal Z|\nabla_Hu|^2+(n+1)|\nabla_Hu|^2,
    \end{aligned}
    \end{equation*}
    and combining this with $\operatorname{div}\mathcal Z=Q$ shows that
    \begin{equation*}
    \begin{aligned}
    \operatorname{div}J[u]
    &=(\mathcal Zu+nu)\Delta_{\HH}u+\frac12\mathcal Z|\nabla_Hu|^2+(n+1)|\nabla_Hu|^2\\
    &\quad-(\mathcal Z+Q)\left(\frac12|\nabla_Hu|^2-\frac{4n^2}{p+1}u^{p+1}\right)\\
    &=(\mathcal Zu+nu)\Delta_{\HH}u+\left(n+1-\frac Q2\right)|\nabla_Hu|^2
      +4n^2u^p\left(\mathcal Zu+\frac Q{p+1}u\right)\\
    &=(\mathcal Zu+nu)(\Delta_{\HH}u+4n^2u^p)=0,
    \end{aligned}
    \end{equation*}
    from which it follows for $r_1<r_2$ in the annulus that
    \begin{equation*}
    4|S^{2n-1}|\left(\mathscr H_{r_2}(u)-\mathscr H_{r_1}(u)\right)
    =\int_{r_1<\rho<r_2}\operatorname{div}J[u]\dd\xi=0.
    \end{equation*}
    Denoting the common value by $\mathscr H(u)$, homogeneity and the coarea formula show that
    \begin{gather}
    J[u_r]\cdot\nabla\rho=r^{Q-1}(J[u]\cdot\nabla\rho)\circ\delta_r,\quad
    \delta_r^*\left(\left.\frac{\dd S}{|\nabla\rho|}\right|_{\rho=r}\right)
    =r^{Q-1}\left.\frac{\dd S}{|\nabla\rho|}\right|_{\Sigma},\notag\\
        \mathscr H_1(u_r)=\mathscr H_r(u)=\mathscr H(u).
    \label{eq:pohozaev-flux}
    \end{gather}

    Writing $x=2\log\rho(\xi)$ and $\eta=\delta_{1/\rho(\xi)}\xi\in\Sigma$ on an annulus, define $W(x,\eta)=\rho(\xi)^n u(\xi)$ and $(\tau_s W)(x,\eta)=W(x+s,\eta)$, for which \eqref{eq:scalings} implies that
    \begin{equation}\label{eq:dilation-translation}
        \rho(\xi)^n u_r(\xi)=(r\rho(\xi))^n u(\delta_r\xi)
        =W(x+2\log r,\eta)=(\tau_{2\log r}W)(x,\eta),
    \end{equation}
    and the normalized flux takes the form
    \begin{equation}\label{eq:flux-energy}
        H(W)\big|_{x=s}:=\mathscr H_1(\rho^{-n}\tau_s W)
        =\mathscr H_{e^{s/2}}(u)
    \end{equation}
    for any positive $C^1$ function. Setting $\|W\|_D=\|W\|_{L^2(D\times\Sigma,\dd x\dd S)}$ on a bounded interval $D$, the coarea formula shows that
    \begin{equation}\label{eq:lift-norm}
        \|u\|_{L^2(\{2\log\rho\in D\})}^2
        =\frac12\int_D e^x\int_\Sigma |W(x,\eta)|^2
        \frac{\dd S(\eta)}{|\nabla\rho(\eta)|}\dd x
        \asymp_D\|W\|_D^2.
    \end{equation}
    We use the weight in \eqref{eq:energy-full} to define the unnormalized angular mean
    \begin{equation}\label{eq:mean-normalization}
        A_W(x)=\int_\Sigma W(x,\eta)\dd\mu(\eta),\quad
        \dd\mu=\frac{|\nabla_H\rho|^2}{|S^{2n-1}|\,|\nabla\rho|}\dd S,\quad
        M_n=\mu(\Sigma).
    \end{equation}
    For an invariant profile $W(x,\eta)=v(x,\theta)$ this reduces precisely to $A_v$ in \eqref{eq:angular-mean}.

    \begin{lemma}\label{lem:section-control}
        Let $u$ solve \eqref{eq:cr-yamabe} on an annulus and suppose $W=\rho^n u\le M$. For bounded intervals $0\in D\Subset D'$ and every $k\ge0$, whenever $W$ is defined on $(s+D')\times\Sigma$,
        \begin{equation}\label{eq:section-bounds}
            \|\tau_s W\|_{C^k(D\times\Sigma)}\le C_k A_W(s),\quad
            \inf_\Sigma W(s,\cdot)\ge c A_W(s),\quad
            |\mathscr H(u)|\le C A_W(s)^2.
        \end{equation}
        Here $c$ and $C$ depend only on $n,D,D',M$, and $C_k$ depends also on $k$.

        Suppose $u_1$ solves \eqref{eq:cr-yamabe} on the same annulus with $0<\delta\le W_1=\rho^n u_1\le M$. Let $h=u_1-u_2$ for a second solution satisfying $\delta\le\rho^n u_2\le M$, or let $h$ solve $-\Delta_{\HH}h=4n^2p u_1^{p-1}h$. Then $Y=\rho^n h$ satisfies
        \begin{equation}\label{eq:section-stability}
            \|\tau_s Y\|_{C^k(D\times\Sigma)}\le C_k\|Y\|_{s+D'}.
        \end{equation}
        In \eqref{eq:section-stability}, $C_k$ depends only on $n,k,D,D',M,\delta$.
    \end{lemma}
    \begin{proof}
        For $r=e^{s/2}$, \eqref{eq:dilation-translation} and \eqref{eq:pohozaev-flux} show that $\rho^n u_r=\tau_s W$ and $\mathscr H(u_r)=\mathscr H(u)$; in view of $A_{\tau_s W}(0)=A_W(s)$ and $\|\tau_s Y\|_{D'}=\|Y\|_{s+D'}$, it suffices to take $s=0$, where $u\le M\rho^{-n}$ on $\{2\log\rho\in D'\}$ and \eqref{eq:annular-estimates} under $\xi=\delta_{e^{x/2}}\eta$ shows that
        \begin{equation*}
        \begin{aligned}
        M_n\inf_\Sigma u&\le A_W(0)\le M_n\sup_\Sigma u\le C\inf_\Sigma u,\\
        \|W\|_{C^k(D\times\Sigma)}
        &\le C_k\|u\|_{C^k(\{2\log\rho\in D\})}
        \le C_k'\inf_\Sigma u\le C_k'' A_W(0),
        \end{aligned}
        \end{equation*}
        and combining $A_W(0)\le M_n M$ with \eqref{eq:energy-full} implies that
        \begin{equation*}
        |\mathscr H(u)|\le C\left(A_W(0)^2+A_W(0)^{p+1}\right)\le C'A_W(0)^2.
        \end{equation*}

        For \eqref{eq:section-stability}, taking $h=u_1-u_2$ and integrating the derivative of $t\mapsto((1-t)u_1+tu_2)^p$ shows that
        \begin{equation}\label{eq:lift-difference}
            -\Delta_{\HH} h=4n^2p\left(\int_0^1\left((1-t)u_1+tu_2\right)^{p-1}\dd t\right)h,
        \end{equation}
        which also holds for a Jacobi field $h$ with $u_2=u_1$ in the coefficient; the positive lower bound and \eqref{eq:annular-estimates} control all derivatives of this coefficient uniformly on compact subannuli, and \eqref{eq:linear-annulus} combined with \eqref{eq:lift-norm} proves \eqref{eq:section-stability}.
    \end{proof}

    \begin{lemma}\label{lem:sections}
        Let $u_j$ solve \eqref{eq:cr-yamabe} in $\{R_j^{-1}<\rho<R_j\}$, $R_j\to\infty$, with profiles $W_j\le M$. Write $A_j=A_{W_j}$. If $A_j(0)\to0$, then $\widetilde u_j=M_n u_j/A_j(0)$ is precompact in $C^\infty_{\mathrm{loc}}(\HH^n\setminus\{0\})$, every limit has the form
        \begin{equation*}
            \widetilde u=C_1+C_2\rho^{-2n},\quad C_1,C_2\ge0,\quad C_1+C_2=1,
        \end{equation*}
        and
        \begin{equation}\label{eq:small-sections}
            \frac{\mathscr H(u_j)}{A_j(0)^2}
            -\frac{1}{2M_n}\left[\left(\frac{A_j'(0)}{A_j(0)}\right)^2-\frac{n^2}{4}\right]
            \to0.
        \end{equation}
    \end{lemma}
    \begin{proof}
        By \eqref{eq:section-bounds}, the $\widetilde u_j$ are bounded in every $C^k$ on compact annuli. The normalization and the equation imply that
        \begin{equation*}
        \int_\Sigma\widetilde u_j\dd\mu=M_n,\quad
        -\Delta_{\HH}\widetilde u_j
        =4n^2\left(\frac{A_j(0)}{M_n}\right)^{p-1}\widetilde u_j^p.
        \end{equation*}
        The right-hand side tends to zero locally uniformly, making each limit $\widetilde u$ $\Delta_{\HH}$-harmonic. On any fixed annulus $K$ containing $\Sigma$, \eqref{eq:annular-estimates} for $u_j$ shows that
        \begin{equation*}
        1\le\sup_K\widetilde u_j\le C_K\inf_K\widetilde u_j
        \end{equation*}
        for all large $j$, and therefore $\widetilde u>0$. By B\^ocher's theorem for sub-Laplacians on stratified groups \cite{BL07a}, there exists $C_2\ge0$ such that $h:=\widetilde u-C_2\rho^{-2n}$ extends to an entire $\Delta_{\HH}$-harmonic function on $\HH^n$.

        Outside $B_1$ one has $h=\widetilde u-C_2\rho^{-2n}\ge-C_2$, and continuity on $\overline{B_1}$ makes $C_1:=\inf_{\HH^n}h$ finite; applying \eqref{eq:annular-estimates} with $k=\kappa=0$ to the nonnegative $\Delta_{\HH}$-harmonic function $(h-C_1)\circ\delta_R+\varepsilon$ on $B_1\Subset B_2$ and letting $\varepsilon\downarrow0$ implies that
        \begin{equation*}
        \sup_{B_R}(h-C_1)\le C_n\inf_{B_R}(h-C_1),
        \end{equation*}
        whose right-hand side vanishes as $R\to\infty$, implying $h\equiv C_1$. Letting $\rho(\xi)\to\infty$ in $\widetilde u=C_1+C_2\rho^{-2n}>0$ shows that $C_1\ge0$, and $\int_\Sigma \widetilde u\dd\mu=M_n$ implies that $C_1+C_2=1$.

        Along any convergent subsequence, set $d=\frac n2(C_1-C_2)$; on $\Sigma=\{\rho=1\}$ one has $\widetilde u=1$, $(\mathcal Z+n)\widetilde u=2d$, $\nabla_H \widetilde u=2(d-\frac n2)\nabla_H\rho$ and $\mathcal Z\rho=1$, and differentiating \eqref{eq:mean-normalization} at $x=0$ shows that
        \begin{equation*}
        \frac{A_j'(0)}{A_j(0)}
        =\frac{1}{2M_n}\int_\Sigma(\mathcal Z+n)\widetilde u_j\dd\mu
        \to d.
        \end{equation*}
        Using $u_j=A_j(0)\widetilde u_j/M_n$ and uniform convergence $\widetilde u_j\to1$ on $\Sigma$, one has
        \begin{equation*}
        \frac{n^2}{(p+1)|S^{2n-1}|}\int_\Sigma u_j^{p+1}\frac{\dd S}{|\nabla\rho|}
        =O\left(A_j(0)^{p+1}\right),
        \end{equation*}
        and \eqref{eq:energy-full} combined with \eqref{eq:mean-normalization} implies that
        \begin{align*}
            \frac{\mathscr H(u_j)}{A_j(0)^2}
            &=\frac{1}{4|S^{2n-1}|M_n^2}\int_\Sigma
            \left[(\mathcal Z+n)\widetilde u_j\,\nabla_H \widetilde u_j\cdot\nabla_H\rho
            -\frac12|\nabla_H \widetilde u_j|^2\right]\frac{\dd S}{|\nabla\rho|}
            +O(A_j(0)^{p-1})\\
            &\to\frac{2d(d-n/2)-(d-n/2)^2}{2M_n}
            =\frac{d^2-n^2/4}{2M_n},
        \end{align*}
        proving \eqref{eq:small-sections} along every convergent subsequence of $\widetilde u_j$ and therefore along the full sequence.
    \end{proof}

    \begin{proof}[Proof of Theorem~\ref{thm:growth}]
        By dilation we may assume that $u$ solves \eqref{eq:cr-yamabe} in $B_2\setminus\{0\}$. Proposition~\ref{prop:upper} proves the upper bound in \eqref{eq:two-sided}, so $W=\rho^n u$ is bounded for $x<0$. If the lower bound fails, then by \eqref{eq:section-bounds}, $\liminf_{x\to-\infty}A_W(x)=0$ and $|\mathscr H(u)|\le C A_W(x)^2$ for all sufficiently negative $x$. In particular, $\mathscr H(u)=0$.

        For any sequence $x_j\to-\infty$ with $A_W(x_j)\to0$, put $r_j=e^{x_j/2}$. By \eqref{eq:pohozaev-flux} and \eqref{eq:dilation-translation}, $\mathscr H(u_{r_j})=0$ and $\rho^n u_{r_j}=\tau_{x_j}W$ is uniformly bounded on $|x|<-x_j$. Applying \eqref{eq:small-sections} to $u_{r_j}$ and using $A_{\tau_{x_j}W}(0)=A_W(x_j)$ and $A_{\tau_{x_j}W}'(0)=A_W'(x_j)$, we obtain
        \begin{equation*}
        \frac{|A_W'(x_j)|}{A_W(x_j)}\to\frac n2.
        \end{equation*}
        We may therefore choose $X<0$ and $0<\varepsilon<A_W(X)$ such that $A_W'(x)\ne0$ whenever $x\le X$ and $A_W(x)\le\varepsilon$. The set $\{x<X:A_W(x)<\varepsilon\}$ is nonempty and has no bounded component, for on such a component $A_W$ would equal $\varepsilon$ at both endpoints and attain a minimum in the interior. It is thus a left half-line on which $A_W$ increases strictly from zero. The preceding limit now implies $A_W'/A_W\to n/2$ as $x\to-\infty$. Fixing $0<\delta<\min\{n/2,1/p\}$ and integrating $A_W'/A_W\ge n/2-\delta$ for sufficiently negative $x$, we find that
        \begin{equation*}
        u(\xi)\le C\rho(\xi)^{-n} A_W(2\log\rho(\xi))
        \le C_\delta \rho(\xi)^{-2\delta}
        \quad \text{near }0.
        \end{equation*}

        By Lemma~\ref{caps}, $-\Delta_{\HH}u=4n^2u^p$ in $\mathscr D'(B_1)$. Fix $\chi\in C_c^\infty(B_1)$ equal to $1$ near $0$. As $\delta p<1$, we may choose $Q/2<q<Q/(2\delta p)$. Then $2\delta pq<Q$ and $2nq'<Q$, whence $\chi u^p\in L^q(\HH^n)$ by $u=O(\rho^{-2\delta})$ and $\Gamma\in L^{q'}_\mathrm{loc}(\HH^n)$ by \eqref{eq:fundamental-solution}. The potential
        \begin{equation*}
        w(\xi)=4n^2\int_{B_1}\Gamma(\eta^{-1}\circ\xi)\chi(\eta)u(\eta)^p\dd\eta
        \end{equation*}
        is continuous near $0$ by H\"older's inequality and continuity of translations in $L^{q'}$ on compact sets. Since $-\Delta_{\HH}w=4n^2u^p$ near $0$, the difference $u-w$ is $\Delta_{\HH}$-harmonic and hence smooth across $0$. Thus $u$ extends continuously to $0$.

        Local boundedness of $4n^2u^p$ and \cite[Theorem~16(d)]{RS76} then place $u\in S^{2,2}_{\mathrm{loc}}$ near $0$; noting for $\epsilon>0$ that
        \begin{equation*}
        -\Delta_{\HH}(u+\epsilon)=\frac{4n^2u^p}{u+\epsilon}(u+\epsilon),
        \quad 0\le\frac{4n^2u^p}{u+\epsilon}\le4n^2u^{p-1},
        \end{equation*}
        the Harnack inequality \cite[Theorem~1.1]{CGL93} applied to $u+\epsilon$ as $\epsilon\downarrow0$ implies that $\inf_{B_r}u\ge c\sup_{B_r}u>0$ for some $r>0$, and Lemma~\ref{lem:interior-reg} shows that $u\in C^\infty(B_r)$.
    \end{proof}

    To analyze global solutions at infinity we use the CR inversion and Kelvin transform \cite[Section~2]{Afeltra20}:
    \begin{equation}\label{eq:kelvin}
        \iota(z,t)=\left(\frac{-iz}{t+i|z|^2},\,-\frac{t}{|z|^4+t^2}\right),\quad
        \widehat u(\xi)=\rho(\xi)^{-2n}u(\iota(\xi)),\quad
        \Delta_{\HH}\widehat u=\rho^{-2n-4}(\Delta_{\HH} u)\circ\iota.
    \end{equation}
    With $w=|z|^2-it$ one has $w\circ\iota=w^{-1}$, $\mathscr C\circ\iota=-\mathscr C$ and $\Lambda\circ\iota=\rho^2\Lambda$, from which $u=\Lambda^n(v_S\circ\mathscr C)$ transforms into $\widehat u=\Lambda^n\left(v_S\circ(-\mathscr C)\right)$, and \eqref{eq:kelvin} follows from \eqref{eq:cayley-intertwining} and invariance of $\cA$ under $Z\mapsto-Z$; in particular, $\widehat u$ solves \eqref{eq:cr-yamabe} whenever $u$ does.

    \begin{corollary}\label{cor:two-ends}
        If $u$ is a global solution of \eqref{eq:cr-yamabe} with a nonremovable singularity at $0$, then there exist $0<\delta\le M<\infty$ such that
        \begin{equation}\label{eq:controlled}
            \delta\le\rho(\xi)^n u(\xi)\le M\quad\text{for all }\xi\in\HH^n\setminus\{0\}.
        \end{equation}
    \end{corollary}
    \begin{proof}
        If $0$ were removable for $\widehat u$, then by the classification of entire solutions \cite{CLMR23,Li26,LLM26}, $\widehat u$ would be a bubble. In particular, $\widehat u(\xi)=O(\rho(\xi)^{-2n})$ as $\rho(\xi)\to\infty$, and $u(\xi)=\rho(\xi)^{-2n}\widehat u(\iota(\xi))$ would be bounded near $0$, contradicting Theorem~\ref{thm:growth}. Applying that theorem to both $u$ and $\widehat u$ near $0$ and using $\rho(\iota(\xi))=\rho(\xi)^{-1}$ and $\rho(\xi)^n u(\xi)=\rho(\iota(\xi))^n\widehat u(\iota(\xi))$ from \eqref{eq:kelvin}, we obtain \eqref{eq:controlled} for small and large $\rho$. On the intervening compact annulus the bounds follow by continuity and positivity.
    \end{proof}

    \section{Symmetry and cylindrical profiles}\label{sec:profiles}

    We first use the quadratic identity on the Siegel domain to prove $U(n)$-invariance in Theorem~\ref{thm:global-symmetry}. For $U(n)$-invariant functions the mixed derivatives in $\Delta_{\HH}$ cancel, reducing \eqref{eq:cr-yamabe} to a Euclidean Hardy--Sobolev equation. We then apply the method of moving spheres to prove symmetry and strict monotonicity in $t$. Finally, using the ball extension, we prove strict subharmonicity of $\log v$ and compare $v$ with the central section of the standard bubble.

    \subsection{Symmetry of global singular solutions}

    \begin{proposition}\label{prop:symmetry}
        Suppose $u>0$ solves $-\Delta_{\HH}u=\kappa u^p$ in $\HH^n\setminus S_0$, where $\kappa>0$, $S_0$ is finite and at least one singularity is nonremovable. Set
        \begin{equation*}
        W_0=\operatorname{span}_{\C}\{z:(z,t)\in S_0\}.
        \end{equation*}
        Then the extension $U=\Lambda^n(F\circ\mathscr C)$ obtained from Proposition~\ref{extension} satisfies, at fixed $w$,
        \begin{equation*}
        \partial_e U=\sum_{j=1}^n e_j\partial_{z_j}U=0
        \quad\text{for every }e\in W_0^\perp.
        \end{equation*}
        In particular, $u(Az,t)=u(z,t)$ for every $A\in U(n)$ fixing $W_0$ pointwise.
    \end{proposition}
    \begin{proof}
        Assuming $W_0\ne\C^n$, fix a unit vector $e\in W_0^\perp$ and set $h=\partial_e U$, which satisfies $\mathcal J h=0$ by \eqref{derivjac}. Given any compact subset $K\Subset\Omega$ and a real cutoff $\chi\in C_c^\infty(\overline\Omega)$ equal to one near $K$ and vanishing near $S_0$, Lemma~\ref{regomega} and a finite covering of $\operatorname{supp}\chi\cap\partial\Omega$ show that $h$ is bounded on $\operatorname{supp}\chi\cap\Omega$, and retaining the first and third terms of \eqref{square} on $K$ in Proposition~\ref{prop:square} implies that
        \begin{equation*}
        \frac{n+2}{Q}\int_K U^2|\bar\partial(h/U)|_M^2\dd V
        +\frac{p}{n+1}\int_K(\cD_\Omega\log U)|h|^2\dd V
        \le\int_\Omega\Gamma_\Omega(\chi)|h|^2\dd V.
        \end{equation*}

        For $\eta=(q,t_0)\in S_0\cup\{0\}$ and $b>0$, the change of variables in \eqref{rescaleomega} reads in holomorphic coordinates
        \begin{equation*}
        (z,w)\longmapsto
        \left(q+bz,\,|q|^2-it_0+2b z\cdot\bar q+b^2w\right),
        \end{equation*}
        where $e\cdot\bar q=0$ at every center since $e\in W_0^\perp$. Differentiating at fixed $w$, we therefore obtain
        \begin{equation*}
        \partial_e U_{\eta,b}(\xi,s)
        =b^{n+1}\left(h+2(e\cdot\bar q)U_w\right)(\eta\circ\delta_b\xi,b^2s)
        =b^{n+1}h(\eta\circ\delta_b\xi,b^2s).
        \end{equation*}

        Setting $R(\xi,s)=(|z|^4+t^2+s^2)^{1/4}$ and $R_\eta(\xi,s)=R(\eta^{-1}\circ\xi,s)$ for $\eta\in S_0$, take $r=R_\eta$ with $b$ small near each singularity and $r=R$, $\eta=0$ with $b$ large near infinity; in either regime $d_H(\xi,S_0)\asymp b$ on $\{b/2\le r\le4b,\ s=0\}$, and \eqref{eq:finite-upper} implies that
        \begin{equation*}
        \sup_{1/2\le\rho(\xi)\le4} U_{\eta,b}(\xi,0)
        =b^n\sup_{b/2\le\rho(\eta^{-1}\circ\xi)\le4b}u(\xi)\le C.
        \end{equation*}

        On $\{1\le R\le2\}$, covering its boundary at $s=0$ by finitely many balls and applying Lemma~\ref{regomega} bounds the first derivatives of $U_{\eta,b}$ uniformly in a collar $0<s<s_0$, whereas for $s\ge s_0$ one has $U_{\eta,b}\le Cs_0^{-n/2}$ by \eqref{eq:extension-upper} and interior elliptic estimates apply, showing that $|\partial_e U_{\eta,b}|\le C$ throughout $\{1\le R\le2\}$; scaling back via \eqref{gammaomega} and left invariance then implies that
        \begin{equation}\label{horizontalestimate}
            |h|\le Cr^{-n-1},\quad \Gamma_\Omega(r)\le C,\quad
            |\{r<b\}|=C_nb^{Q+2}.
        \end{equation}

        For large $T$, choose a smooth cutoff $0\le\chi_T\le1$ on $\overline\Omega$ satisfying
        \begin{equation*}
        \chi_T=
        \begin{cases}
            1 & \displaystyle\text{on }\{R\le e^T\}\cap\bigcap_{\eta\in S_0}\{R_\eta\ge e^{-T}\},\\
            0 & \displaystyle\text{on }\{R\ge e^{2T}\}\cup\bigcup_{\eta\in S_0}\{R_\eta\le e^{-2T}\},
        \end{cases}
        \end{equation*}
        and radial in $r$ with $|r\partial_r\chi_T|\le C/T$ on each of the disjoint transition regions $\{a<r<b\}$, where $b/a=e^T$ and $Q=2n+2$ combine with radial integration and \eqref{horizontalestimate} to show that
        \begin{equation*}
        \int_{\{a<r<b\}}\Gamma_\Omega(\chi_T)|h|^2\dd V
        \le\frac{C}{T^2}\int_a^b r^{-2}r^{-2n-2}r^{Q+1}\dd r
        =\frac{C}{T^2}\int_a^b\frac{\dd r}{r}=\frac CT.
        \end{equation*}
        Summing over the $|S_0|+1$ transition regions and letting $T\to\infty$, we conclude that both nonnegative integrals over $K$ vanish. As $K\Subset\Omega$ is arbitrary, it follows by continuity that
        \begin{equation*}
        \bar\partial(h/U)=U^{-1}(\bar\partial h-h\bar\partial\log U)=0,\quad
        (\cD_\Omega\log U)|h|^2=0\quad\text{in }\Omega.
        \end{equation*}
        If $\cD_\Omega\log U$ vanished identically, $u$ would be an entire bubble by Lemma~\ref{flat}, contrary to the assumption of a nonremovable singularity. Thus $\cD_\Omega\log U>0$ on a nonempty open set, where $h=0$. By the identity theorem applied to the holomorphic function $h/U$, we have $h=0$ throughout $\Omega$.

        Since $U$ is real-valued, $\partial_e U=\bar\partial_e U=0$ for every $e\in W_0^\perp$. If $A\in U(n)$ fixes $W_0$ pointwise, then $Az-z\in W_0^\perp$ and the segment joining $(z,w)$ to $(Az,w)$ lies in $\Omega$. As $U$ is constant along this segment, $U(Az,w)=U(z,w)$. Passing to the boundary, we obtain $u(Az,t)=u(z,t)$.
    \end{proof}

    \begin{proof}[Proof of Theorem~\ref{thm:global-symmetry}]
        When $S_0=\{0\}$ one has $W_0=\{0\}$, for which Proposition~\ref{prop:symmetry} implies \eqref{eq:unitary}, and evenness in $t$ together with strict monotonicity for $t>0$ will follow by reducing \eqref{eq:cr-yamabe} to a Euclidean Hardy--Sobolev equation and applying moving spheres.

        Writing $u(z,t)=g(q,t)$ with $q=|z|^2$, one has $\Delta_{\HH}u=\Delta_z u+4q u_{tt}=4q\left(g_{qq}+\frac{n}{q}g_q+g_{tt}\right)$ for $q>0$; for $t\ne0$, smoothness and evenness of $r\mapsto u(re_1,t)$ on $\R$ allow iterating the fundamental theorem of calculus via $(2r)^{-1}\partial_r$ (cf.\ \cite{Whitney43}) to show for all integers $k\ge1$ and $l\ge0$ that
        \begin{equation}\label{eq:whitney}
            \partial_q^k\partial_t^l g(r^2,t)
            =2^{-k}\int_{[0,1]^k}\sigma_1^{2k-2}\sigma_2^{2k-4}\cdots\sigma_{k-1}^2
            (\partial_{x_1}^{2k}\partial_t^l u)(\sigma_1\cdots\sigma_k re_1,t)
            \dd\sigma_1\cdots\dd\sigma_k
        \end{equation}
        for $r>0$ and $t\ne0$ (with weight $1$ when $k=1$), extending $g$ smoothly up to $\{q=0,\ t\ne0\}$ with local $C^m$ norms in $(q,t)$ uniformly controlled by the Euclidean $C^{2m}$ norms of $u$.

        Recognizing $g_{qq}+\frac{n}{q}g_q$ as the radial Laplacian in $\R^{n+1}$, set $G(y,t)=g(|y|,t)$ for $X=(y,t)\in\R^{n+1}\times\R$; local Lipschitz continuity of $G$ across $\{y=0\}\setminus\{0\}$ from \eqref{eq:whitney} implies for $\varphi\in C_c^\infty(\R^{n+2}\setminus\{0\})$ that
        \begin{equation*}
        \left|\int_{|y|=\epsilon}
        (G\partial_\nu\varphi-\varphi\partial_\nu G)\dd S\right|
        \le C_\varphi\epsilon^n,\quad
        \int_{|y|<\epsilon}|y|^{-1}G^p|\varphi|\dd X
        \le C_\varphi\int_0^\epsilon r^{n-1}\dd r,
        \end{equation*}
        and integrating by parts on $\{|y|>\epsilon\}$ before letting $\epsilon\downarrow0$ shows that
        \begin{equation}\label{eq:hardy-sobolev}
            -\Delta G=n^2|y|^{-1}G^p\quad\text{in }\mathscr D'(\R^{n+2}\setminus\{0\}),
        \end{equation}
        where $|X|=\rho^2$ when $|y|=|z|^2$ and \eqref{eq:controlled} in Corollary~\ref{cor:two-ends} imply that
        \begin{equation}\label{eq:euclidean-bounds}
            \delta|X|^{-n/2}\le G(X)\le M|X|^{-n/2}\quad\text{for }X\ne 0.
        \end{equation}

        Fixing a center $b=(0,t_0)$ with $t_0\ne0$, define for $r=|X-b|$ and $0<\lambda<|t_0|$ the Euclidean Kelvin transform
        \begin{equation*}
        X^{b,\lambda}=b+\frac{\lambda^2}{r^2}(X-b),\quad
        G_{b,\lambda}(X)=\left(\frac{\lambda}{r}\right)^n G(X^{b,\lambda});
        \end{equation*}
        as $b$ lies on the axis, the $y$-component of $X^{b,\lambda}$ equals $(\lambda/r)^2y$, contributing two inverse powers of $\lambda/r$ from the weight to the Kelvin identity
        \begin{equation*}
            -\Delta G_{b,\lambda}(X)
            =\left(\frac{\lambda}{r}\right)^{n+4}(-\Delta G)(X^{b,\lambda})=n^2\left(\frac{\lambda}{r}\right)^{n+4-2-np}|y|^{-1}G_{b,\lambda}(X)^p
            =n^2|y|^{-1}G_{b,\lambda}(X)^p
        \end{equation*}
        via $np=n+2$, and the same integration across the axis verifies this equation in $\mathscr D'(\R^{n+2}\setminus\{b,b_\lambda\})$ with $b_\lambda=b-\lambda^2 b/|b|^2\in B_\lambda(b)$.

        Adapting the moving-spheres argument of Cao and Li \cite{CL08} ($N=n+2$, $k=n+1$) to the punctured domain, put
        \begin{equation*}
        D_\lambda=\left\{X\in B_\lambda(b)\setminus\{b,b_\lambda\}:G(X)>G_{b,\lambda}(X)\right\},
        \quad h=(G-G_{b,\lambda})_+.
        \end{equation*}
        By \eqref{eq:euclidean-bounds}, $G_{b,\lambda}$ blows up at $b$ and $b_\lambda$, while $G$ is bounded on $\overline{B_\lambda(b)}$. Thus $h$ vanishes near both punctures and belongs to $H^1_0(B_\lambda(b))$, since $G=G_{b,\lambda}$ on $\partial B_\lambda(b)$. Testing the difference of the equations against $h$, we obtain
        \begin{equation*}
        \|\nabla h\|_{L^2(B_\lambda(b))}^2
        =\int_{B_\lambda(b)}\nabla(G-G_{b,\lambda})\cdot\nabla h\dd X=n^2\int_{D_\lambda}|y|^{-1}(G^p-G_{b,\lambda}^p)h\dd X,
        \end{equation*}
        and combining $G^p-G_{b,\lambda}^p\le pG^{p-1}h$ on $D_\lambda$ with H\"older's inequality ($p'=(n+2)/2$) and the critical Sobolev inequality ($2p=2(n+2)/n$) implies that
        \begin{align*}
            \|\nabla h\|_{L^2(B_\lambda(b))}^2
            &\le n^2p\int_{D_\lambda}|y|^{-1}G^{p-1}h^2\dd X\le n^2p\left\||y|^{-1}G^{p-1}\right\|_{L^{p'}(D_\lambda)}
            \|h\|_{L^{2p}(B_\lambda(b))}^2\\
            &\le C_n\left\||y|^{-1}G^{p-1}\right\|_{L^{p'}(D_\lambda)}
            \|\nabla h\|_{L^2(B_\lambda(b))}^2 .
        \end{align*}
        From $p'<n+1$ and boundedness of $G$ on $B_d(b)$ for $0<d<|t_0|$, one has $|y|^{-1}G^{p-1}\in L^{p'}(B_d(b))$, and absolute continuity of the integral on $D_\lambda\subset B_\lambda(b)$ implies that
        \begin{equation*}
        C_n\left\||y|^{-1}G^{p-1}\right\|_{L^{p'}(D_\lambda)}<1
        \quad\text{for all sufficiently small }\lambda>0,
        \end{equation*}
        implying that $h\equiv0$.

        Let $\lambda_*$ be the supremum of all $\mu\in(0,|t_0|)$ such that $G\le G_{b,\lambda}$ in $B_\lambda(b)\setminus\{b,b_\lambda\}$ for every $0<\lambda<\mu$. Suppose that $\lambda_*<|t_0|$. By continuity, $G_{b,\lambda_*}-G\ge0$ in $B_{\lambda_*}(b)\setminus\{b,b_{\lambda_*}\}$. The equations for $G_{b,\lambda_*}$ and $G$ show that their difference is superharmonic there. As it blows up at both punctures by \eqref{eq:euclidean-bounds}, the strong minimum principle implies $G_{b,\lambda_*}>G$.

        It follows that $\mathbf 1_{D_\lambda}\to0$ almost everywhere as $\lambda\downarrow\lambda_*$. Fixing $\lambda_*<d<|t_0|$ and applying dominated convergence on $B_d(b)$, we obtain $\left\||y|^{-1}G^{p-1}\right\|_{L^{p'}(D_\lambda)}\to0$. The same estimate for $h$ then implies $h\equiv0$ for $\lambda$ slightly larger than $\lambda_*$, contrary to the definition of $\lambda_*$. Hence $\lambda_*=|t_0|$, and by inversion and continuity,
        \begin{equation*}
        G_{b,\lambda}(X)\le G(X)
        \quad\text{for all }0<\lambda\le|t_0|,\ |X-b|\ge\lambda,\ X\ne0.
        \end{equation*}

        For fixed $\tau\ge0$ and $X=(y,t)\ne0$ with $t<\tau$, setting $t_0>\tau$ and $\lambda=t_0-\tau$ ensures $\lambda/r\to1$ as $t_0\to+\infty$ together with
        \begin{equation*}
        t_0+\frac{\lambda^2}{r^2}(t-t_0)
        =t+(t_0-t)\frac{|y|^2+(\tau-t)(2t_0-t-\tau)}{|y|^2+(t_0-t)^2}
        \to 2\tau-t,
        \end{equation*}
        whence $X^{b,\lambda}\to(y,2\tau-t)$. Passing to the limit in the comparison above, we find that
        \begin{equation*}
        G(y,2\tau-t)\le G(y,t)\quad\text{for all }\tau\ge0,\ t<\tau,\ (y,t)\ne 0.
        \end{equation*}
        Setting $\tau=0$ and repeating the argument as $t_0\to-\infty$ verifies $u(z,-t)=u(z,t)$, whereas taking $\tau=(t_1+t_2)/2$ for $0<t_1<t_2$ implies that $u(z,t_2)\le u(z,t_1)$ and therefore $u_t\le0$ for $t>0$. Finally, $h=-u_t\ge0$ solves $-\Delta_{\HH} h=4n^2pu^{p-1}h$ on $\{t>0\}$ without vanishing identically (as $u(0,t)\to\infty$ when $t\downarrow0$), and the Harnack inequality \cite[Theorem~1.1]{CGL93} implies that $u_t<0$ throughout $\{t>0\}$.
    \end{proof}

    \subsection{The cylindrical equation and its Hamiltonian}

    In cylindrical coordinates, dilations become translations and the Pohozaev invariant takes the form of a Hamiltonian. For a $U(n)$-invariant solution the profile depends only on $x$ and $\theta$, where $(q,t)=(|z|^2,t)=e^x(\cos\theta,\sin\theta)$. Write
    \begin{equation*}
    m(\theta)=(\cos\theta)^n,\quad
    D_\theta=m^{-1}\partial_\theta(m\partial_\theta)
    =\partial_{\theta\theta}-n\tan\theta\,\partial_\theta.
    \end{equation*}
    By \eqref{eq:whitney}, smoothness of a $U(n)$-invariant function $u$ on $\HH^n\setminus\{0\}$ is equivalent to $v\in C^\infty(\R\times\overline I)$. In logarithmic polar coordinates,
    \begin{equation*}
    \partial_{qq}+\partial_{tt}=e^{-2x}(\partial_{xx}+\partial_{\theta\theta}),
    \quad \frac nq\partial_q=ne^{-2x}(\partial_x-\tan\theta\,\partial_\theta).
    \end{equation*}
    For $g(q,t)=e^{-nx/2}v(x,\theta)$ it follows that
    \begin{equation*}
        g_{qq}+\frac nq g_q+g_{tt}
        =e^{-2x}(\partial_{xx}+n\partial_x+D_\theta)g
        =e^{-(n+4)x/2}\left(v_{xx}+D_\theta v-\frac{n^2}{4}v\right).
    \end{equation*}
    Substituting $\Delta_{\HH}u=4q(g_{qq}+\frac nq g_q+g_{tt})$ shows that
    \begin{equation}\label{eq:cyl-operator-id}
        \Delta_{\HH} u=4(\cos\theta)e^{-(n+2)x/2}\left(v_{xx}+D_\theta v-\frac{n^2}{4} v\right),
    \end{equation}
    and in view of $np=n+2$, any global $U(n)$-invariant solution of \eqref{eq:cr-yamabe} satisfies the reduced cylindrical equation
    \begin{equation}\label{eq:cylinder}
        v_{xx}+D_\theta v-\frac{n^2}{4} v+\frac{n^2}{\cos\theta}v^p=0
        \quad\text{in }\R\times I,
    \end{equation}
    whose product with $\cos\theta$ sent to $\theta\to\pm\pi/2$ implies the pole compatibility condition
    \begin{equation}\label{eq:axis-compatibility}
        v_\theta(x,\pm\pi/2)=\pm nv(x,\pm\pi/2)^p.
    \end{equation}

    \noindent\emph{The angular mean and the Hamiltonian.}\enspace
    From $q=e^x\cos\theta$ and $t=e^x\sin\theta$, polar integration in $z$ shows that
    \begin{equation}\label{eq:cylinder-volume}
        \dd\xi=\frac12 q^{n-1}\dd q\dd t\dd\omega
        =\frac12 e^{(n+1)x}(\cos\theta)^{n-1}\dd x\dd\theta\dd\omega
        \quad\text{for }\omega\in S^{2n-1},
    \end{equation}
    producing $\dd S/|\nabla\rho|=(\cos\theta)^{n-1}\dd\theta\dd\omega$ and $|\nabla_H\rho|^2=\cos\theta$ on $\Sigma$. Denoting by $\langle\cdot,\cdot\rangle$ the real inner product on $L^2_m=L^2(I,m\dd\theta)$, the mean and total weight in \eqref{eq:mean-normalization} read
    \begin{equation}\label{eq:angular-mean}
        A_v(x)=\langle v(x,\cdot),1\rangle=\int_I m(\theta)v(x,\theta)\dd\theta,\quad
        M_n=\langle 1,1\rangle=\int_I m(\theta)\dd\theta,
    \end{equation}
    and vanishing of $mv_\theta$ at both poles allows integrating \eqref{eq:cylinder} against $m\,\dd\theta$ to show that
    \begin{equation}\label{eq:mean-equation}
        A_v''-\frac{n^2}{4}A_v=-n^2\int_I(\cos\theta)^{n-1}v^p\dd\theta.
    \end{equation}

    Along $\Sigma$ one also has $\mathcal Z\rho=1$ together with
    \begin{equation*}
    \mathcal Zu+nu=2v_x,\quad
    \nabla_Hu\cdot\nabla_H\rho=2(\cos\theta)(v_x-\frac n2 v),\quad
    |\nabla_Hu|^2=4(\cos\theta)\left((v_x-\frac n2 v)^2+v_\theta^2\right),
    \end{equation*}
    for which \eqref{eq:energy-full} implies that
    \begin{equation*}
    \begin{aligned}
    \frac14 J[u]\cdot\nabla\rho
    &=\cos\theta\left[v_x\left(v_x-\frac n2v\right)-\frac12\left(v_x-\frac n2v\right)^2-\frac12v_\theta^2\right]+\frac{n^2}{p+1}v^{p+1}\\
    &=\frac{\cos\theta}{2}\left(v_x^2-v_\theta^2-\frac{n^2}{4}v^2\right)+\frac{n^2}{p+1}v^{p+1},
    \end{aligned}
    \end{equation*}
    and integrating over $\Sigma$ before translating in $x$ as in \eqref{eq:flux-energy} defines the cylindrical Hamiltonian
    \begin{equation}\label{eq:hamiltonian}
        H(v)=\frac12\int_I m\left(v_x^2-v_\theta^2-\frac{n^2}{4} v^2\right)\dd\theta
        +\frac{n^2}{p+1}\int_I (\cos\theta)^{n-1}v^{p+1}\dd\theta,
    \end{equation}
    which coincides with $\mathscr H(u)$ on solutions.

    \noindent\emph{Global profiles and compactness.}\enspace
    Equip the class of global singular profiles
    \begin{equation*}
    \mathcal V=\big\{v\in C^\infty(\R\times\overline I):
    v\text{ solves \eqref{eq:cylinder}},\quad 0<\inf v\le\sup v<\infty\big\}
    \end{equation*}
    with the $C^\infty_\mathrm{loc}(\R\times\overline I)$ topology; by \eqref{eq:cyl-operator-id}, Corollary~\ref{cor:two-ends} and Theorem~\ref{thm:global-symmetry}, $v\mapsto\rho^{-n}v$ maps $\mathcal V$ bijectively onto all global singular solutions of \eqref{eq:cr-yamabe}, and every $v\in\mathcal V$ is even in $\theta$.

    Given $v_j\in\mathcal V$ with $0<\delta\le v_j\le M$ and $s_j\in\R$, the translates $\tau_{s_j}v_j$ satisfy the same bounds, \eqref{eq:section-bounds} bounds all derivatives uniformly on each cylinder $[-R,R]\times\Sigma$, and \eqref{eq:whitney} controls $k$ angular derivatives near the poles by $2k$ group derivatives; passing to a subsequence, it follows that
    \begin{equation}\label{eq:translated-profiles}
        \tau_{s_j}v_j\to v_\infty
        \quad\text{in }C^\infty_\mathrm{loc}(\R\times\overline I),\quad
        v_\infty\in\mathcal V,\quad \delta\le v_\infty\le M.
    \end{equation}
    In particular, $\{v\in\mathcal V:\delta\le v\le M\}$ is compact and translation-invariant, and $\partial^\alpha v(x,\theta)=\partial^\alpha(\tau_xv)(0,\theta)$ extends uniform derivative bounds from the section $x=0$ to the entire cylinder.

    \noindent\emph{Linearization and first variation.}\enspace
    Linearizing \eqref{eq:cylinder} at $v$ and reversing the sign defines
    \begin{equation}\label{eq:angular-linearization}
        \mathscr L_v=-\partial_x^2+\mathscr A_v,\quad
        \mathscr A_v=-D_\theta+\frac{n^2}{4}-\frac{n^2p}{\cos\theta}v^{p-1}.
    \end{equation}
    For $u=\rho^{-n}v$ and $h=h(x,\theta)$, \eqref{eq:cyl-operator-id} and $n(p-1)=2$ imply that
    \begin{equation}\label{eq:jacobi-transform}
        \left(-\Delta_{\HH}-4n^2pu^{p-1}\right)(\rho^{-n}h)
        =4\rho^{-n-2}\cos\theta\,\mathscr L_v h
        \quad\text{for }z\ne0,
    \end{equation}
    and when $\mathscr L_v h=0$ with $h$ smooth up to the poles, the Jacobi equation for $\rho^{-n}h$ extends across the axis off $0$ by continuity. Whenever $\mathscr L_v h=\mathscr L_v j=0$, vanishing of $m$ at the poles and integration by parts show that the Wronskian is constant:
    \begin{equation*}
    \mathcal W(h,j)=\langle h,j_x\rangle-\langle h_x,j\rangle,\quad \partial_x\mathcal W(h,j)=\langle h,j_{xx}\rangle-\langle h_{xx},j\rangle=\langle h,\mathscr A_v j\rangle-\langle\mathscr A_v h,j\rangle=0.
    \end{equation*}
    At any fixed section, differentiating \eqref{eq:hamiltonian} along a smooth direction $h$, integrating by parts in $\theta$ and using \eqref{eq:cylinder} implies that
    \begin{equation}\label{eq:first-variation}
        \begin{aligned}
            DH_v[h]
            &=\langle v_x,h_x\rangle-\langle v_\theta,h_\theta\rangle
            -\frac{n^2}{4}\langle v,h\rangle+n^2\int_I(\cos\theta)^{n-1}v^p h\dd\theta\\
            &=\langle v_x,h_x\rangle-\langle v_{xx},h\rangle
            =\mathcal W(v_x,h).
        \end{aligned}
    \end{equation}

    Differentiating $u$ and its Kelvin transform $\widehat u$ in $t$ produces two Jacobi fields odd in $\theta$,
    \begin{equation*}
    G_\pm(x,\theta)=e^{\pm x}\psi_\pm(x,\theta),\quad
    \psi_\pm=\frac n2(\sin\theta)v-(\cos\theta)v_\theta\pm(\sin\theta)v_x.
    \end{equation*}

    \begin{lemma}\label{lem:geometric-fields}
        For every $v\in\mathcal V$, one has $\mathscr L_v G_\pm=0$ and $G_\pm>0$ on $\R\times(0,\pi/2]$. Moreover, if $0<\delta\le v\le M$, there exist constants $0<b_0\le b_1$ depending only on $n,\delta,M$ such that
        \begin{equation}\label{eq:geometric-bounds}
            b_0\le\frac{\psi_\pm(x,\theta)}{\sin\theta}\le b_1
            \quad\text{for all }(x,\theta)\in\R\times[0,\pi/2],
        \end{equation}
        where the quotient is extended by continuity to $\theta=0$.
    \end{lemma}
    \begin{proof}
        By \eqref{eq:kelvin}, the Kelvin transform $\widehat u$ has cylindrical profile $\widehat v(x,\theta)=v(-x,\theta)\in\mathcal V$, and applying $\partial_t=e^{-x}((\sin\theta)\partial_x+(\cos\theta)\partial_\theta)$ to $u=e^{-nx/2}v$ and $\widehat u=e^{-nx/2}\widehat v$ shows that
        \begin{equation*}
        -u_t=e^{-(n+2)x/2}\left((\frac n2 v-v_x)\sin\theta-v_\theta\cos\theta\right)=e^{-nx/2}G_-(x,\theta),\quad -\widehat u_t=e^{-nx/2}G_+(-x,\theta),
        \end{equation*}
        from which $(-\Delta_{\HH}-4n^2pu^{p-1})(-u_t)=0$, Theorem~\ref{thm:global-symmetry} and \eqref{eq:jacobi-transform} imply that $\mathscr L_v G_\pm=0$ and $G_\pm>0$ on $\R\times(0,\pi/2]$.

        Both fields vanish at the equator by oddness, where the cylindrical operator is uniformly elliptic and satisfies on $0<\theta<\pi/4$
        \begin{equation*}
        \left(-\partial_x^2-D_\theta+\frac{n^2}{4}\right)G_\pm
        =\frac{n^2p}{\cos\theta}v^{p-1}G_\pm>0;
        \end{equation*}
        by the Hopf boundary-point lemma one has $\partial_\theta\psi_\pm(x,0)=e^{\mp x}\partial_\theta G_\pm(x,0)>0$, extending $\psi_\pm/\sin\theta$ to a strictly positive function at the equator that at $x=0$ depends continuously on $(v,\theta)$ up to both endpoints via
        \begin{equation*}
        \frac{\psi_\pm(0,\theta)}{\sin\theta}
        =\frac{\theta}{\sin\theta}\int_0^1\partial_\theta\psi_\pm(0,t\theta)\dd t,
        \end{equation*}
        and compactness together with translation invariance in \eqref{eq:translated-profiles} proves \eqref{eq:geometric-bounds}.
    \end{proof}

    \subsection{A priori estimates for cylindrical profiles}

    We next prove strict subharmonicity of the logarithm of the extension up to the regular boundary of the disk. For $v\in\mathcal V$, let $F$ be the ball extension of the spherical representative of $u=\rho^{-n}v$ given by Proposition~\ref{extension} with $\kappa=4n^2$. By Proposition~\ref{prop:symmetry} with $S_0=\{0\}$, $U=\Lambda^n(F\circ\mathscr C)$ depends only on $w$ and $\bar w$. Since $\Lambda=2/|1+w|$ and $w=(1-Z_{n+1})/(1+Z_{n+1})$, $F$ depends only on $Z_{n+1}$ and its conjugate. Thus, writing $f(\zeta)=F(0,\zeta)$ for $\zeta\in\mathbb D$, we have
    \begin{equation}\label{eq:disk-reduction}
        F(Z)=f(Z_{n+1}),\quad f\in C^\infty(\mathbb D),\quad f>0.
    \end{equation}
    With $\zeta=Z_{n+1}$ one has $\cD F=(1-|\zeta|^2)f_{\zeta\bar\zeta}$, $\mathcal E F=\zeta f_\zeta$ and $\overline{\mathcal E}F=\bar\zeta f_{\bar\zeta}$, reducing $\cL_{n/2}F=n^2 F^p$ to
    \begin{equation}\label{diskop}
        -(1-|\zeta|^2)f_{\zeta\bar\zeta}+\frac n2(\zeta f_\zeta+\bar\zeta f_{\bar\zeta})+\frac{n^2}{4} f
        =n^2f^p\quad\text{in }\mathbb D.
    \end{equation}
    By continuity of $F$ on $\overline\B\setminus\{P_\pm\}$, $f$ extends continuously to $\overline{\mathbb D}\setminus\{\pm1\}$ and satisfies $f(\zeta)=v_S(Z',\zeta)$ whenever $\zeta\ne\pm1$ and $|Z'|^2=1-|\zeta|^2$. Writing $\xi=x-i\theta$ and using $w=|z|^2-it=e^\xi$ on $\partial\Omega$, we obtain
    \begin{equation}\label{eq:disk-profile}
        \zeta=\frac{1-e^\xi}{1+e^\xi},\quad
        v(x,\theta)=e^{nx/2}\left(\frac{2}{|1+e^\xi|}\right)^n f(\zeta),\quad
        \frac{\ud\zeta}{\ud\xi}=-\frac{1-\zeta^2}{2},
    \end{equation}
    and as $(x,\theta)\mapsto\zeta$ maps $\R\times\overline I$ diffeomorphically onto $\overline{\mathbb D}\setminus\{\pm1\}$, $f$ is smooth up to the boundary off $\pm1$ with uniform local $C^k$ bounds for $\delta\le v\le M$ by \eqref{eq:translated-profiles}.

    \begin{lemma}\label{lem:strict-disk}
        Let $v\in\mathcal V$ satisfy $0<\delta\le v\le M$. There exists $b_*=b_*(n,\delta,M)>0$ such that
        \begin{equation}\label{stricttrace}
            (\partial_{xx}+\partial_{\theta\theta})\log v(x,\theta)
            =|1-\zeta^2|^2(\log f)_{\zeta\bar\zeta}(\zeta)\ge b_*
        \end{equation}
        for $(x,\theta)\in\R\times\overline I$ and $\zeta$ as in \eqref{eq:disk-profile}.
    \end{lemma}
    \begin{proof}
        By Proposition~\ref{extension} and smoothness up to $\partial\mathbb D\setminus\{\pm1\}$, one has $(\log f)_{\zeta\bar\zeta}\ge 0$ on $\overline{\mathbb D}\setminus\{\pm1\}$; fixing $\zeta_0\in\overline{\mathbb D}\setminus\{\pm 1\}$, we cancel the logarithmic gradient by an automorphism as in Lemma~\ref{logpsh}, turning any zero of $(\log f)_{\zeta\bar\zeta}$ into a zero of the mixed derivative of the transformed solution. Dividing \eqref{diskop} by $f$ shows that
        \begin{equation*}
        \left|\frac n2+\zeta(\log f)_\zeta\right|^2-\left|(\log f)_\zeta\right|^2
        =n^2f^{p-1}+(1-|\zeta|^2)(\log f)_{\zeta\bar\zeta}>0,
        \end{equation*}
        so that the parameter $b$ defined by
        \begin{equation*}
        \bar b:=\frac{(\log f)_\zeta(\zeta_0)}{\frac n2+\zeta_0(\log f)_\zeta(\zeta_0)}
        \end{equation*}
        satisfies $|b|<1$, and by \eqref{covariance} the function $\widehat F:=J_{be_{n+1}}^n F\circ\Phi_{be_{n+1}}$ solves $\cL_{n/2}\widehat F=n^2\widehat F^p$ and takes the form $\widehat F(Z)=\widehat f(\zeta)$, where $\Phi_{be_{n+1}}$ restricts in the last coordinate to $\varphi_b(\zeta)=(b-\zeta)/(1-\bar b\zeta)$ with
        \begin{equation*}
        (\log\widehat f)\circ\varphi_b
        =\log f+\frac n2\log\frac{|1-\bar b\zeta|^2}{1-|b|^2}.
        \end{equation*}

        Differentiating via the definition of $b$ at $P=\varphi_b(\zeta_0)$ shows that
        \begin{align*}
            \varphi_b'(\zeta_0)(\log\widehat f)_\zeta(P)
            &=(\log f)_\zeta(\zeta_0)-\frac{n\bar b}{2(1-\bar b\zeta_0)}=0,\\
            |\varphi_b'(\zeta_0)|^2(\log\widehat f)_{\zeta\bar\zeta}(P)
            &=(\log f)_{\zeta\bar\zeta}(\zeta_0),
        \end{align*}
        and $\varphi_b'(\zeta_0)\ne0$ implies that $(\log\widehat f)_\zeta(P)=0$. Were $(\log f)_{\zeta\bar\zeta}(\zeta_0)=0$, one would have $(\log\widehat f)_{\zeta\bar\zeta}(P)=0$ as well, meaning that $w:=\widehat f_{\zeta\bar\zeta}\ge0$ satisfies $w(P)=0$, whereas \eqref{eq:ball-commutators} with $i=j=n+1$ and $b=n/2$ shows that
        \begin{equation*}
        \cL_{(n+2)/2}w=n^2p\widehat f^{p-1}w
        +n^2p(p-1)\widehat f^{p-2}|\widehat f_\zeta|^2\ge0
        \quad\text{in }\mathbb D;
        \end{equation*}
        in particular $w>0$ throughout $\mathbb D$, as an interior zero would imply $w\equiv0$ by the strong minimum principle and $\widehat f_\zeta\equiv0$ by the preceding equation, contradicting the singularities at $\varphi_b(\pm1)$.

        If $P\in\partial\mathbb D$, then $1-|P|^2=0$ and $w(P)=0$, whence
        \begin{equation*}
        \frac{n+2}{2}\partial_\nu w(P)=\cL_{(n+2)/2}w(P)\ge 0
        \end{equation*}
        for the outward unit normal $\nu=P$ to $\partial\mathbb D$. Consider the tangent disk $\{B>0\}\subset\mathbb D$, where $B(\zeta)=\frac14-|\zeta-P/2|^2$. We have $B(P)=0$, $\partial_\nu B(P)=-1$ and $\cL_{(n+2)/2}B(P)=-\frac{n+2}{2}<0$. Choose $\epsilon>0$ small enough that $\cL_{(n+2)/2}B<0$ in $U_\epsilon=\{B>0\}\cap B_\epsilon(P)$. Since $w>0$ in $\mathbb D$ and $B=0$ on the tangent circle, $w\ge tB$ on $\partial U_\epsilon$ for some $t>0$. By the minimum principle the inequality holds throughout $U_\epsilon$, whence $\partial_\nu w(P)\le-t<0$, a contradiction. This proves $(\log f)_{\zeta\bar\zeta}>0$ on $\overline{\mathbb D}\setminus\{\pm1\}$.

        Harmonicity of $\log v-\log f(\zeta)=nx/2+n\log(2/|1+e^\xi|)$ in $(x,\theta)$ from \eqref{eq:disk-profile}, together with the chain rule and $4|\ud\zeta/\ud\xi|^2=|1-\zeta^2|^2$, implies the equality and strict positivity in \eqref{stricttrace} on $\R\times\overline I$; compactness at $x=0$ over $\theta\in\overline I$ and $v\in\mathcal V$ with $\delta\le v\le M$ in \eqref{eq:translated-profiles} supplies a positive minimum that extends to all $x$ by translation invariance, proving \eqref{stricttrace}.
    \end{proof}

    For $v\in\mathcal V$, evenness implies $v_\theta(x,0)=0$, and \eqref{stricttrace} combined with \eqref{eq:cylinder} shows that
    \begin{gather}
    0<(\partial_{xx}+\partial_{\theta\theta})\log v
    =\frac{n^2}{4}-n^2v^{2/n}-\left(\frac{v_x}{v}\right)^2
    \quad\text{at }\theta=0,\notag\\
        \left(\frac{2v_x(x,0)}{nv(x,0)}\right)^2
        <1-4v(x,0)^{2/n},\quad x\in\R.
    \label{eq:pressure}
    \end{gather}

    \begin{proposition}\label{prop:profile-bounds}
        Let $v\in\mathcal V$. For every $x\in\R$,
        \begin{equation*}
            0<v_\theta(x,\theta)\le n\sin\theta\,v(x,\theta)^p,
            \quad 0<\theta<\pi/2.
        \end{equation*}
        Moreover,
        \begin{equation}\label{eq:envelope}
            v(x,\theta)<v_0(0,\theta)=\left[2(1+\cos\theta)\right]^{-n/2},
            \quad \theta\in\overline I.
        \end{equation}
    \end{proposition}
    \begin{proof}
        Writing $c=\cos\theta$ and $s=\sin\theta$ for $0\le\theta\le\pi/2$, put $\Phi(x,c)=v(x,\theta)^{-2/n}$ and $b=\Phi_c$; noting that $v_0(x,\theta)^{-2/n}=2(\cosh x+c)$ satisfies $\partial_c(v_0^{-2/n})=2$ for the standard bubble in \eqref{eq:endpoint-zero} and that $v_\theta=\frac n2 sv^p b$, it suffices to verify $0<b\le2$, where evenness of $v$ in $\theta$ and \eqref{eq:whitney} ensure $\Phi\in C^\infty(\R\times[0,1])$ and \eqref{eq:axis-compatibility} shows that $b(x,0)=2$.

        Set
        \begin{equation*}
        A=1-c^2,\quad B=\frac{n}{c}-(n+1)c,\quad J=\Phi_x^2+A b^2,
        \end{equation*}
        for which $D_\theta=A\partial_{cc}+B\partial_c$ on functions of $c$, and rewriting \eqref{eq:cylinder} together with $R:=\frac{4}{n^2}(\partial_{xx}+\partial_{\theta\theta})\log v>0$ from \eqref{stricttrace} in terms of $\Phi$ shows that
        \begin{align*}
            \Phi_{xx}+A\Phi_{cc}+Bb=\frac{(n+2)J}{2\Phi}-\frac n2\Phi+\frac{2n}{c},\quad
            R=1-\frac{J}{\Phi^2}+\frac{2(Ab-2)}{c\Phi}>0 ,
        \end{align*}
        where the last term in the expression for $R$ extends smoothly to
        $c=0$ since $b(x,0)=2$. By \eqref{stricttrace}, $R$ is strictly
        positive also at $c=0$. Differentiating in $c$ gives
        \begin{equation*}
        J_c=2\Phi_x b_x+2Ab b_c-2cb^2,\quad
        (A\Phi_{cc}+Bb)_c=A b_{cc}+(B-2c)b_c
        -\left(\frac n{c^2}+n+1\right)b,
        \end{equation*}
        and collecting the derivatives of $b$ in
        \begin{equation*}
        \mathscr P_\Phi=\partial_{xx}+A\partial_{cc}+(B-2c)\partial_c
        -\frac{n+2}{\Phi}\left(\Phi_x\partial_x+Ab\partial_c\right)
        \end{equation*}
        shows that
        \begin{align}
            \mathscr P_\Phi b
            =\frac{n}{c^2}(b-2)+\frac{n+2}{2} b\left(1-\frac{J}{\Phi^2}-\frac{2cb}{\Phi}\right)
            =\left(\frac{n}{c^2}-\frac{(n+2)b}{c\Phi}\right)(b-2)+\frac{n+2}{2} bR .\label{eq:pressure-derivative}
        \end{align}

        Fix $0<\delta\le M$ and consider the profiles satisfying $\delta\le v\le M$. By \eqref{eq:whitney}, both $b$ and $h=(b-2)/c=\int_0^1 b_c(x,tc)\dd t$ depend continuously on $v$ up to $c=0,1$. Translating in $x$ and using \eqref{eq:translated-profiles}, we see that the infimum of $b$ and the supremum of $h$ over this class and the cylinder are attained at $x=0$, possibly for different profiles.

        Suppose that $b$ attains a nonpositive minimum at $(0,c_0)$. Then $c_0>0$ since $b(0,0)=2$, and $\mathscr P_\Phi b\ge0$ at $(0,c_0)$. This also holds at $c_0=1$, where $A(1)=0$, $(B-2c)(1)=-3$ and $b_c(0,1)\le0$. On the other hand, as $b\le0$ and $R>0$ at the minimum, the right-hand side of \eqref{eq:pressure-derivative} is at most $-2n/c_0^2<0$. This contradiction proves $b>0$.

        Substituting $b=2+ch$ into \eqref{eq:pressure-derivative} implies that
        \begin{equation}\label{eq:pressure-quotient}
        \begin{aligned}
            \left(\mathscr P_\Phi+\frac{2A}{c}\partial_c\right)h
            &=\frac1c\left[\mathscr P_\Phi b-\left(B-2c-\frac{(n+2)Ab}{\Phi}\right)h\right]\\
            &=\left[\frac{n}{c^2}-\frac{B-2c}{c}+\frac{(n+2)(A-1)b}{c\Phi}\right]h
            +\frac{(n+2)bR}{2c}\\
            &=\left[1+(n+2)\left(1-\frac{cb}{\Phi}\right)\right]h
            +\frac{(n+2)bR}{2c},
        \end{aligned}
        \end{equation}
        where $v_\theta=nsvb/(2\Phi)$ and \eqref{eq:geometric-bounds} (including the limit at $c=1$) imply that
        \begin{equation*}
        \frac{\psi_++\psi_-}{nsv}
        =1-\frac{2cv_\theta}{nsv}=1-\frac{cb}{\Phi}>0
        \quad\text{on }\R\times[0,1].
        \end{equation*}
        Suppose now that $h$ attains a positive maximum at $(0,c_0)$. Multiplying \eqref{eq:pressure-quotient} by $c$ and letting $c\downarrow0$, we find $(n+2)h_c(0,0)=(n+2)R(0,0)>0$, so $c_0>0$. At the maximum the left-hand side of \eqref{eq:pressure-quotient} is nonpositive, even if $c_0=1$, where the normal term is $-3h_c(0,1)\le0$. This contradicts the strict positivity of the right-hand side. Thus $0<b\le2$. Finally, by \eqref{eq:pressure}, $\Phi(x,1)>4$, whence
        \begin{equation*}
        \Phi(x,c)=\Phi(x,1)-\int_c^1 b(x,r)\dd r
        >4-2(1-c)=2(1+c),
        \end{equation*}
        proving \eqref{eq:envelope} on $\overline I$ by evenness.
    \end{proof}

    \begin{proposition}\label{prop:compactness}
        For every $d>0$ the sets
        \begin{equation*}
        \left\{v\in\mathcal V:\inf_\R A_v\ge d\right\}
        \quad\text{and}\quad
        \left\{v\in\mathcal V:H(v)\le-d\right\}
        \end{equation*}
        are compact in $\mathcal V$.
    \end{proposition}
    \begin{proof}
        As $v\le2^{-n/2}$ by \eqref{eq:envelope}, the constants in \eqref{eq:section-bounds} are uniform on $\mathcal V$. For profiles in the second set, $d\le |H(v)|\le C_n A_v(x)^2$ for all $x$. Thus on either set $A_v$, and hence $v$, has a uniform positive lower bound. The result now follows from \eqref{eq:translated-profiles} with $s_j=0$, since both defining conditions pass to the limit.
    \end{proof}

    \section{Spectral gap and two-dimensional reduction}\label{sec:sections}

    We show that the angular mean $A_v(x_0)$ and its derivative $A_v'(x_0)$ at a single section determine $v\in\mathcal V$ uniquely. The same holds for even Jacobi fields satisfying \eqref{eq:weighted-jacobi}, whence $\dim\mathscr J_v\le2$ by Proposition~\ref{prop:observation}. Jin, Liao and Xiong \cite[Section~2.4]{JLX26a} project onto the principal angular eigenspace of their Robin problem. Here the interior nonlinearity introduces a potential singular at the poles. A rank-one estimate allows us to use a fixed projection onto the constants throughout the cylinder.

    \subsection{The difference equation and the angular operator}

    For $v_1,v_2\in\mathcal V$, put $h=v_1-v_2$ and define for $0\le\sigma\le1$
    \begin{equation}\label{eq:secant-def}
        v_\sigma=v_2+\sigma h,\quad B(x,\theta)=\frac{n^2p}{\cos\theta}\int_0^1v_\sigma(x,\theta)^{p-1}\dd\sigma.
    \end{equation}
    Using
    \begin{equation*}
        \frac{n^2}{\cos\theta}(v_1^p-v_2^p)
        =\frac{n^2}{\cos\theta}\int_0^1\partial_\sigma(v_\sigma^p)\dd\sigma=Bh,
    \end{equation*}
    subtracting the two equations \eqref{eq:cylinder} implies that
    \begin{equation}\label{eq:secant-equation}
        h_{xx}=\mathscr A[B]h,\quad
        \mathscr A[B]=-D_\theta+\frac{n^2}{4}-B;
    \end{equation}
    when $v_1=v_2=v$, we have $B=n^2p v^{p-1}/\cos\theta$ and $\mathscr A[B]=\mathscr A_v$. By \eqref{eq:angular-linearization}, every Jacobi field at $v$ then satisfies \eqref{eq:secant-equation}.

    Comparing $B$ with the linearized potential
    \begin{equation*}
    B_*(\theta)=\frac{n^2p}{\cos\theta}v_0(0,\theta)^{p-1}
    =\frac{n(n+2)}{2\cos\theta(1+\cos\theta)}
    \end{equation*}
    at the central section of the bubble $v_0$ in \eqref{eq:endpoint-zero}, the angular estimates of Section~\ref{sec:profiles} control $B(x,\cdot)$ via the equatorial ratio
    \begin{equation}\label{eq:equator-ratio}
        q(x)=\frac{B(x,0)}{B_*(0)}=4\int_0^1v_\sigma(x,0)^{2/n}\dd\sigma.
    \end{equation}

    \begin{lemma}\label{lem:secant}
        For $B$ and $q$ as above, $0<q(x)<1$ and
        \begin{equation}\label{eq:secant-bounds}
            \frac{n(n+2)}4q(x)\le B(x,\theta)\le q(x)B_*(\theta),\quad
            |q'(x)|\le q(x)\sqrt{1-q(x)}
        \end{equation}
        for all $(x,\theta)\in\R\times I$.
    \end{lemma}
    \begin{proof}
        Write $c=\cos\theta$ and $s=\sin\theta$. By Proposition~\ref{prop:profile-bounds}, for $0<\theta<\pi/2$ and $i=1,2$,
        \begin{equation*}
        0<\frac{(v_i)_\theta}{v_i}\le nsv_i^{2/n}
        <\frac{ns}{2(1+c)}=\partial_\theta\log\left[2(1+c)\right]^{-n/2}.
        \end{equation*}
        Integrating from $0$ to $|\theta|$ and taking convex combinations in $\sigma$ shows that
        \begin{equation*}
        v_\sigma(x,0)\le v_\sigma(x,\theta)
        \le \left(\frac{2}{1+c}\right)^{n/2} v_\sigma(x,0).
        \end{equation*}
        Raising to the power $p-1=2/n$ and integrating in $\sigma$ implies that
        \begin{equation*}
        \frac{n(n+2)}{4c}q(x)\le B(x,\theta)
        \le\frac{n(n+2)}{2c(1+c)}q(x)=q(x)B_*(\theta).
        \end{equation*}
        In view of $c\le1$, this implies the claimed lower bound, whereas at the equator \eqref{eq:pressure} ensures $0<v_\sigma(x,0)<2^{-n}$, placing $q_\sigma(x):=4v_\sigma(x,0)^{2/n}$ and therefore $q=\int_0^1 q_\sigma\dd\sigma$ in $(0,1)$.

        For $b,\alpha>0$ the derivative
        \begin{equation*}
        \frac{d}{dt}\left(t\sqrt{1-bt^\alpha}\right)
        =\sqrt{1-bt^\alpha}-\frac{\alpha bt^\alpha}{2\sqrt{1-bt^\alpha}}
        \end{equation*}
        is decreasing on $(0,b^{-1/\alpha})$. First, with $(b,\alpha)=(4,2/n)$, the derivative bounds in \eqref{eq:pressure} for $v_1$ and $v_2$ pass to their convex combination at $\theta=0$,
        \begin{equation*}
        |(v_\sigma)_x|\le\frac n2 v_\sigma\sqrt{1-4v_\sigma^{2/n}},
        \quad
        |q_\sigma'|=\frac{2q_\sigma}{n}\frac{|(v_\sigma)_x|}{v_\sigma}
        \le q_\sigma\sqrt{1-q_\sigma}.
        \end{equation*}
        Next, with $(b,\alpha)=(1,1)$, Jensen's inequality in $\sigma$ shows that
        \begin{equation*}
        |q'|\le\int_0^1 q_\sigma\sqrt{1-q_\sigma}\dd\sigma\le q\sqrt{1-q}.
        \end{equation*}
    \end{proof}

    At the poles $\theta=\pm\pi/2$ we use the respective coordinates
    \begin{equation}\label{eq:pole-coordinates}
        r=\frac{\pi}{2}\mp\theta,\quad \partial_\theta=\mp\partial_r,\quad
        \cos\theta=\sin r,\quad m=(\sin r)^n,
    \end{equation}
    writing $h(r)$ for $h(\pm(\pi/2-r))$ in either coordinate, where for $\pi/2<r_0<\pi$ the two intervals $0\le r\le r_0$ cover $\overline I$.

    To accommodate potentials $B$ growing like $1/\cos\theta$, we work over $\R$ (complexifying when taking Fourier coefficients) in the completion $H^1_m$ of $C^\infty(\overline I)$ under the norm
    \begin{equation*}
    \|h\|_{H^1_m}^2=\int_I m\left(|h_\theta|^2+\frac{n^2}{4}|h|^2\right)\dd\theta,
    \end{equation*}
    denoting the even subspaces of $L^2_m$ and $H^1_m$ by $L^2_{m,\mathrm{ev}}$ and $H^1_{m,\mathrm{ev}}$, and associating to any measurable even function $0\le B\le B_*$ the symmetric bilinear form
    \begin{equation*}
    \mathfrak a_B(h,j)=\int_I m\left(h_\theta j_\theta+\frac{n^2}{4} hj-Bhj\right)\dd\theta
    \quad\text{for }h,j\in H^1_m,
    \end{equation*}
    whose quadratic form is written $\mathfrak a_B[h]=\mathfrak a_B(h,h)$.

    \begin{lemma}\label{lem:form-domain}
        Every $h\in H^1_m$ admits a locally absolutely continuous representative on $I$ satisfying
        \begin{equation}\label{eq:pointwise-collar}
            |h(\theta)|\le C_n\|h\|_{H^1_m}
            \begin{cases}
                (\cos\theta)^{-(n-1)/2},&n>1,\\
                (1+|\log\cos\theta|)^{1/2},&n=1.
            \end{cases}
        \end{equation}
        The embeddings $H^1_m\hookrightarrow L^q(I,(\cos\theta)^{n-1}\dd\theta)$ are compact for $2\le q\le p+1$, and for every $\varepsilon>0$ there exists $C_\varepsilon>0$ depending only on $n$ and $\varepsilon$ such that
        \begin{equation}\label{eq:compact-form}
            \|h\|_{L^2(I,(\cos\theta)^{n-1}\dd\theta)}^2
            \le\varepsilon\|h\|_{H^1_m}^2+C_\varepsilon\|h\|_{L^2_m}^2
            \quad\text{for }h\in H^1_m.
        \end{equation}
        Moreover, $C_c^\infty(I)$ is dense in $H^1_m$, and its even subspace is dense in $H^1_{m,\mathrm{ev}}$.
    \end{lemma}
    \begin{proof}
        Positivity of $m$ away from the endpoints places $h\in H^1_{\mathrm{loc}}(I)$; on each half of $I$ one has $0<r\le\pi/2$ and $c=\cos\theta=\sin r\asymp r$, and the equatorial trace estimate together with Cauchy--Schwarz implies that
        \begin{equation*}
        |h(\theta)|\le |h(0)|+\|h\|_{H^1_m}\left(\int_r^{\pi/2}(\sin s)^{-n}\dd s\right)^{1/2}
        \le C_n\|h\|_{H^1_m}\left(1+\left(\int_r^{\pi/2}s^{-n}\dd s\right)^{1/2}\right),
        \end{equation*}
        proving \eqref{eq:pointwise-collar}. For $\|h\|_{H^1_m}\le1$ it follows that
        \begin{equation*}
        c^{n-1}|h|^{p+1}\le C_n
        \begin{cases}
            r^{-1+1/n},&n>1,\\
            (1+|\log r|)^2,&n=1,
        \end{cases}
        \end{equation*}
        both bounds being integrable, from which H\"older's inequality shows that
        \begin{equation*}
        \sup_{\|h\|_{H^1_m}\le1}
        \|h\|_{L^q(\{c<\delta\},c^{n-1}\dd\theta)}
        \to0\quad\text{as }\delta\downarrow0\quad\text{for }2\le q\le p+1;
        \end{equation*}
        interior Rellich compactness then proves the claimed embeddings, and setting $q=2$ on $\{c<\delta\}$ together with $c^{n-1}\le m/\delta$ elsewhere verifies \eqref{eq:compact-form} for small $\delta$.

        To prove density, approximate $h\in C^\infty(\overline I)$ using a smooth even cutoff $0\le\chi_\delta\le1$ satisfying on each half of $I$
        \begin{equation*}
        \chi_\delta=
        \begin{cases}
            0 & r\le\delta^2,\\
            1 & r\ge\delta,
        \end{cases}
        \quad |\chi_\delta'|\le\frac{C}{r|\log\delta|};
        \end{equation*}
        using $r^{n-2}\le r^{-1}$ for $0<r<1$, one has
        \begin{equation*}
        \|\chi_\delta' h\|_{L^2_m}^2
        \le C\|h\|_\infty^2|\log\delta|^{-2}\int_{\delta^2}^\delta r^{n-2}\dd r
        \le \frac{C\|h\|_\infty^2}{|\log\delta|}\to0,
        \end{equation*}
        and by dominated convergence, $\chi_\delta h\to h$ and $\chi_\delta h_\theta\to h_\theta$ in $L^2_m$. Thus $\chi_\delta h\to h$ in $H^1_m$. For even $h$ we first symmetrize the smooth approximants, noting that the cutoff preserves evenness.
    \end{proof}

    Write $e_0=M_n^{-1/2}$ for the normalized constant function and $\Pi_0h=\langle h,e_0\rangle e_0$ for the orthogonal projection onto constants. From $mB\le mB_*\le \frac{n(n+2)}2(\cos\theta)^{n-1}$, \eqref{eq:compact-form} renders the potential infinitesimally form bounded, in particular satisfying
    \begin{equation*}
    c_n\|h\|_{H^1_m}^2
    \le\mathfrak a_B[h]+C_n\|h\|_{L^2_m}^2
    \le C_n'\|h\|_{H^1_m}^2.
    \end{equation*}
    By the representation theorem for closed semibounded quadratic forms \cite[Chapter~VI]{Kato95} and Lemma~\ref{lem:form-domain}, $\mathfrak a_B$ defines a self-adjoint operator $\mathscr A[B]$ with compact resolvent on $L^2_m$ that preserves $L^2_{m,\mathrm{ev}}$ by evenness of $B$; counting multiplicities, write
    \begin{equation*}
    \lambda_0\le\lambda_1\le\cdots\quad\text{on }L^2_m,\quad
    \lambda_0^{\mathrm{ev}}\le\lambda_1^{\mathrm{ev}}\le\cdots\quad\text{on }L^2_{m,\mathrm{ev}}.
    \end{equation*}
    For $h,j\in H^1_m$ we interpret $\langle\mathscr A[B]h,j\rangle_{(H^1_m)^*,H^1_m}$ as $\mathfrak a_B(h,j)$. In particular, we may test against $e_0$ even when $Be_0\notin L^2_m$, as happens for $B=B_*$ when $n=1$. We write $\mathfrak a_*=\mathfrak a_{B_*}$ and denote the form of $\mathscr A_V$ by $\mathfrak a_V$.

    \subsection{A spectral gap and a rank-one estimate}

    When $B$ is independent of $x$, the coefficient $h_j$ along each even angular eigenfunction satisfies $h_j''=\lambda_j^{\mathrm{ev}}h_j$, excluding any component with $\lambda_j^{\mathrm{ev}}>0$ from a bounded solution on $\R$.
    \begin{lemma}\label{lem:endpoint-spectrum}
        For every measurable even potential $0\le B\le B_*$, one has
        \begin{equation*}
        \lambda_1^{\mathrm{ev}}(\mathscr A[B])\ge\lambda_1^{\mathrm{ev}}(\mathscr A[B_*])\ge\Lambda_*,\quad \Lambda_*=\frac{n+6}{4}+\frac{n+2}{2n+3}>1.
        \end{equation*}
    \end{lemma}
    \begin{proof}
        Monotonicity $\mathfrak a_B\ge\mathfrak a_*$ from $B\le B_*$ proves the first inequality, whereas for the second it suffices by the min--max principle to exhibit a closed codimension-one subspace of $H^1_{m,\mathrm{ev}}$ on which $\mathfrak a_*[j]\ge\Lambda_*\|j\|_{L^2_m}^2$. Writing $c=\cos\theta$ on $[0,\pi/2)$, define
        \begin{equation*}
        b=\frac{n+1}{n+2},\quad h(\theta)=\frac{c^2-b^2}{(1+c)^{(n+2)/2}},
        \end{equation*}
        which is smooth and even on $\overline I$ with a unique, simple zero on $[0,\pi/2]$ at $\theta_*=\arccos b\in(0,\pi/2)$. Under $\partial_\theta=-(\sin\theta)\partial_c$, $\mathscr A[B_*]$ reads
        \begin{equation*}
        \mathscr A[B_*]f=-(1-c^2)f_{cc}+\left((n+1)c-\frac{n}{c}\right)f_c
        +\left(\frac{n^2}{4}-\frac{n(n+2)}{2c(1+c)}\right)f;
        \end{equation*}
        for $f=(1+c)^{-(n+2)/2}$ the product rule shows that
        \begin{equation*}
        \begin{aligned}
            \frac{\mathscr A[B_*]f}{f}&=1-\frac{3(n+2)}{2(1+c)},\\
            \frac{\mathscr A[B_*]h-(c^2-b^2)\mathscr A[B_*]f}{f}
            &=2(n+2)c^2-2(n+1)-4c(1-c^2)\frac{f_c}{f}\\
            &=2(n+2)c-2(n+1)=2(n+2)(c-b),
        \end{aligned}
        \end{equation*}
        and $(n+2)(1-b)=1$ implies that
        \begin{equation*}
            \mathscr A[B_*]h
            =\left(1-\frac{3(n+2)}{2(1+c)}+\frac{2(n+2)}{c+b}\right)h=\left(1+\frac{n+2}{2(1+c)}+\frac2{(1+c)(c+b)}\right)h
            =:\Lambda(c)h,
        \end{equation*}
        where $\Lambda(c)\ge\Lambda(1)=\Lambda_*$ on $[0,1]$.

        For any smooth even $j$ vanishing at $\theta_*$, combining $-\partial_\theta(mh_\theta)+m(\frac{n^2}{4}-B_*-\Lambda(c))h=0$ with the product rule off $\theta=\pm\theta_*$ shows that
        \begin{equation*}
        mh^2\left|\partial_\theta(j/h)\right|^2
        +\partial_\theta\left(\frac{mj^2h_\theta}{h}\right)
        =m\left(j_\theta^2+(\frac{n^2}{4}-B_*-\Lambda(c))j^2\right),
        \end{equation*}
        where the boundary term $mj^2h_\theta/h$ tends to zero both at $\pm\theta_*$, where $j$ vanishes and $h$ has simple zeros, and at the poles, where $h\ne0$ and $mh_\theta\to0$; integrating over $I$ and using $\Lambda(c)\ge\Lambda_*$ implies that
        \begin{equation*}
        \mathfrak a_*[j]-\Lambda_*\|j\|_{L^2_m}^2
        \ge\int_I mh^2\left|\partial_\theta(j/h)\right|^2\dd\theta\ge 0.
        \end{equation*}
        As $m(\theta_*)>0$, evaluation at $\theta_*$ is continuous on $H^1_{m,\mathrm{ev}}$, and approximating any $j\in H^1_{m,\mathrm{ev}}$ satisfying $j(\theta_*)=0$ by $j_i-j_i(\theta_*)$ for smooth even $j_i\to j$ extends the lower bound to the entire codimension-one subspace.
    \end{proof}

    The shift $K>1$ ensures that the weight in \eqref{eq:weight-gap} decays faster than $e^{-2|x|}$, a property used in Section~\ref{sec:jacobi}.

    \begin{lemma}\label{lem:angular}
        With $K=1+n/8$ and $S_1=2n+9$, there exists a dimensional constant $\delta_n>0$ such that
        \begin{equation}\label{eq:angular-rank-one}
            \mathscr A[B_*]-K\operatorname{Id}+S_1\Pi_0\ge\delta_n\operatorname{Id}
            \quad\text{on }L^2_{m,\mathrm{ev}}.
        \end{equation}
    \end{lemma}
    \begin{proof}
        The overlap of the ground state with $e_0$ is controlled by comparing $\lambda=\lambda_0^{\mathrm{ev}}(\mathscr A[B_*])$ against $m_*=\mathfrak a_*[e_0]$ via the bounds
        \begin{equation*}
        L_*:=-\frac{3n}{4}-\frac65\ \le\ \lambda\ \le\ m_*
        \ \le\ m_0:=-\frac{11n}{16}-\frac{15}{32}.
        \end{equation*}

        With $c=\cos\theta$, $s=\sin\theta$ and $t=1-c$, the test function $f(\theta)=(1+c)^{-n/2}e^{-c}$ satisfies $f_c/f=-1-n/(2(1+c))$, and combining $(1+c)^{-1}\ge\frac12+\frac14 t$, $n\ge1$ and $t^2-\frac78t\ge-49/256>-1/5$ shows that
        \begin{equation*}
        \frac{\mathscr A[B_*]f}{f}
        =c^2-c-n-1+\frac{n}{2(1+c)}
        \ge -\frac{3n}{4}-1+t^2-\frac78t>L_*.
        \end{equation*}
        As $f>0$ on $\overline I$ and $mf_\theta$ vanishes at both poles, we may apply the Picone identity in Lemma~\ref{lem:endpoint-spectrum} on all of $I$ to obtain $\lambda\ge L_*$. Taking $e_0$ as a test function in the Rayleigh quotient, we also have $\lambda\le m_*$.

        Writing $\mathbb E$ for integration against $e_0^2 m(\theta)\dd\theta$ on $I$, remove the singular factor $1/c$ from the average of $B_*$ via $\tan\theta=-m_\theta/(nm)$ and
        \begin{equation*}
        F(\theta)=\frac{s(2+c)}{(1+c)^2},\quad
        F_\theta=\frac{3}{(1+c)^2},\quad
        F\tan\theta=\frac{2}{c(1+c)}-1;
        \end{equation*}
        integrating $(mF)_\theta$ shows that $n\mathbb E[F\tan\theta]=\mathbb E[F_\theta]$, from which
        \begin{equation*}
        m_*=\frac{n^2}{4}-\frac{n(n+2)}4\mathbb E\left[\frac{2}{c(1+c)}\right]
        =-\frac n2-\frac{3(n+2)}{4}\,\mathbb E\left[\frac{1}{(1+c)^2}\right].
        \end{equation*}
        Similarly, integrating $(msc)_\theta=m\left(1-(n+2)s^2\right)$ implies $\mathbb E[s^2]=\frac{1}{n+2}$, and $(1+c)^{-2}\ge\frac14+\frac14(1-c)\ge\frac14+\frac18 s^2$ shows that
        \begin{equation*}
        m_*\le-\frac n2-\frac{3(n+2)}4\left(\frac14+\frac1{8(n+2)}\right)
        =-\frac{11n}{16}-\frac{15}{32}=m_0.
        \end{equation*}

        For a normalized ground state $\phi\in H^1_{m,\mathrm{ev}}$ of $\mathscr A[B_*]$ on $L^2_{m,\mathrm{ev}}$, put $w=|\langle\phi,e_0\rangle|^2\in[0,1]$; in view of $\Lambda_*-2K=\frac{1}{4n+6}>0$, Lemma~\ref{lem:endpoint-spectrum} implies that
        \begin{equation*}
        \mathfrak a_*[h]\ge 2K\|h\|_{L^2_m}^2-(2K-\lambda)|\langle h,\phi\rangle|^2
        \quad\text{for }h\in H^1_{m,\mathrm{ev}},
        \end{equation*}
        where setting $h=e_0$ implies that $(2K-\lambda)w\ge 2K-m_*\ge 2K-m_0$. Decomposing $h$ and $\phi$ into their constant and mean-zero parts shows that
        \begin{equation*}
        |\langle h,\phi\rangle|\le
        \sqrt w\,|\langle h,e_0\rangle|+\sqrt{1-w}\,\|h-\Pi_0h\|_{L^2_m},
        \end{equation*}
        and Cauchy--Schwarz with weights $K+S_1$ and $K$ implies that
        \begin{equation*}
        |\langle h,\phi\rangle|^2
        \le\left(\frac{w}{K+S_1}+\frac{1-w}{K}\right)
        \left(K\|h\|_{L^2_m}^2+S_1|\langle h,e_0\rangle|^2\right).
        \end{equation*}
        Combining $(2K-\lambda)w\ge 2K-m_0$ with $\lambda\ge L_*$ shows that
        \begin{align*}
            &K(K+S_1)\left[1-(2K-\lambda)\left(\frac{w}{K+S_1}+\frac{1-w}{K}\right)\right]\\
            &\enspace=(\lambda-K)(K+S_1)+S_1(2K-\lambda)w
            \ge K(L_*-K)+S_1(K+L_*-m_0)
            =\frac{5n^2-16n+70}{320}>0 ,
        \end{align*}
        from which it follows that
        \begin{equation*}
        \begin{aligned}
        &\mathfrak a_*[h]-K\|h\|_{L^2_m}^2+S_1|\langle h,e_0\rangle|^2
        \ge K\|h\|_{L^2_m}^2+S_1|\langle h,e_0\rangle|^2-(2K-\lambda)|\langle h,\phi\rangle|^2\\
        &\quad\ge\frac{5n^2-16n+70}{320(K+S_1)}\|h\|_{L^2_m}^2.
        \end{aligned}
        \end{equation*}
    \end{proof}

    \subsection{One-sided flux and uniqueness at a section}

    With $B$ and $q$ as in \eqref{eq:secant-def} and \eqref{eq:equator-ratio}, let $h$ solve \eqref{eq:secant-equation} and project onto the constants by writing
    \begin{equation*}
    h=a e_0+z,\quad a(x)=\langle h(x),e_0\rangle=M_n^{-1/2}A_h(x),\quad
    z\perp e_0,
    \end{equation*}
    for which $h_x=a'e_0+z_x$ with $z_x\perp e_0$.

    The rate $k(x)$ governs the decay of the weight away from a reference section $x_0$, whereas $\ell(x)$ balances $a$ and $a'$ in the flux: at $q=0$ the potential vanishes with $a''=\frac{n^2}{4}a$, and we fix $k^2=\ell^2=d_0$ strictly between $\frac{n^2}{4}$ and the second even eigenvalue $(n+4)^2/4$ of $\mathscr A[0]$, whereas at $q=1$ we set $k^2=K$ and choose $\ell^2=d_1$ satisfying
    \begin{equation*}
    (\sqrt{d_1}+\sqrt K)^2\ge S_1,\quad
    2\sqrt{d_1K}-d_1+\frac n2\ge\frac n8,
    \end{equation*}
    supplying the rank-one term in Lemma~\ref{lem:angular} and absorbing $-2\ell'a_-a_+$ in \eqref{eq:flux-completion}, respectively. Interpolating the \emph{squares} ensures that the spectral shift by $k^2$ in the flux identity splits with the same weights as the angular form, and concavity of the geometric mean bounds $k\ell$ from below with those weights; accordingly, define
    \begin{equation*}
        \begin{gathered}
            d_0=\frac{n^2}{4}+4,\quad d_1=4+\frac{9n}{8},\\
            k(x)^2=\left(1-q(x)\right)d_0+q(x)K,\quad
            \ell(x)^2=\left(1-q(x)\right)d_0+q(x)d_1,\quad k,\ell>0.
        \end{gathered}
    \end{equation*}
    For any section $x_0\in\R$, define the weight $\Omega_{x_0}$ and energy $\mathcal E_h$ by
    \begin{equation}\label{eq:weight-def}
        \Omega_{x_0}(x)=\exp\left(-2\left|\int_{x_0}^x k(t)\dd t\right|\right),
        \quad \mathcal E_h(x)=\|h(x)\|_{H^1_m}^2+\|h_x(x)\|_{L^2_m}^2,
    \end{equation}
    where $d_0>K=1+n/8>1$ for all $n\ge1$ implies the uniform exponential decay
    \begin{equation}\label{eq:weight-gap}
        \Omega_{x_0}(x)\le e^{-2\sqrt K|x-x_0|},\quad \sqrt K>1.
    \end{equation}

    When $v_1=v_2=v$, define the space of even Jacobi fields
    \begin{equation}\label{eq:weighted-jacobi}
        \mathscr J_v=\left\{h\in C^\infty(\R\times\overline I):
        \ \begin{aligned}
            &\mathscr L_v h=0,\quad h(x,-\theta)=h(x,\theta),\\
            &\int_\R\Omega_{x_0}(x)\mathcal E_h(x)\dd x<\infty
        \end{aligned}\right\},
    \end{equation}
    which is independent of $x_0$ as $\Omega_{x_1}/\Omega_{x_0}$ is bounded above and below by positive constants; indicating the profile by a superscript, $\Omega_0^{\tau_s v}(x)=\Omega_s^v(x+s)$ and $\mathcal E_{\tau_s h}(x)=\mathcal E_h(x+s)$ from \eqref{eq:weight-def} combine with a change of variables and $\mathscr L_{\tau_s v}(\tau_s h)=\tau_s(\mathscr L_v h)$ to show that
    \begin{equation}\label{eq:jacobi-translation}
        \mathscr J_{\tau_s v}=\tau_s\mathscr J_v\quad\text{for every }s\in\R.
    \end{equation}

    Reversing the half-line changes only the sign of $\langle z,z_x\rangle$ in the one-sided bound below, whose sum over both half-lines cancels $\langle z,z_x\rangle$ to imply uniqueness, whereas a single half-line determines the sign of the Hamiltonian derivative.

    \begin{lemma}\label{lem:half-flux}
        Let $h=v_1-v_2$ with $v_1,v_2\in\mathcal V$, or let $h\in\mathscr J_v$ with $k,\ell$ computed with $v_1=v_2=v$, and put $I_\pm=\{x\in\R:\pm(x-x_0)\ge0\}$. There exists a dimensional constant $\sigma_n>0$ such that
        \begin{equation}\label{eq:half-flux}
            \sigma_n\int_{I_\pm}\Omega_{x_0}(x)\mathcal E_h(x)\dd x
            \le\left[\frac12\left(\ell a^2+\ell^{-1}(a')^2\right)
            \mp\langle z,z_x\rangle\right]_{x=x_0}.
        \end{equation}
        In particular, at any section $x_0$ where $A_h'(x_0)=\ell(x_0)A_h(x_0)\ne0$, one has
        \begin{equation}\label{eq:section-sign}
            \langle h(x_0),h_x(x_0)\rangle
            =\left[\ell a^2+\langle z,z_x\rangle\right]_{x=x_0}>0.
        \end{equation}
    \end{lemma}
    \begin{proof}
        In either case $h$ is smooth up to $\theta=\pm\pi/2$, even in $\theta$, and solves \eqref{eq:secant-equation}, where vanishing of $mh_\theta$ at both poles allows multiplying by $m j$ and integrating by parts to show that
        \begin{equation*}
        \int_I m h_{xx}j\dd\theta
        =\int_I m\left[h_\theta j_\theta+\left(\frac{n^2}4-B\right)hj\right]\dd\theta
        =\mathfrak a_B\left(h(x),j\right),
        \end{equation*}
        first for smooth even $j$ and then for all $j\in H^1_{m,\mathrm{ev}}$ by \eqref{eq:compact-form}.

        Splitting the mean on $I_+$ into two components arranged to cancel the mixed terms in the angular form by symmetry, set $\bar\lambda(x)=\mathfrak a_B[e_0]$ and define, for any $C^1$ function $\ell>0$, continuous $k>0$ and weight $\Omega>0$ satisfying $\Omega'=-2k\Omega$ on $I_+$,
        \begin{equation*}
        \mathscr F=\langle z,z_x\rangle-\frac12\left(\ell a^2+\ell^{-1}(a')^2\right),\quad
        a_\pm=\frac12(a\pm\ell^{-1}a').
        \end{equation*}
        Testing the weak equation against $e_0$ and $z$ and using $z\perp e_0$, we obtain $a''=\mathfrak a_B(h,e_0)$ and $\langle z,z_x\rangle'=\|z_x\|_{L^2_m}^2+\mathfrak a_B(h,z)$. Differentiating the scalar part and then the full flux, we find, in view of $4a_-a_+=a^2-\ell^{-2}(a')^2$, that
        \begin{gather*}
        \frac12\left(\ell a^2+\ell^{-1}(a')^2\right)'
        =\ell aa'+\ell^{-1}a'a''+2\ell'a_-a_+,\\
        \mathscr F'=\|z_x\|_{L^2_m}^2-\ell aa'-2\ell'a_-a_+
        +\mathfrak a_B(h,z-\ell^{-1}a'e_0).
        \end{gather*}
        With $w=z+a_- e_0$ one has $h=w+a_+ e_0$ and $z-\ell^{-1}a'e_0=w-a_+ e_0$, for which symmetry of $\mathfrak a_B$ implies $\mathfrak a_B(h,z-\ell^{-1}a'e_0)=\mathfrak a_B(w+a_+ e_0,w-a_+ e_0)=\mathfrak a_B[w]-\bar\lambda a_+^2$; subtracting $2k\mathscr F$ via
        \begin{equation*}
        -\ell aa'=\ell^2(a_-^2-a_+^2),\quad
        \ell a^2+\ell^{-1}(a')^2=2\ell(a_-^2+a_+^2),\quad
        \|z\|_{L^2_m}^2=\|w\|_{L^2_m}^2-a_-^2,
        \end{equation*}
        and completing the square in $\|z_x\|_{L^2_m}^2-2k\langle z,z_x\rangle$ shows that
        \begin{equation}\label{eq:flux-completion}
            \begin{aligned}
                \frac{(\Omega\mathscr F)'}{\Omega}
                &=\|z_x-kz\|_{L^2_m}^2+\mathfrak a_B[w]-k^2\|w\|_{L^2_m}^2\\
                &\quad+(\ell+k)^2a_-^2+\sigma a_+^2-2\ell'a_-a_+,\quad
                \sigma:=2\ell k-\ell^2-\bar\lambda.
            \end{aligned}
        \end{equation}

        In \eqref{eq:flux-completion} we use $B\le qB_*$ and $B\ge n(n+2)q/4$ from \eqref{eq:secant-bounds} to obtain, respectively,
        \begin{equation*}
        \begin{gathered}
            \mathfrak a_B[w]-k^2\|w\|_{L^2_m}^2
            \ge(1-q)\left(\mathfrak a_0[w]-d_0\|w\|_{L^2_m}^2\right)
            +q\left(\mathfrak a_*[w]-K\|w\|_{L^2_m}^2\right),\\
            \bar\lambda\le (1-q)\frac{n^2}{4}-\frac n2 q,
        \end{gathered}
        \end{equation*}
        where $\mathfrak a_0$ is the form of $\mathscr A[0]=-D_\theta+\frac{n^2}{4}$. By Cauchy--Schwarz, $2\ell k\ge 2(1-q)d_0+2q\sqrt{d_1K}$. The endpoint constants satisfy
        \begin{equation*}
        4d_1K=4\left(4+\frac{9n}{8}\right)\left(1+\frac n8\right)
        =\left(4+\frac{3n}{4}\right)^2+\frac n2.
        \end{equation*}
        Using $2\sqrt{d_1K}\ge 4+3n/4$ in the two coefficients shows that
        \begin{equation*}
        \begin{aligned}
            (\ell+k)^2&\ge 4(1-q)d_0+q\left(d_1+K+4+\frac{3n}{4}\right)
            =4(1-q)d_0+qS_1,\\
            \sigma&\ge (1-q)\left(d_0-\frac{n^2}{4}\right)
            +q\left(4+\frac{3n}{4}-d_1+\frac n2\right)
            =4(1-q)+\frac n8 q.
        \end{aligned}
        \end{equation*}
        To estimate $2|\ell'a_-a_+|$, we differentiate $\ell^2=d_0-\frac{n(2n-9)}8q$ and use $|q'|\le q\sqrt{1-q}$ to obtain
        \begin{equation*}
        (\ell')^2\le\frac{n^2(2n-9)^2}{256\ell^2}q^2(1-q)
        \le\frac{n}{18}d_0\,q(1-q),
        \end{equation*}
        where $(2n-9)^2\le16d_0$ and $\ell^2\ge\frac{9n}{8}q$. Young's inequality now implies that
        \begin{gather*}
            2|\ell'a_-a_+|\le (1-q)d_0a_-^2+\frac{n}{16}qa_+^2,\\
            (\ell+k)^2a_-^2+\sigma a_+^2-2\ell'a_-a_+
            \ge\left(3(1-q)d_0+qS_1\right)a_-^2+\left(4(1-q)+\frac{nq}{16}\right)a_+^2 .
        \end{gather*}
        Substituting into \eqref{eq:flux-completion} and using $a_-=\langle w,e_0\rangle$ shows that
        \begin{equation}\label{eq:interpolated-form}
            \frac{(\Omega\mathscr F)'}{\Omega}
            \ge\|z_x-kz\|_{L^2_m}^2+(1-q)\,\mathfrak b_0[w]+q\,\mathfrak b_1[w]
            +\left(4(1-q)+\frac{n}{16}q\right)a_+^2,
        \end{equation}
        where
        \begin{equation*}
            \begin{aligned}
                \mathfrak b_0[w]&:=\mathfrak a_0[w]-d_0\|w\|_{L^2_m}^2+3d_0|\langle w,e_0\rangle|^2,\\
                \mathfrak b_1[w]&:=\mathfrak a_*[w]-K\|w\|_{L^2_m}^2+S_1|\langle w,e_0\rangle|^2.
            \end{aligned}
        \end{equation*}

        Estimate \eqref{eq:angular-rank-one} implies $\mathfrak b_1[w]\ge\delta_n\|w\|_{L^2_m}^2$ via $\langle\Pi_0w,w\rangle=|\langle w,e_0\rangle|^2$. For $\mathfrak b_0$, setting $g(\theta)=\sin^2\theta-1/(n+2)$ and differentiating directly shows that
        \begin{equation*}
        D_\theta g=\frac{2}{m}(m\sin\theta\cos\theta)_\theta
        =2\left(1-(n+2)\sin^2\theta\right)=-2(n+2)g,\quad
        \mathscr A[0]g=\frac{(n+4)^2}{4}g;
        \end{equation*}
        as $g$ has a unique simple zero on $(0,\pi/2)$, the Picone identity of Lemma~\ref{lem:endpoint-spectrum} with $g$ in place of $h$ implies $\lambda_1^{\mathrm{ev}}(\mathscr A[0])\ge(n+4)^2/4$, meaning $\mathfrak b_0[z]\ge 2n\|z\|_{L^2_m}^2$ for even $z\perp e_0$ whereas $\mathfrak b_0[e_0]=n^2/4+2d_0$ with zero cross term. Together with \eqref{eq:compact-form} and $B_*\le C_n/\cos\theta$, this shows for $w\in H^1_{m,\mathrm{ev}}$ that
        \begin{equation*}
        \mathfrak b_i[w]\ge c_n\|w\|_{L^2_m}^2,\quad
        \mathfrak b_i[w]\ge\frac12\|w\|_{H^1_m}^2-C_n\|w\|_{L^2_m}^2
        \quad\text{for }i=0,1,
        \end{equation*}
        whose convex combination for small $\varepsilon>0$ implies that
        \begin{equation*}
        \mathfrak b_i[w]\ge
        \left((1-\varepsilon)c_n-\varepsilon C_n\right)\|w\|_{L^2_m}^2
        +\frac{\varepsilon}{2}\|w\|_{H^1_m}^2
        \ge\frac{\varepsilon}{2}\|w\|_{H^1_m}^2.
        \end{equation*}
        Using $h=w+a_+ e_0$ and $h_x=(z_x-kz)+kz+\ell(a_+-a_-)e_0$ with $k,\ell$ uniformly bounded, \eqref{eq:interpolated-form} implies for a dimensional constant $\sigma_n>0$ that
        \begin{equation}\label{eq:block-positive}
            (\Omega\mathscr F)'\ge\sigma_n\Omega
            \left(\|h\|_{H^1_m}^2+\|h_x\|_{L^2_m}^2\right).
        \end{equation}

        On $I_\pm$ write $x=x_0\pm t$ with $t\ge0$. On $I_-$ the change of variable reverses the signs of $a'$ and $z_x$, while $\partial_t\Omega_{x_0}=-2k\Omega_{x_0}$ on both half-lines. Thus \eqref{eq:block-positive} holds in the variable $t$ on each half-line.

        For $h=v_1-v_2$ we have $\sup_\R\mathcal E_h<\infty$ by \eqref{eq:translated-profiles}, whence $\Omega_{x_0}\mathcal E_h\in L^1(\R)$ by \eqref{eq:weight-gap}. For $h\in\mathscr J_v$ this integrability is part of \eqref{eq:weighted-jacobi}. In either case the nondecreasing function $\Omega_{x_0}\mathscr F$ tends to zero as $t\to\infty$, since $|\Omega_{x_0}\mathscr F|\le C_n\Omega_{x_0}\mathcal E_h$. Integrating \eqref{eq:block-positive} over $[0,\infty)$ now proves \eqref{eq:half-flux}.

        To obtain \eqref{eq:section-sign}, recall that $A_h=M_n^{1/2}a$. When $a'(x_0)=\ell(x_0)a(x_0)\ne0$, the integral over $I_-$ is strictly positive and the right-hand side reduces to $\ell a^2+\langle z,z_x\rangle$ at $x_0$.
    \end{proof}

    \begin{proposition}\label{prop:observation}
        Let $h=v_1-v_2$ or $h\in\mathscr J_v$, with weights as in Lemma~\ref{lem:half-flux}. For any $x_0\in\R$,
        \begin{equation}\label{eq:observation}
            \int_\R\Omega_{x_0}\mathcal E_h\dd x
            \le C_n\left(A_h(x_0)^2+A_h'(x_0)^2\right).
        \end{equation}
        Consequently, the mean and its derivative at one section determine a profile in $\mathcal V$ or a field in $\mathscr J_v$, and $\dim\mathscr J_v\le2$. If the underlying profiles lie between $\delta>0$ and $M$, then for $R>0$ and every integer $j\ge0$,
        \begin{equation}\label{eq:local-observation}
            \|h\|_{C^j([-R,R]\times\overline I)}
            \le C_j\left(|A_h(0)|+|A_h'(0)|\right),
        \end{equation}
        where $C_j$ depends only on $n,j,\delta,M$ and $R$.
    \end{proposition}
    \begin{proof}
        Adding \eqref{eq:half-flux} over $I_+$ and $I_-$ with $a=A_h/\sqrt{M_n}$ shows that
        \begin{equation*}
        \sigma_n\int_\R\Omega_{x_0}\mathcal E_h\dd x
        \le\sum_{\pm}\left[\frac12\left(\ell a^2+\ell^{-1}(a')^2\right)\mp\langle z,z_x\rangle\right]=\ell a^2+\ell^{-1}(a')^2
        =\frac{\ell A_h^2+\ell^{-1}(A_h')^2}{M_n}
        \end{equation*}
        evaluated at $x_0$, proving \eqref{eq:observation} by uniform boundedness of $\ell$ and $\ell^{-1}$; vanishing section data imply $h=0$, and $h\mapsto(A_h(x_0),A_h'(x_0))$ embeds $\mathscr J_v$ linearly into $\R^2$.

        For the local bounds, set $J=[-R-1,R+1]$: surface measure on $\Sigma$ is comparable by \eqref{eq:cylinder-volume} to $(\cos\theta)^{n-1}\dd\theta\dd\omega$, and applying \eqref{eq:compact-form} at each $x$ together with $\Omega_0\ge e^{-2\sqrt{d_0}(R+1)}$ on $J$ and \eqref{eq:observation} shows that
        \begin{equation*}
        \|h\|_J^2\le C_n\int_J\int_I |h|^2(\cos\theta)^{n-1}\dd\theta\dd x
        \le C_n'\int_J\|h(x)\|_{H^1_m}^2\dd x
        \le C_R\left(A_h(0)^2+A_h'(0)^2\right).
        \end{equation*}
        When $h\in\mathscr J_v$, $\rho^{-n}h$ is a Jacobi field at $\rho^{-n}v$ by \eqref{eq:jacobi-transform}, and in both cases \eqref{eq:section-stability} bounds $2j$ derivatives on $[-R,R]\times\Sigma$ by $C\|h\|_J$, from which \eqref{eq:whitney} controls the angular derivatives to prove \eqref{eq:local-observation}.
    \end{proof}

    \begin{corollary}\label{cor:reflections}
        For a nonstationary $v\in\mathcal V$, each critical point $x_*$ of $A_v$ is nondegenerate and is a \emph{reflection section},
        \begin{equation*}
        v(x_*+x,\theta)=v(x_*-x,\theta)\quad\text{for }x\in\R,\ \theta\in\overline I.
        \end{equation*}
        Twice the distance between distinct reflection sections is a period, and when $T$ is the least period, the only critical points of the mean modulo $T$ are a maximum and a minimum separated by $T/2$.
    \end{corollary}
    \begin{proof}
        The profiles $v(x_*+x,\theta)$ and $v(x_*-x,\theta)$ have the same data $(A_v(x_*),0)$ at $x=0$ and hence coincide by Proposition~\ref{prop:observation}. By \eqref{eq:section-bounds}, \eqref{eq:whitney} and \eqref{eq:weight-gap}, $v_x\in\mathscr J_v$. As $v_x\not\equiv0$, another application of Proposition~\ref{prop:observation} shows that $(A_{v_x}(x_*),A_{v_x}'(x_*))=(0,A_v''(x_*))\ne(0,0)$.

        Composing the reflections at two critical points $x_1<x_2$, we obtain a period $2(x_2-x_1)$. If $x_2-x_1<T$, then $2(x_2-x_1)\in T\mathbb Z\cap(0,2T)=\{T\}$. Thus the maximum and minimum are the only critical points of the mean modulo $T$.
    \end{proof}

    \section{Hamiltonian classification}\label{sec:global}

    Following Jin, Liao and Xiong \cite[Section~3]{JLX26a}, we first prove that every nonstationary profile is periodic in $x$. Translating a minimum of its angular mean to $x=0$, we may then parametrize the profile by the minimum value $d$, since the data $(A_v(0),A_v'(0))=(d,0)$ determine it uniquely. We find the range of $d$ and use \eqref{eq:section-sign} to prove that the Hamiltonian is strictly decreasing in $d$.

    \subsection{The stationary profile and periodicity}

    \begin{lemma}\label{lem:pole-regularity}
        In either coordinate \eqref{eq:pole-coordinates}, suppose $h\in H^1_m$ satisfies weakly for $0<r<r_0<\pi$
        \begin{equation*}
        (mh_r)'=(\sin r)^{n-1}G(r,h),\quad |G(r,t)|\le C(1+|t|^p),
        \end{equation*}
        where $G$ is continuous up to $r=0$. Then $h$ extends to a $C^1$ function at the pole and
        \begin{equation}\label{eq:V-endpoint-integral}
            h_r(r)=\left(\frac r{\sin r}\right)^n
            \int_0^1 t^{n-1}\left(\frac{\sin(rt)}{rt}\right)^{n-1}
            G(rt,h(rt))\dd t.
        \end{equation}
        In particular, $h_r(0)=G(0,h(0))/n$. If $G$ is smooth near $(0,h(0))$, then $h$ is smooth up to the pole. If $|G(r,t)|\le C|t|$ near $(0,0)$ and $h(0)=0$, then $h$ vanishes near the pole.
    \end{lemma}
    \begin{proof}
        By \eqref{eq:pointwise-collar}, $h(r)=O(r^{-\sigma_0})$ as $r\downarrow0$, where $\sigma_0=(n-1)/2$ for $n>1$ and $\sigma_0=1/4$ for $n=1$. Since $p\sigma_0<n$ in every dimension $n\ge1$, $(\sin r)^{n-1}G(r,h)$ is integrable near $0$, and $mh_r$ has a finite limit there. This limit must vanish, for otherwise the nonintegrability of $m^{-1}=(\sin r)^{-n}$ would contradict the integrability of $m|h_r|^2$. Hence
        \begin{equation*}
        m(r)h_r(r)=\int_0^r(\sin s)^{n-1}G(s,h(s))\dd s,
        \end{equation*}
        and substituting $s=rt$ produces \eqref{eq:V-endpoint-integral}.

        Whenever $h=O(r^{-\sigma})$ with $0<\sigma\le\sigma_0$, the representation \eqref{eq:V-endpoint-integral} implies that $h_r=O(r^{-p\sigma})$, and as long as $p\sigma>1$, integrating improves the exponent from $\sigma$ to $p\sigma-1$ in view of
        \begin{equation*}
        \sigma-(p\sigma-1)=1-\frac2n\sigma\ge 1-\frac2n\sigma_0>0.
        \end{equation*}
        Reaching $p\sigma\le1$ in finitely many steps, and passing through $h=O(1+|\log r|)$ to any $0<\sigma<1/p$ in the borderline case $p\sigma=1$, makes $h_r$ integrable, whereby $h$ extends continuously to $r=0$. At $r=0$ the smooth kernel in \eqref{eq:V-endpoint-integral} reduces to $t^{n-1}$, from which continuity determines the stated value of $h_r(0)$, and repeated differentiation of \eqref{eq:V-endpoint-integral} proves smoothness up to the pole whenever $G$ is smooth.

        Finally, under the linear bound $|G(r,t)|\le C|t|$ near $(0,0)$ with $h(0)=0$, one has $|h_r(r)|\le C\sup_{[0,r]}|h|$ for small $r$, whose integration over $[0,r]$ shows that $\sup_{[0,r]}|h|\le Cr\sup_{[0,r]}|h|$ and implies that $h$ vanishes near $0$.
    \end{proof}

    \begin{proposition}\label{lem:stationary}
        Equation \eqref{eq:cylinder} admits a unique positive stationary solution $V\in C^\infty(\overline I)$. Moreover, $V$ is even on $\overline I$ and its Hamiltonian energy is
        \begin{equation*}
            H(V)=H_c:=-\frac{p-1}{2(p+1)}\|V\|_{H^1_m}^2<0.
        \end{equation*}
    \end{proposition}
    \begin{proof}
        Following Afeltra \cite{Afeltra26}, define
        \begin{equation*}
        \Lambda=\inf\Big\{\|f\|_{H^1_m}^2:
        f\in H^1_m,\quad
        \|f\|_{L^{p+1}(I,(\cos\theta)^{n-1}\dd\theta)}=1\Big\}.
        \end{equation*}
        Passing to a subsequence, we may assume that a minimizing sequence converges weakly in $H^1_m$. By the compact embedding of Lemma~\ref{lem:form-domain} with $q=p+1$, the limit satisfies the normalization constraint and hence attains $\Lambda$ by weak lower semicontinuity \cite[Chapters~3 and~8]{Brezis11}. Replacing the minimizer by its absolute value, we obtain a nonnegative minimizer $f_*\in H^1_m$ satisfying
        \begin{equation*}
        -D_\theta f_*+\frac{n^2}{4} f_*=\Lambda(\cos\theta)^{-1}f_*^p,
        \quad \Lambda=\|f_*\|_{H^1_m}^2>0.
        \end{equation*}
        By the strong maximum principle, $f_*>0$ in $I$. Put $V=(\Lambda/n^2)^{1/(p-1)}f_*$ and apply Lemma~\ref{lem:pole-regularity} with $G(r,t)=\frac{n^2}{4}(\sin r)t-n^2|t|^{p-1}t$. If $V$ vanished at either pole, it would vanish in a neighborhood of that pole, contradicting interior positivity. Thus $V(\pm\pi/2)>0$, and the smoothness of $G$ near these values implies $V\in C^\infty(\overline I)$.

        Near the punctured vertical axis, $\pi/2-|\theta|=\arctan(|z|^2/|t|)$, so the lift $\rho^{-n}V(\theta)$ is smooth across $\{z=0\}\setminus\{0\}$. By \eqref{eq:cyl-operator-id} it solves \eqref{eq:cr-yamabe} and has a nonremovable singularity at the origin. It follows from Theorem~\ref{thm:global-symmetry} that $V$ is even. Testing the stationary equation against $V$ and substituting into \eqref{eq:hamiltonian}, we obtain
        \begin{gather}\label{eq:stationary-test}
        \|V\|_{H^1_m}^2=\int_I m\left(V_\theta^2+\frac{n^2}4 V^2\right)\dd\theta
        =n^2\int_I(\cos\theta)^{n-1}V^{p+1}\dd\theta,\\
        H(V)=\left(\frac1{p+1}-\frac12\right)\|V\|_{H^1_m}^2<0.\notag
        \end{gather}

        To verify uniqueness, let $V_1$ and $V_2$ be positive stationary solutions; both are even, and their difference lies in the kernel of $\mathscr A[B]$ for the secant potential $B$ in \eqref{eq:secant-def}. For any $a,b>0$,
        \begin{equation*}
        p\int_0^1\left(\sigma a+(1-\sigma)b\right)^{p-1}\dd\sigma
        >p\int_0^1(\sigma a)^{p-1}\dd\sigma=a^{p-1},
        \end{equation*}
        from which $B>n^2 V_1^{p-1}/\cos\theta$, and applying \eqref{eq:stationary-test} to $V_1$ shows that
        \begin{equation*}
        \mathfrak a_B[V_1]=\|V_1\|_{H^1_m}^2-\int_I m B V_1^2\dd\theta=
        \int_I m\left(\frac{n^2 V_1^{p-1}}{\cos\theta}-B\right)V_1^2\dd\theta<0.
        \end{equation*}
        Combining the Rayleigh principle with Lemmas~\ref{lem:secant} and~\ref{lem:endpoint-spectrum} implies that
        \begin{equation*}
        \lambda_0^{\mathrm{ev}}(\mathscr A[B])
        \le\frac{\mathfrak a_B[V_1]}{\|V_1\|_{L^2_m}^2}<0<\Lambda_*
        \le\lambda_1^{\mathrm{ev}}(\mathscr A[B]),
        \end{equation*}
        and $\mathscr A[B](V_1-V_2)=0$ therefore requires $V_1=V_2$.
    \end{proof}

    \begin{lemma}\label{lem:stationary-spectrum}
        All eigenvalues of $\mathscr A_V$ on $L^2_m$ are simple, with smooth eigenfunctions in $C^\infty(\overline I)$, and satisfy
        \begin{equation*}
        \lambda_0(\mathscr A_V)=-\nu_c^2<0,\quad
        \lambda_1(\mathscr A_V)=1,\quad
        \lambda_j(\mathscr A_V)>1\quad\text{for }j\ge2.
        \end{equation*}
        The ground state $\phi_c$ is even and the second eigenfunction is odd. Choose $\phi_c>0$ on $\overline I$ with $\|\phi_c\|_{L^2_m}=1$. Then the weighted even Jacobi space at $V$ is
        \begin{equation}\label{eq:stationary-jacobi}
            \mathscr J_V=\operatorname{span}\big\{\phi_c(\theta)\cos(\nu_c x),\,
            \phi_c(\theta)\sin(\nu_c x)\big\}.
        \end{equation}
    \end{lemma}
    \begin{proof}
        Let $\phi\in H^1_m$ be an eigenfunction with eigenvalue $\lambda$. Applying Lemma~\ref{lem:pole-regularity} with $G(r,t)=\left((\frac{n^2}{4}-\lambda)\sin r-n^2pV^{p-1}\right)t$, we find that $\phi\in C^\infty(\overline I)$. If $\phi$ vanished at either pole, it would vanish in a neighborhood of that pole and hence on $I$ by uniqueness for the ordinary differential equation. Evaluation at either pole is therefore injective on each eigenspace, proving simplicity.

        From $\mathfrak a_V[V]=-(p-1)\|V\|_{H^1_m}^2<0$ it follows that $\lambda_0(\mathscr A_V)=-\nu_c^2<0$, with a normalized ground state $\phi_c$ that is even and strictly positive on $\overline I$. On the odd subspace, Lemma~\ref{lem:geometric-fields} evaluated at $V$ supplies the odd eigenfunction
        \begin{equation*}
        \psi(\theta)=\frac n2(\sin\theta)V(\theta)-(\cos\theta)V_\theta(\theta),\quad
        \mathscr A_V\psi=\psi,\quad
        \psi>0\quad\text{on }(0,\pi/2].
        \end{equation*}
        An odd minimizer has zero trace at $\theta=0$. Replacing it on $(0,\pi/2)$ by its absolute value and extending oddly, we obtain a minimizer whose inner product with $\psi$ is positive. By orthogonality of distinct eigenspaces, the lowest odd eigenvalue is therefore $1$. For the higher even eigenvalues, Lemmas~\ref{lem:secant} and~\ref{lem:endpoint-spectrum} imply $\lambda_j^{\mathrm{ev}}(\mathscr A_V)\ge\Lambda_*>1$.

        Finally, from $\mathscr L_V(\phi_c f)=-\phi_c(f''+\nu_c^2 f)$ and the weight estimate \eqref{eq:weight-gap}, the two bounded fields in \eqref{eq:stationary-jacobi} belong to $\mathscr J_V$, and Proposition~\ref{prop:observation} implies that they span $\mathscr J_V$.
    \end{proof}

    \begin{proposition}\label{prop:global-periodicity}
        Every nonstationary profile $v\in\mathcal V$ admits a least positive period in $x$.
    \end{proposition}
    \begin{proof}
        Suppose that $v$ has no positive period. By Corollary~\ref{cor:reflections}, $A_v$ has at most one critical point. Being bounded and eventually strictly monotone, $A_v$ has a finite limit $A_\infty$ at $+\infty$. Since $\inf_\R A_v\ge M_n\inf v>0$, we may choose $x_j\to+\infty$ such that $v_j=\tau_{x_j}v\to w\in\mathcal V$ in $C^\infty_{\mathrm{loc}}$ by Proposition~\ref{prop:compactness}. Then
        \begin{equation*}
        A_w(x)=\lim_{j\to\infty} A_v(x_j+x)=A_\infty
        \end{equation*}
        for every $x\in\R$. Thus $w$ and each translate $\tau_s w$ have the same data $(A_\infty,0)$ at $x=0$ and coincide by Proposition~\ref{prop:observation}. Hence $w$ is stationary, and by Proposition~\ref{lem:stationary} we have $w=V$ and $A_\infty=A_V$.

        To linearize around $V$, define
        \begin{equation*}
        \varepsilon_j=\left((A_{v_j}(0)-A_V)^2+A_{v_j}'(0)^2\right)^{1/2},
        \quad h_j=\frac{v_j-V}{\varepsilon_j}.
        \end{equation*}
        Since $v_j\ne V$, we have $\varepsilon_j>0$ by Proposition~\ref{prop:observation}. Dividing \eqref{eq:local-observation} by $\varepsilon_j$ and using the uniform upper and positive lower bounds on $v_j$ and $V$, we obtain uniform $C^k$ bounds for $h_j$ on compact cylinders. Passing to a subsequence, we may assume that $h_j$ converges locally smoothly to an even function $h$ with $A_h(0)^2+A_h'(0)^2=1$. The potential in \eqref{eq:secant-def} converges locally uniformly for $\theta\in I$ to $n^2pV^{p-1}/\cos\theta$, so $\mathscr L_V h=0$ by \eqref{eq:secant-equation}.

        For the pairs $(v_j,V)$, the equatorial ratios $q_j$ in \eqref{eq:equator-ratio} converge locally uniformly to $4V(0)^{2/n}$. Thus $k_j=\sqrt{(1-q_j)d_0+q_jK}$ converges to the constant associated with $(V,V)$, and the weights $\Omega_0^{(j)}$ in \eqref{eq:weight-def} converge locally uniformly to $\Omega_0$. Dividing \eqref{eq:observation} by $\varepsilon_j^2$ and applying Fatou's lemma, we obtain
        \begin{equation*}
        \int_\R\Omega_0\mathcal E_h\dd x
        \le\liminf_{j\to\infty}\int_\R\Omega_0^{(j)}\mathcal E_{h_j}\dd x
        \le C_n,
        \end{equation*}
        from which $h\in\mathscr J_V$ and, by \eqref{eq:stationary-jacobi},
        \begin{equation*}
        A_h(x)=\left(\int_I m\phi_c\dd\theta\right)
        \left(b_1\cos(\nu_c x)+b_2\sin(\nu_c x)\right),
        \quad\text{with }(b_1,b_2)\ne(0,0).
        \end{equation*}
        As $\phi_c>0$, $A_h$ changes sign on $[0,2\pi/\nu_c]$. Yet for all large $j$ the functions $A_{h_j}(x)=(A_v(x_j+x)-A_\infty)/\varepsilon_j$ have a fixed sign on this interval, since $A_v$ approaches $A_\infty$ monotonically. This contradiction proves that $v$ is periodic. Its periods form a nontrivial proper closed subgroup of $\R$ and hence have a least positive generator.
    \end{proof}

    \subsection{The periodic problem}

    To vary the period in a fixed function space, we write $v(x,\theta)=U(\nu x,\theta)$ with $\nu=2\pi/T$, so that $U$ is $2\pi$-periodic in $\tau=\nu x$. On the $l$th Fourier mode the linear part of \eqref{eq:cylinder}, multiplied by $-\cos\theta$, acts as $(\cos\theta)(-D_\theta+d^2)$ with $d^2=n^2/4+\nu^2l^2$. The two resolvent estimates below account for the different angular weights of $U^p$ and $(\cos\theta)U_{\tau\tau}$.

    \begin{lemma}\label{lem:periodic}
        For every $d\ge n/2$ and $f\in C(\overline I)$, the weak boundary-value problem $(\cos\theta)(-D_\theta+d^2)y=f$ admits a unique solution $y=R_df\in H^1_m$, characterized by
        \begin{equation*}
        \int_I m(\theta)\left(y_\theta h_\theta+d^2yh\right)\dd\theta
        =\int_I (\cos\theta)^{n-1}f(\theta)h(\theta)\dd\theta
        \quad\text{for all }h\in H^1_m.
        \end{equation*}
        Moreover, $R_df\in C^1(\overline I)$, $R_d$ is a compact linear operator on $C(\overline I)$, and there exists a dimensional constant $C_n>0$ such that
        \begin{equation}\label{eq:periodic-estimate}
            d\|R_df\|_\infty+d^2\left\|R_d\left((\cos\theta)f\right)\right\|_\infty
            \le C_n\|f\|_\infty.
        \end{equation}
    \end{lemma}
    \begin{proof}
        Coercivity on $H^1_m$ together with Lemma~\ref{lem:form-domain} guarantees existence and uniqueness via the Lax--Milgram theorem, and for real data $f_1\le f_2$, testing the difference equation against $h=(R_df_1-R_df_2)_+$ shows that
        \begin{equation*}
        \int_I m\left(|h_\theta|^2+d^2h^2\right)\dd\theta
        =\int_I(\cos\theta)^{n-1}(f_1-f_2)h\dd\theta\le0,
        \end{equation*}
        from which $R_df_1\le R_df_2$. Writing $c=\cos\theta$, comparison with the constant functions $\pm d^{-2}$ implies, for real $f$ with $|f|\le1$, that
        \begin{equation*}
        -d^{-2}=R_d(-c)\le R_d(cf)\le R_d(c)=d^{-2}.
        \end{equation*}

        To estimate $R_df$ without the factor $c$, set $t=dc$ and $B=(5+e^{-t})/d$; vanishing of $mB_\theta$ at both poles together with $n-(n+1)c^2\ge1-2c^2\ge1-4t$ for $d\ge1/2$ shows that
        \begin{equation*}
        \begin{aligned}
        c(-D_\theta+d^2)B
        &=-c(1-c^2)B_{cc}-\left(n-(n+1)c^2\right)B_c+d^2cB\\
        &=5t+e^{-t}\left(tc^2+n-(n+1)c^2\right)\ge5t+(1-4t)e^{-t}\ge t+e^{-t}\ge1,
        \end{aligned}
        \end{equation*}
        whence $|R_df|\le B\le6/d$ by comparison for real $f$ with $|f|\le1$. Applying both estimates to $\Re(e^{i\alpha}f)$ for every $\alpha\in\R$, we obtain \eqref{eq:periodic-estimate} for complex data.

        Finally, near $\theta=\pm\pi/2$ we apply Lemma~\ref{lem:pole-regularity} to $y=R_df$ with $G(r,t)=d^2(\sin r)t-f(\pm(\pi/2-r))$. Using \eqref{eq:V-endpoint-integral} for $0\le r\le\pi/2$ and $\partial_\theta=\mp\partial_r$, we obtain
        \begin{equation*}
        \|y_\theta\|_\infty\le C_n(d^2\|y\|_\infty+\|f\|_\infty),\quad
        y_\theta(\pm\pi/2)=\pm f(\pm\pi/2)/n,
        \end{equation*}
        which places $y$ in $C^1(\overline I)$ and renders $R_d$ compact on $C(\overline I)$ by the Arzel\`a--Ascoli theorem.
    \end{proof}

    Introduce the real Wiener-type Banach algebra $\mathcal X$ of continuous Fourier series
    \begin{equation*}
    U(\tau,\theta)=\sum_{l\in\mathbb Z}U_l(\theta)e^{il\tau},\quad
    U_l\in C(\overline I;\C),\quad U_{-l}=\overline{U_l},\quad
    \|U\|_{\mathcal X}=\sum_{l\in\mathbb Z}\|U_l\|_\infty<\infty,
    \end{equation*}
    and let $X\subset\mathcal X$ be the closed subalgebra of functions even in both $\tau$ and $\theta$ (where $U_{-l}=U_l$ is real and even on $\overline I$). For $\nu>0$ define $K_\nu$ on $\mathcal X$ by
    \begin{equation*}
    (K_\nu f)_l=R_{d_l}f_l,\quad d_l=(\frac{n^2}{4}+\nu^2l^2)^{1/2}.
    \end{equation*}
    It follows from \eqref{eq:periodic-estimate} that
    \begin{equation*}
        \|K_\nu f\|_{\mathcal X}
        \le C_n\sum_{l\in\mathbb Z}d_l^{-1}\|f_l\|_\infty
        \le \frac{2C_n}{n}\|f\|_{\mathcal X},
    \end{equation*}
    and uniqueness in Lemma~\ref{lem:periodic} ensures that $R_d$ preserves evenness in $\theta$, which together with $d_{-l}=d_l$ implies that $K_\nu$ maps $X$ into $X$.

    Fixing a smooth strictly positive function $U_0\in X$, two integrations by parts in $\tau$ imply that $\|(U_0^a)_l\|_\infty\le C_a(1+l^2)^{-1}$ and therefore $U_0^a\in X$ for every $a\in\R$. Whenever $U\in X$ satisfies
    \begin{equation*}
        \|U_0^{-1}(U-U_0)\|_\infty\le\|U_0^{-1}(U-U_0)\|_{\mathcal X}<1,
    \end{equation*}
    one has $U>0$, and the binomial series
    \begin{equation*}
        U^a=U_0^a\sum_{j=0}^\infty\binom aj\left(U_0^{-1}(U-U_0)\right)^j
    \end{equation*}
    converges absolutely in $X$, making $U\mapsto U^a$ real analytic on this neighborhood. Setting
    \begin{equation*}
        F(\nu,U)=U-K_\nu(n^2U^p)\in X
    \end{equation*}
    for $\nu>0$ and $U$ in this neighborhood makes $F(\nu,U)=0$ equivalent, for smooth $U$, to \eqref{eq:cylinder} for $v(x,\theta)=U(\nu x,\theta)$, and multiplying $\mathscr L_v$ in \eqref{eq:angular-linearization} by $\cos\theta$ in the variable $\tau=\nu x$ transforms the linearized operator into
    \begin{equation*}
    \mathscr L_{\nu,U}=(\cos\theta)(-\nu^2\partial_\tau^2-D_\theta+\frac{n^2}{4})-n^2pU^{p-1}.
    \end{equation*}

    \begin{lemma}\label{lem:periodic-nonlinearity}
        In the above neighborhood of $U_0$, the map $(\nu,U)\mapsto F(\nu,U)$ is real analytic with values in $X$, and $D_UF(\nu,U)$ is Fredholm of index zero on $X$. Every solution of $F(\nu,U)=0$ in this neighborhood belongs to $C^\infty((\R/2\pi\mathbb Z)\times\overline I)$, and every real analytic curve of such solutions in $(0,\infty)\times X$ is real analytic in every $C^k$ norm.

        Fix such a solution $(\nu,U)$ and a smooth $f\in X$. A pair $(\sigma,Z)\in\R\times X$ satisfies $DF(\nu,U)[\sigma,Z]=K_\nu f$ if and only if
        \begin{equation}\label{eq:periodic-range}
            \mathscr L_{\nu,U}Z-2\nu\sigma(\cos\theta)U_{\tau\tau}=f
        \end{equation}
        holds weakly in each Fourier mode. In this case $Z\in C^\infty((\R/2\pi\mathbb Z)\times\overline I)$.
    \end{lemma}
    \begin{proof}
        \noindent\emph{Compactness and analyticity.}\enspace Truncating $K_\nu$ to modes $|l|\le L$ produces a finite sum of compact operators by Lemma~\ref{lem:periodic}, whereas \eqref{eq:periodic-estimate} bounds the tail norm by $C_n\sup_{|l|>L}d_l^{-1}\to0$ as $L\to\infty$, proving that $K_\nu$ is compact on $\mathcal X$. Defining $(B_\nu f)_l=l^2R_{d_l}((\cos\theta)f_l)$, we deduce from \eqref{eq:periodic-estimate} that
        \begin{equation*}
        \begin{aligned}
            \|\partial_\tau K_\nu f\|_{\mathcal X}
            &\le C_n\sum_l\frac{|l|}{d_l}\|f_l\|_\infty
            \le C_n\nu^{-1}\|f\|_{\mathcal X},\\
            \|B_\nu f\|_{\mathcal X}
            &\le C_n\sum_l\frac{l^2}{d_l^2}\|f_l\|_\infty
            \le C_n\nu^{-2}\|f\|_{\mathcal X}.
        \end{aligned}
        \end{equation*}
        For $Y=K_\mu f$, rewriting the mode equation for $Y_l$ in terms of $K_\nu$ shows that
        \begin{equation*}
        Y_l+(\mu^2-\nu^2)l^2R_{d_l}((\cos\theta)Y_l)=(K_\nu f)_l,
        \end{equation*}
        and as $(B_\nu f)_l$ depends linearly on $f_l$ alone, $B_\nu$ commutes with $\partial_\tau$, from which
        \begin{equation*}
        \left(\operatorname{Id}+(\mu^2-\nu^2)B_\nu\right)\partial_\tau^j K_\mu
        =\partial_\tau^j K_\nu\quad\text{for }j=0,1.
        \end{equation*}
        For $|\mu^2-\nu^2|<\|B_\nu\|^{-1}$, expanding via the Neumann series proves real analyticity of both operator families in operator norm. Combined with the real analyticity of $U\mapsto U^p$ verified above, this implies joint real analyticity of $F$; moreover, boundedness of multiplication by $n^2pU^{p-1}$ on $X$ together with the compactness of $K_\nu$ shows that
        \begin{equation*}
            D_UF(\nu,U)Z=Z-K_\nu(n^2pU^{p-1}Z)
        \end{equation*}
        is a compact perturbation of the identity and therefore Fredholm of index zero.

        \medskip\noindent\emph{Regularity at the poles.}\enspace Whenever $U=K_\nu(n^2U^p)$, induction in $j$ shows that
        \begin{equation*}
        \partial_\tau^{j+1}U=(\partial_\tau K_\nu)\partial_\tau^j(n^2U^p)\in\mathcal X,
        \end{equation*}
        with derivatives along any real-analytic solution curve depending real analytically on the curve parameter by the chain rule in the Banach algebra $\mathcal X$ and the analyticity of each power $U^{p-i}$. Finiteness of $\sum_l(1+l^2)\|U_l\|_\infty=\|U\|_{\mathcal X}+\|\partial_\tau^2U\|_{\mathcal X}$ permits summing \eqref{eq:V-endpoint-integral} across all Fourier modes to represent $U_r$ with $G$ replaced by
        \begin{equation*}
        (\sin r)\left(\frac{n^2}{4}U-\nu^2U_{\tau\tau}\right)-n^2U^p.
        \end{equation*}
        For $\pi/2<r_0<\pi$, the smooth kernel in \eqref{eq:V-endpoint-integral} defines a bounded linear operator on each $C^m([0,r_0])$ commuting with $\partial_\tau$, and induction then proves smoothness of all mixed derivatives of $U$ up to the poles together with real-analytic dependence along the curve in every $C^k$ norm.

        \medskip\noindent\emph{The linearized equation.}\enspace Differentiating $\left(\operatorname{Id}+(\mu^2-\nu^2)B_\nu\right)K_\mu=K_\nu$ at $\mu=\nu$ shows that $\partial_\nu K_\nu=-2\nu B_\nu K_\nu$, and at any solution $U=K_\nu(n^2U^p)$ the relation $-B_\nu U=K_\nu((\cos\theta)U_{\tau\tau})$ implies that
        \begin{equation*}
        DF(\nu,U)[\sigma,Z]
        =Z-K_\nu\left(n^2pU^{p-1}Z+2\nu\sigma(\cos\theta)U_{\tau\tau}\right).
        \end{equation*}
        By uniqueness in Lemma~\ref{lem:periodic}, the equation $DF(\nu,U)[\sigma,Z]=K_\nu f$ holds if and only if
        \begin{equation*}
        (\cos\theta)(-D_\theta+d_l^2)Z_l
        =n^2p(U^{p-1}Z)_l+2\nu\sigma(\cos\theta)(U_{\tau\tau})_l+f_l \quad\text{for all }l\in\mathbb Z,
        \end{equation*}
        which are the Fourier coefficients in $\tau$ of \eqref{eq:periodic-range}. Smoothness of $U$ and $f$ implies by induction that
        \begin{equation*}
        \partial_\tau^{j+1}Z=(\partial_\tau K_\nu)\partial_\tau^j
        \left(n^2pU^{p-1}Z+2\nu\sigma(\cos\theta)U_{\tau\tau}+f\right)\in\mathcal X
        \quad\text{for }j\ge0,
        \end{equation*}
        and summing \eqref{eq:V-endpoint-integral} over the Fourier modes of $Z$ as in the preceding step proves smoothness of $Z$ up to both poles.
    \end{proof}

    \subsection{Local bifurcation and continuation}

    Near the stationary profile $V$, we parametrize the bifurcating periodic branch by the projection of $U-V$ onto $\phi_c(\theta)\cos\tau$, whereas away from $V$ the angular mean at a reflection section serves as a local parameter. At $V$ one has $DH_V=0$ by \eqref{eq:first-variation}, and for any $h=\phi_c(b_1\cos(\nu_c x)+b_2\sin(\nu_c x))\in\mathscr J_V$ the second variation of \eqref{eq:hamiltonian} evaluated at $x=0$ reads
    \begin{equation}\label{eq:stationary-hessian}
        D^2H_V[h,h]=\|h_x(0)\|_{L^2_m}^2-\mathfrak a_V[h(0)]
        =\nu_c^2(b_1^2+b_2^2).
    \end{equation}

    \begin{proposition}\label{prop:small-branch}
        For some $\varepsilon_0>0$ there is a real-analytic curve
        \begin{equation*}
        (-\varepsilon_0,\varepsilon_0)\to(0,\infty)\times C^k\left((\R/2\pi\mathbb Z)\times\overline I\right),
        \quad r\longmapsto(\nu(r),U^{(r)}),
        \end{equation*}
        for every $k\ge0$, such that $U^{(r)}$ is even in both $\tau$ and $\theta$, $v^{(r)}(x,\theta)=U^{(r)}(\nu(r)x,\theta)$ belongs to $\mathcal V$, and
        \begin{equation*}
        U^{(0)}=V,\quad \nu(0)=\nu_c,\quad
        U^{(-r)}(\tau,\theta)=U^{(r)}(\tau+\pi,\theta),\quad \nu(-r)=\nu(r).
        \end{equation*}
        In every $C^k$ norm as $r\to0$,
        \begin{equation}\label{eq:small-branch}
            U^{(r)}(\tau,\theta)=V(\theta)+r\phi_c(\theta)\cos\tau+O(r^2),\quad
            \nu(r)=\nu_c+O(r^2).
        \end{equation}
        For $0<|r|<\varepsilon_0$, the profile $v^{(r)}$ has least positive period $2\pi/\nu(r)$ and Hamiltonian energy
        \begin{equation*}
        H(v^{(r)})=H_c+\frac12\nu_c^2r^2+O(r^4).
        \end{equation*}
    \end{proposition}
    \begin{proof}
        We apply the Crandall--Rabinowitz bifurcation theorem \cite[Theorem~1.7]{CR71} in its real-analytic version \cite[Theorem~8.3.1]{BT03}. Since $V$ is stationary, $F(\nu,V)=0$ for all $\nu>0$. By Lemma~\ref{lem:periodic-nonlinearity}, $F$ is real analytic near $(\nu_c,V)$ and $D_UF(\nu_c,V)$ is Fredholm of index zero.

        Every $Z\in\ker D_UF(\nu,V)$ is even in $\tau$. By \eqref{eq:periodic-range} with $U=V$, its $l$th cosine coefficient $\phi_l$ satisfies $(\mathscr A_V+\nu^2l^2)\phi_l=0$ on $L^2_{m,\mathrm{ev}}$. It follows from Lemma~\ref{lem:stationary-spectrum} that
        \begin{equation*}
        \ker D_UF(\nu_c,V)=\R\psi,\quad
        \psi(\tau,\theta):=\phi_c(\theta)\cos\tau,
        \end{equation*}
        making $\operatorname{Ran}D_UF(\nu_c,V)$ of codimension one.

        To verify transversality, differentiating $D_UF(\nu,V)\psi=(\nu^2-\nu_c^2)K_\nu((\cos\theta)\psi)$ at $\nu=\nu_c$ shows that
        \begin{equation*}
        \partial_\nu D_UF(\nu_c,V)\psi=2\nu_c K_{\nu_c}\left((\cos\theta)\psi\right)
        \notin\operatorname{Ran}D_UF(\nu_c,V),
        \end{equation*}
        for by \eqref{eq:periodic-range} the first cosine coefficient $z_1$ of any preimage would satisfy $(\mathscr A_V+\nu_c^2)z_1=2\nu_c\phi_c$, contradicting self-adjointness via
        \begin{equation*}
        2\nu_c=\langle(\mathscr A_V+\nu_c^2)z_1,\phi_c\rangle
        =\langle z_1,(\mathscr A_V+\nu_c^2)\phi_c\rangle=0.
        \end{equation*}

        The theorem now yields a locally unique nontrivial real-analytic branch through $(\nu_c,V)$. Since the tangent in the $U$ component is spanned by $\psi$, we may parametrize this branch by
        \begin{equation*}
        r=\frac1\pi\int_0^{2\pi}\langle U^{(r)}(\tau,\cdot)-V,\phi_c\rangle\cos\tau\dd\tau.
        \end{equation*}
        Taking the value $1$ on $\psi$, this projection defines a real-analytic coordinate $r$ along the branch with $\partial_r U^{(r)}|_{r=0}=\psi$, and as translation in $\tau$ by $\pi$ commutes with $F$ and reverses the sign of $r$, local uniqueness implies that
        \begin{equation*}
        U^{(-r)}(\tau,\theta)=U^{(r)}(\tau+\pi,\theta),\quad \nu(-r)=\nu(r).
        \end{equation*}
        Positivity of $U^{(r)}$ persists for small $|r|$, for which Lemma~\ref{lem:periodic-nonlinearity} places $v^{(r)}$ in $\mathcal V$ and ensures real analyticity of $U^{(r)}$ in every $C^k$ norm, proving \eqref{eq:small-branch}.

        For $0<|r|<\varepsilon_0$, nonvanishing of the first cosine mode ensures that $2\pi$ is the least positive period in $\tau$, and the half-period symmetry makes $H(v^{(r)})$ even in $r$; combining $\partial_r v^{(r)}|_{r=0}=\phi_c\cos(\nu_c x)$ and $DH_V=0$ with \eqref{eq:stationary-hessian} then shows that
        \begin{equation*}
        \left.\frac{d^2}{dr^2}H(v^{(r)})\right|_{r=0}
        =D^2H_V[\phi_c\cos(\nu_c x),\phi_c\cos(\nu_c x)]=\nu_c^2.
        \end{equation*}
    \end{proof}

    Away from $V$, the mean at a reflection section replaces the bifurcation parameter.

    \begin{proposition}\label{prop:mean-chart}
        Let $v\in\mathcal V$ be nonstationary with a reflection section at $x=0$, and put $d=A_v(0)$. For every $b$ sufficiently close to $d$, there exists a unique profile $w_b\in\mathcal V$ satisfying
        \begin{equation*}
        A_{w_b}(0)=b,\quad A_{w_b}'(0)=0,\quad w_d=v.
        \end{equation*}
        The least period $T(w_b)$ depends real analytically on $b$, as does the rescaled $2\pi$-periodic profile $U_b(\tau,\theta)=w_b(T(w_b)\tau/(2\pi),\theta)$ in every $C^k$ norm for $k\ge0$. Moreover, every $w\in\mathcal V$ sufficiently close to $v$ in $C^\infty_\mathrm{loc}(\R\times\overline I)$ satisfies $\tau_s w=w_b$ for a unique pair $(s,b)$ near $(0,d)$. At fixed $(x,\theta)$,
        \begin{equation}\label{eq:mean-tangent}
            j=\left.\partial_b w_b\right|_{b=d},\quad
            \mathscr J_v=\operatorname{span}\{v_x,j\}.
        \end{equation}
    \end{proposition}
    \begin{proof}
        Writing $v(x,\theta)=U(\nu x,\theta)$ with $\nu=2\pi/T$ for the least period $T$ from Proposition~\ref{prop:global-periodicity}, consider on $(0,\infty)\times X$ near $(\nu,U)$ the augmented map
        \begin{equation*}
        \Phi(\mu,Y)=\left(F(\mu,Y),A_Y(0)\right)\in X\times\R,
        \end{equation*}
        whose derivative $D\Phi(\nu,U)$ is a finite-rank perturbation of the index-zero Fredholm map $(\sigma,Z)\mapsto(D_UF(\nu,U)Z,\sigma)$ and therefore also Fredholm of index zero.

        For $(\sigma,Z)\in\ker DF(\nu,U)$, the variation $Z$ is taken at fixed $\tau$. Differentiating $Y(\mu x,\theta)$ instead at fixed $x$ and using $2\pi$-periodicity, we obtain
        \begin{equation}\label{eq:profile-variation}
            j(x,\theta)=Z(\nu x,\theta)+\sigma x U_\tau(\nu x,\theta),\quad
            j(x+T,\theta)-j(x,\theta)=\sigma T U_\tau(\nu x,\theta).
        \end{equation}
        In view of \eqref{eq:periodic-range} and $\mathscr L_v v_x=0$, one computes
        \begin{equation*}
        \begin{aligned}
            \mathscr L_v[Z(\nu x,\theta)]&=2\nu\sigma U_{\tau\tau}(\nu x,\theta),\\
            \mathscr L_v[\sigma x U_\tau(\nu x,\theta)]
            &=\frac{\sigma}{\nu}[\mathscr L_v,x]v_x
            =-\frac{2\sigma}{\nu}v_{xx}=-2\nu\sigma U_{\tau\tau}(\nu x,\theta),
        \end{aligned}
        \end{equation*}
        whence $\mathscr L_v j=0$. Since $j$ is even in both variables and grows at most linearly together with its first derivatives, $j\in\mathscr J_v$ by \eqref{eq:weight-gap}. If in addition $A_Z(0)=0$, then $A_j(0)=A_j'(0)=0$, and hence $j=0$ by Proposition~\ref{prop:observation}. As $U_\tau\not\equiv0$, the second identity in \eqref{eq:profile-variation} forces $\sigma=0$ and the first then forces $Z=0$. Thus $D\Phi(\nu,U)$ is injective and, being Fredholm of index zero, invertible.

        Applying the real-analytic inverse function theorem \cite[Theorem~15.3]{Deimling85} and Lemma~\ref{lem:periodic-nonlinearity}, we obtain a local real-analytic family $w_b(x,\theta)=U_b(\nu_b x,\theta)\in\mathcal V$ with the prescribed data. Proposition~\ref{prop:observation} ensures uniqueness in all of $\mathcal V$.

        By Corollary~\ref{cor:reflections} and continuity in $C^2$, $A_{U_b}$ still has exactly two nondegenerate critical points modulo $2\pi$. Thus $2\pi/\nu_b$ is the least positive period of $w_b$. Moreover, as $A_v''(0)\ne0$, every $w\in\mathcal V$ sufficiently close to $v$ in $C^2_{\mathrm{loc}}$ admits a unique shift $s$ near $0$ with $A_w'(s)=0$. Taking $b=A_w(s)$, we have
        \begin{equation*}
        (A_{\tau_s w}(0),A_{\tau_s w}'(0))=(b,0)=(A_{w_b}(0),A_{w_b}'(0)),
        \end{equation*}
        and therefore $\tau_s w=w_b$ by Proposition~\ref{prop:observation}.

        Finally, differentiating $b\mapsto w_b$ at fixed $x$ produces $j\in\mathscr J_v$ via \eqref{eq:profile-variation} with section data
        \begin{equation*}
        (A_j(0),A_j'(0))=(1,0),\quad
        (A_{v_x}(0),A_{v_x}'(0))=(0,A_v''(0)),
        \end{equation*}
        which together with $A_v''(0)\ne0$ and Proposition~\ref{prop:observation} implies \eqref{eq:mean-tangent}.
    \end{proof}

    \subsection{The Hamiltonian as a global parameter}

    \begin{proposition}
        Along the local family $b\mapsto w_b$ of Proposition~\ref{prop:mean-chart} centered at a reflection section $x=0$ of $v=w_d$, one has
        \begin{equation}\label{eq:mean-energy-sign}
            A_v''(0)\left.\frac{d}{db}H(w_b)\right|_{b=d}<0.
        \end{equation}
        In particular, $E=H(w_b)$ is a local real-analytic coordinate on the centered family. With $\partial_Ev$ taken along this centered family at fixed $(x,\theta)$,
        \begin{equation}\label{eq:energy-tangent}
            \mathscr J_v=\operatorname{span}\{v_x,\partial_Ev\},\quad
            \mathcal W(v_x,\partial_Ev)=1.
        \end{equation}
        For every nonstationary $P\in\mathcal V$,
        \begin{equation}\label{eq:energy-kernel}
            \ker\left(DH_P|_{\mathscr J_P}\right)=\R P_x.
        \end{equation}
    \end{proposition}
    \begin{proof}
        For $j$ in \eqref{eq:mean-tangent}, reflection symmetry implies $j_x(0)=v_x(0)=0$, and to invoke \eqref{eq:section-sign} we form the combination
        \begin{equation*}
        h=j+\frac{\ell(0)}{A_v''(0)}v_x,\quad
        (A_h(0),A_h'(0))=(1,\ell(0)).
        \end{equation*}
        Vanishing of $v_x(0)$ at the reflection section combines with \eqref{eq:first-variation} to show that
        \begin{equation*}
        \left.\frac{d}{db}H(w_b)\right|_{b=d}
        =\mathcal W(v_x,j)=-\langle v_{xx}(0),j(0)\rangle,
        \end{equation*}
        and substituting $h(0)=j(0)$ and $j_x(0)=0$ into \eqref{eq:section-sign} implies that
        \begin{equation*}
        0<\langle h(0),h_x(0)\rangle
        =\frac{\ell(0)}{A_v''(0)}\langle j(0),v_{xx}(0)\rangle
        =-\frac{\ell(0)}{A_v''(0)}\left.\frac{d}{db}H(w_b)\right|_{b=d},
        \end{equation*}
        which proves \eqref{eq:mean-energy-sign}. Evaluating the Hamiltonian at $x=0$ shows that $E(b)=H(w_b)$ is real analytic with $E'(d)\ne0$, and in the resulting local energy coordinate one has
        \begin{equation*}
        \partial_Ev=\frac{j}{E'(d)}\in\mathscr J_v,\quad
        \mathcal W(v_x,\partial_Ev)=DH_v[\partial_Ev]=1,
        \end{equation*}
        from which \eqref{eq:mean-tangent} implies \eqref{eq:energy-tangent}, and $DH_v[v_x]=\mathcal W(v_x,v_x)=0$ identifies $\ker(DH_v|_{\mathscr J_v})$ as $\R v_x$. For any translate $P=\tau_s v$, every element of $\mathscr J_P$ takes the form $\tau_s h$ with $h\in\mathscr J_v$ by \eqref{eq:jacobi-translation}, and combining \eqref{eq:first-variation} with the constancy of the Wronskian shows that
        \begin{equation*}
        DH_P[\tau_s h]=\mathcal W(\tau_s v_x,\tau_s h)=\mathcal W(v_x,h)=DH_v[h],
        \end{equation*}
        proving \eqref{eq:energy-kernel} in view of $\tau_s v_x=P_x$.
    \end{proof}

    \begin{proof}[Proof of Theorem~\ref{thm:classification}]
        We first verify that
        \begin{equation*}
        \mathcal D_{\min}:=\{\min_\R A_v:v\in\mathcal V,\ v\ne V\}=(0,A_V).
        \end{equation*}
        By Proposition~\ref{prop:global-periodicity} and Corollary~\ref{cor:reflections}, the angular mean of every nonstationary profile attains its minimum $d$ at a nondegenerate reflection section. Translating this section to $x=0$, we obtain a profile $w_d$ with data $(d,0)$. By Proposition~\ref{prop:observation}, these data determine $w_d$ uniquely. In particular, $d\ne A_V$, since $(A_V,0)$ determines $V$.

        For $b$ near $d$, the family of Proposition~\ref{prop:mean-chart} satisfies $A_{w_b}(0)=b$, $A_{w_b}'(0)=0$ and $A_{w_b}''(0)>0$. By Corollary~\ref{cor:reflections}, $x=0$ remains the unique minimum point of $A_{w_b}$ modulo its period. Hence $\mathcal D_{\min}$ is open.

        To prove relative closedness, let $d_j\in\mathcal D_{\min}$ converge to $d\in(0,\infty)\setminus\{A_V\}$. Since $A_{w_{d_j}}\ge d/2$ for all large $j$, a subsequence of $w_{d_j}$ converges by Proposition~\ref{prop:compactness} to a profile $w\in\mathcal V$ with $A_w\ge A_w(0)=d$. As $d\ne A_V$, $w$ is nonstationary and $d\in\mathcal D_{\min}$.

        Thus $\mathcal D_{\min}$ is open and closed in $(0,\infty)\setminus\{A_V\}$. The bound $A_v\le 2^{-n/2}M_n$ from \eqref{eq:envelope} excludes the component $(A_V,\infty)$, leaving only the possibilities $\mathcal D_{\min}=\varnothing$ and $\mathcal D_{\min}=(0,A_V)$.

        Along the branch of Proposition~\ref{prop:small-branch}, evenness and periodicity imply $A_{U^{(r)}}'(\pi)=0$, while \eqref{eq:small-branch} implies $A_{U^{(r)}}''(\pi)>0$ for small $r>0$. By Corollary~\ref{cor:reflections}, the mean attains its minimum at $\tau=\pi$. In particular, $\mathcal D_{\min}$ is nonempty and hence equals $(0,A_V)$. Differentiating at $r=0$, we find
        \begin{equation*}
        \left.\frac{d}{dr}A_{U^{(r)}}(\pi)\right|_{r=0}=-\int_I m\phi_c\dd\theta<0,
        \end{equation*}
        whence by the inverse function theorem, for every $d<A_V$ sufficiently close to $A_V$ there is a unique small $r>0$ with $A_{U^{(r)}}(\pi)=d$. By Proposition~\ref{prop:observation},
        \begin{equation*}
        w_d(x,\theta)=U^{(r)}(\nu(r)x+\pi,\theta)\to V(\theta)
        \quad\text{in }C^\infty_{\mathrm{loc}}(\R\times\overline I)\quad\text{as }d\uparrow A_V.
        \end{equation*}
        By Proposition~\ref{prop:mean-chart}, $E(d)=H(w_d)$ is real analytic on $(0,A_V)$. Since $A_{w_d}''(0)>0$, it follows from \eqref{eq:mean-energy-sign} that $E'(d)<0$. At the lower endpoint we have $|E(d)|\le C_n d^2$ by \eqref{eq:envelope} and \eqref{eq:section-bounds}, while at the upper endpoint $w_d\to V$ locally smoothly. Thus
        \begin{equation*}
        \lim_{d\downarrow0}E(d)=0,\quad \lim_{d\uparrow A_V}E(d)=H(V)=H_c,
        \end{equation*}
        and therefore $E:(0,A_V)\to(H_c,0)$ is a real-analytic diffeomorphism.

        For each $E\in(H_c,0)$, let $d$ be the unique value for which $H(w_d)=E$, and let $T(E)$ denote the least period of $w_d$. As the mean attains its maximum half a period after its minimum, we center the profile at that maximum by setting
        \begin{equation*}
        v_E=\tau_{T(E)/2}w_d,\quad A_{v_E}(0)=\max_\R A_{v_E},
        \end{equation*}
        so that, with $U_d$ as in Proposition~\ref{prop:mean-chart},
        \begin{equation*}
        U_E(\tau,\theta)=w_d\left(\frac{T(E)}{2\pi}(\tau+\pi),\theta\right)=U_d(\tau+\pi,\theta).
        \end{equation*}
        The real-analytic dependence in \eqref{eq:centered-analytic} follows from that of $d$ on $E$ and of $(T(w_d),U_d)$ on $d$. Conversely, translating any nonstationary profile to a minimum of its mean, we recover $w_d$ for some $d\in(0,A_V)$ by Proposition~\ref{prop:observation}. Together with $V$, these profiles exhaust the global singular solutions up to dilation. If the singularity is removable, the classification of entire solutions \cite{CLMR23,Li26,LLM26} gives \eqref{eq:jl-bubbles}, and $\mathscr H(u)=0$ by the divergence theorem.

        To verify strict monotonicity $\partial_\tau U_E<0$ on $(0,\pi)$, note that $\partial_\tau U_E$ vanishes at $\tau=0,\pi$ by reflection symmetry, permitting us to define
        \begin{equation*}
        D_E(\tau,\theta)=-\frac{\partial_\tau U_E(\tau,\theta)}{\sin\tau}\quad\text{for }0<\tau<\pi,\quad\theta\in\overline I,
        \end{equation*}
        which extends continuously to the endpoints with $D_E(0,\theta)=-\partial_{\tau\tau}U_E(0,\theta)$ and $D_E(\pi,\theta)=\partial_{\tau\tau}U_E(\pi,\theta)$. Integrating from the nearer endpoint and using $\sin\tau\ge(2/\pi)\min\{\tau,\pi-\tau\}$ shows that
        \begin{equation*}
        \|D_E-D_{E'}\|_\infty
        \le\frac{\pi}{2}\|\partial_{\tau\tau}(U_E-U_{E'})\|_\infty,
        \end{equation*}
        whence $D_E$ depends continuously on $E$ by \eqref{eq:centered-analytic}. For $U_E=U^{(r)}$ with small $r>0$, applying the same estimate to the remainder in \eqref{eq:small-branch}, we obtain
        \begin{equation*}
        \|D_E-r\phi_c\|_\infty
        \le\frac{\pi}{2}\|\partial_{\tau\tau}(U^{(r)}-V-r\phi_c\cos\tau)\|_\infty=O(r^2),
        \end{equation*}
        from which $\min_{\overline I}\phi_c>0$ guarantees $D_E>0$ on $[0,\pi]\times\overline I$ for $E$ close to $H_c$.

        Strict positivity of $D_E$ on $[0,\pi]\times\overline I$ is open in $E$; to check closedness, assume $D_E\ge0$ and pass to the Euclidean reduction \eqref{eq:hardy-sobolev} in order to treat both poles simultaneously, setting $\nu=2\pi/T(E)$, $R=e^{\pi/\nu}$ and, for $X=(y,t)\in\R^{n+2}$,
        \begin{equation*}
        G_{E,\alpha}(X)=|X|^{-n/2}U_E(\nu\log|X|+\alpha,\theta),\quad
        W_E(X)=-\left.\partial_\alpha G_{E,\alpha}(X)\right|_{\alpha=0}.
        \end{equation*}
        Each phase-shifted function satisfies $-\Delta G_{E,\alpha}=n^2|y|^{-1}G_{E,\alpha}^p$, and local integrability of $|y|^{-1}$ together with the boundedness of $G_{E,\alpha}$ and its phase derivative on the closed annulus justifies differentiating in distributions, showing for $\tau=\nu\log|X|$ that $W_E=|X|^{-n/2}\sin\tau\,D_E\ge0$ solves
        \begin{equation*}
        \begin{dcases}
            -\Delta W_E=n^2p|y|^{-1}G_{E,0}^{p-1}W_E\ge0 & 1<|X|<R,\\
            W_E=0 & |X|=1\ \text{or}\ |X|=R.
        \end{dcases}
        \end{equation*}
        Since $U_E$ is nonstationary, $W_E$ cannot vanish identically. The strong minimum principle therefore implies $W_E>0$ throughout $\{1<|X|<R\}$. Fix $r_0\in(1,R)$ and put $m_0=\min_{|X|=r_0}W_E>0$. Comparing $W_E$ with radial harmonic functions on the two subannuli, we find, for $\tilde r=|X|$,
        \begin{equation*}
        W_E(X)\ge m_0
        \begin{cases}
            (1-\tilde r^{-n})/(1-r_0^{-n}),&1\le\tilde r\le r_0,\\
            (\tilde r^{-n}-R^{-n})/(r_0^{-n}-R^{-n}),&r_0\le\tilde r\le R.
        \end{cases}
        \end{equation*}
        At the respective boundary spheres $\tilde r=1,R$, the radial barriers vanish linearly, as does $\sin(\nu\log\tilde r)$. Dividing by $\sin(\nu\log\tilde r)$ and passing to the limit at either boundary, we obtain $D_E>0$ at $\tau=0,\pi$. This proves closedness and hence $D_E>0$ for every $E\in(H_c,0)$. Thus for each $\theta\in\overline I$ the function $v_E(\cdot,\theta)$ attains its maximum precisely on $T(E)\mathbb Z$, proving the asserted normalization and uniqueness of the phase modulo $T(E)$.
    \end{proof}

    The Hamiltonian also pairs the two odd Jacobi fields of Lemma~\ref{lem:geometric-fields}.

    \begin{corollary}
        For every $v\in\mathcal V$, one has $\mathcal W(G_-,G_+)=-2H(v)>0$. In particular, if $v\in\mathcal V$ satisfies $0<\delta\le v\le M$, then $H(v)\le-b(n,\delta,M)<0$ for a constant $b(n,\delta,M)>0$.
    \end{corollary}
    \begin{proof}
        Negativity $H<0$ on $\mathcal V$ holds by Theorem~\ref{thm:classification}, and whenever $v\ge\delta$, one has $\inf_\R A_v\ge M_n\delta$, for which Proposition~\ref{prop:compactness} and the continuity of $H$ imply that
        \begin{equation*}
        H(v)\le\max\{H(w):w\in\mathcal V,\ \inf_\R A_w\ge M_n\delta\}<0.
        \end{equation*}

        Evaluating at a reflection section $x_*$ (or any section when $v=V$), where $v_x=v_{x\theta}=0$, set $c=\cos\theta$, $s=\sin\theta$, $\Psi=\frac n2 sv-cv_\theta$ and $Z=v_\theta^2+\frac{n^2}{4} v^2$; then $G_\pm=e^{\pm x_*}\Psi$ and $(G_\pm)_x=\pm e^{\pm x_*}(\Psi+sv_{xx})$ at $x_*$, and substituting \eqref{eq:cylinder} before integrating $-ms\Psi D_\theta v$ by parts shows that
        \begin{equation*}
        \frac12\mathcal W(G_-,G_+)
        =\int_I m\left(\Psi^2+(s\Psi)_\theta v_\theta+\frac{n^2}{4} s\Psi v\right)\dd\theta
        -n^2\int_I c^{n-1}s\Psi v^p\dd\theta.
        \end{equation*}
        Using $\Psi+cv_\theta=\frac n2 sv$ together with $\Psi_\theta=\frac n2 cv+\frac{n+2}{2}sv_\theta-cv_{\theta\theta}$, one expands
        \begin{align*}
            \Psi^2+(s\Psi)_\theta v_\theta+\frac{n^2}{4}s\Psi v
            &=\frac{n(n+2)}4 sv\Psi+s\Psi_\theta v_\theta\\
            &=\frac{n+2}{2}s^2 Z-sc\left(v_\theta v_{\theta\theta}+\frac{n^2}{4}vv_\theta\right)
            =\frac{n+2}{2}s^2 Z-\frac12 sc Z_\theta .
        \end{align*}
        In view of $(msc)_\theta=m(1-(n+2)s^2)$ and the vanishing of $mc$ at both poles, integration by parts implies that
        \begin{equation*}
        \frac12\int_I m\left((n+2)s^2Z-scZ_\theta\right)\dd\theta
        =\frac12\int_I\left(mZ-(mscZ)_\theta\right)\dd\theta
        =\frac12\int_I mZ\dd\theta,
        \end{equation*}
        and similarly $(ms)_\theta=c^{n-1}\left(1-(n+1)s^2\right)$ together with $n(p+1)=2(n+1)$ and \eqref{eq:hamiltonian} at $x_*$ shows that
        \begin{gather*}
        \int_I c^{n-1}s\Psi v^p\dd\theta
        =\int_I\left(\frac n2 c^{n-1}s^2+\frac{(ms)_\theta}{p+1}\right)v^{p+1}\dd\theta
        =\frac1{p+1}\int_I c^{n-1}v^{p+1}\dd\theta,\\
        \frac12\mathcal W(G_-,G_+)
        =\frac12\int_I mZ\dd\theta-\frac{n^2}{p+1}\int_I c^{n-1}v^{p+1}\dd\theta
        =-H(v).
        \end{gather*}
    \end{proof}

    \subsection{Endpoint limits and the least period}

    As $E\uparrow0$, the profiles centered at a maximum converge locally to the standard bubble $v_0$ in \eqref{eq:endpoint-zero}, and relating the Hamiltonian energy at the minimum to the half-period decay of the angular mean $A_E=A_{v_E}$ determines the asymptotic behavior of $T(E)$.

    \begin{proposition}\label{prop:extremal-means}
        The extremal means are real-analytic diffeomorphisms
        \begin{equation}\label{eq:mean-extrema}
            \begin{aligned}
                A_{\max}(E)&=A_E(0)       &&\text{from }(H_c,0)\text{ onto }(A_V,A_{v_0}(0)),\\
                A_{\min}(E)&=A_E(T(E)/2)  &&\text{from }(H_c,0)\text{ onto }(0,A_V),
            \end{aligned}
        \end{equation}
        with $A_{\max}'>0$ and $A_{\min}'<0$. At the two endpoints,
        \begin{align}
            U_E&\to V\quad\text{in every } C^k,\quad
            T(E)\to 2\pi/\nu_c &&\text{as }E\downarrow H_c,\notag\\
            v_E&\to v_0\quad\text{in } C^\infty_{\mathrm{loc}}(\R\times\overline I),\quad
            T(E)\to\infty &&\text{as }E\uparrow0.\label{eq:zero-profile-limit}
        \end{align}
    \end{proposition}
    \begin{proof}
        As the inverse of $d\mapsto E(d)$, the minimal mean satisfies $A_{\min}'<0$, whereas at the maximum $A_E''(0)<0$ combines with \eqref{eq:mean-energy-sign} to imply $A_{\max}'>0$; moreover, Proposition~\ref{prop:small-branch} verifies the limits as $E\downarrow H_c$, showing in particular that $A_{\max}$ increases from $A_V$.

        For any sequence $E_j\uparrow0$, set $u_j=\rho^{-n}v_{E_j}$; on each fixed annulus $\mathcal A_R=\{e^{-R}<\rho<e^R\}$ with $R>0$, the upper envelope \eqref{eq:envelope} bounds $u_j$ uniformly from above, and applying \eqref{eq:annular-estimates} on $\mathcal A_R\Subset\mathcal A_{2R}$ shows that
        \begin{equation*}
        0<\frac{A_V}{M_n}\le\frac{A_{E_j}(0)}{M_n}
        \le\sup_\Sigma u_j\le C_R\inf_{\mathcal A_R}u_j,\quad
        \|u_j\|_{C^k(\mathcal A_R)}\le C_k\quad\text{uniformly in }j.
        \end{equation*}
        Passing to a subsequence therefore produces smooth convergence on compact annuli to a positive global solution of energy zero whose cylindrical profile is even in both variables, which Theorem~\ref{thm:classification}, unitary invariance and evenness in $t$ identify as a Jerison--Lee bubble centered at the origin, with profile represented via \eqref{eq:jl-bubbles} and $x=2\log\rho$ as
        \begin{equation*}
        \rho^n u_{\lambda,0}
        =v_0(x-2\log\lambda,\theta)
        =\left[2\left(\cosh(x-2\log\lambda)+\cos\theta\right)\right]^{-n/2}.
        \end{equation*}
        For each $\theta$ the unique maximum in $x$ occurs at $2\log\lambda$. By evenness, $\lambda=1$, and the limit is $v_0$. Since every subsequence has a further subsequence with this limit, $v_{E_j}\to v_0$ locally smoothly and $A_{\max}(E_j)\to A_{v_0}(0)$. If the periods did not tend to infinity, we could pass to a subsequence with $T(E_j)\to T_*<\infty$. Then $A_{\min}(E_j)=A_{E_j}(T(E_j)/2)\to A_{v_0}(T_*/2)>0$, contradicting $A_{\min}(E_j)\to0$.
    \end{proof}

    \begin{proposition}\label{prop:period-law}
        As $E\uparrow0$, the second limit in \eqref{eq:endpoint-zero} holds and $A_{\min}(E)^2\sim 8M_n(-E)/n^2$.
    \end{proposition}
    \begin{proof}
        Setting $L_E=T(E)/2$, one has $A_E(L_E)=A_{\min}(E)\to0$ and $A_E'(L_E)=0$ by \eqref{eq:mean-extrema}, and applying Lemma~\ref{lem:sections} to $\rho^{-n}\tau_{L_E}v_E$ shows that
        \begin{equation}\label{eq:trough-energy}
            \frac{E}{A_{\min}(E)^2}\to-\frac{n^2}{8M_n}
            \quad\text{as }E\uparrow 0.
        \end{equation}

        Defining $Y_E(x)=e^{nx/2}\left(\frac n2 A_E(x)-A_E'(x)\right)$ on $[0,L_E]$, where $A_E'\le0$ ensures $Y_E\ge\frac n2 e^{nx/2}A_E>0$, we deduce from \eqref{eq:mean-equation}, \eqref{eq:section-bounds} and $n(p-1)=2$ that
        \begin{equation*}
        0\le Y_E'(x)=n^2e^{nx/2}\int_I (\cos\theta)^{n-1}v_E(x,\theta)^p\dd\theta
        \le Ce^{nx/2}A_E(x)^p\le Ce^{-x}Y_E(x)^p.
        \end{equation*}
        Integrating $-(Y_E^{1-p})'=(p-1)Y_E^{-p}Y_E'\le Ce^{-x}$ across $[X,L_E]$ with $Y_E(L_E)=\frac n2 A_{\min}(E)e^{nL_E/2}$ implies that
        \begin{equation}\label{eq:period-tail}
            0\le Y_E(X)^{1-p}-\left(\frac n2 A_{\min}(E)e^{nL_E/2}\right)^{1-p}\le Ce^{-X}.
        \end{equation}
        From \eqref{eq:endpoint-zero} one has
        \begin{equation*}
        e^{nx/2}v_0=(1+2e^{-x}\cos\theta+e^{-2x})^{-n/2}\to1,
        \quad e^{nx/2}\partial_xv_0\to-\frac n2
        \end{equation*}
        uniformly in $\theta$ as $x\to+\infty$, which combined with \eqref{eq:zero-profile-limit} implies that
        \begin{equation*}
        \lim_{E\uparrow0}Y_E(X)=e^{nX/2}\left(\frac n2 A_{v_0}(X)-A_{v_0}'(X)\right)
        \to nM_n\quad\text{as }X\to+\infty.
        \end{equation*}
        Letting first $E\uparrow0$ and then $X\to+\infty$ in \eqref{eq:period-tail} shows that $A_{\min}(E)e^{nL_E/2}\to 2M_n$, which combines with \eqref{eq:trough-energy} to imply that
        \begin{equation*}
        (-E)e^{nT(E)/2}=\frac{-E}{A_{\min}(E)^2}\left(A_{\min}(E)e^{nL_E/2}\right)^2
        \to \frac{n^2}2 M_n.
        \end{equation*}
    \end{proof}

    \section{Jacobi fields and local asymptotics}\label{sec:local}

    Although the global classification identifies the translation orbit of all rescaling limits, fixing a unique limiting phase requires analyzing the Jacobi fields obtained from normalized errors as in Korevaar, Mazzeo, Pacard and Schoen \cite[Section~4]{KMPS99} and Jin, Liao and Xiong \cite[Proposition~4.1]{JLX26a}, with the quadratic identity on the ball ruling out noninvariant fields of slow growth.

    \subsection{Coercivity on functions of zero unitary average}

    From the quadratic identity on the ball we derive a Hardy inequality for functions of zero unitary average, first with a weight vanishing along the vertical axis and then without it, by removing the axis degeneracy through a horizontal vector-field integration.

    For a global singular solution $u=\rho^{-n}P$ of \eqref{eq:cr-yamabe}, set $\delta=\inf P>0$ and $M=\sup P<\infty$ as allowed by \eqref{eq:controlled}, take $\kappa=4n^2$ in Section~\ref{sec:extension}, and denote the $U(n)$-averaging projection on $\HH^n\setminus\{0\}$ by
    \begin{equation*}
    \Pi_U h(z,t)=\int_{U(n)}h(Az,t)\dd A,
    \end{equation*}
    where $\ud A$ is normalized Haar measure on $U(n)$, using the same symbol $\Pi_U$ for $U(n)$-averaging in the first $n$ complex coordinates $Z'\in\C^n$ on $\sph\subset\C^{n+1}$. Unitary invariance of $u$ from Proposition~\ref{prop:symmetry} ensures that $\Pi_U$ commutes with $-\Delta_{\HH}-4n^2pu^{p-1}$, and \eqref{eq:disk-reduction} represents $u$ through
    \begin{equation*}
    F(Z)=f(Z_{n+1}),\quad v_S=F|_{\sph\setminus\{P_\pm\}},\quad
    u=\Lambda^n(v_S\circ\mathscr C).
    \end{equation*}

    \begin{lemma}
        For every $g\in C^\infty(\sph)$ vanishing near $P_\pm$ and satisfying $\Pi_Ug=0$, one has
        \begin{equation}\label{sphericalgap}
            \int_{\sph}\bar g\left(\cA-pn^2v_S^{p-1}\right)g\dd\sigma_S
            \ge\frac{p}{n+1}\int_{\sph}(1-|Z_{n+1}|^2)(\log f)_{\zeta\bar\zeta}(Z_{n+1})|g|^2\dd\sigma_S.
        \end{equation}
    \end{lemma}
    \begin{proof}
        Writing $\zeta=Z_{n+1}$, for $G,H\in C^\infty(\overline\B)$ with $H$ harmonic in $Z'$ and $\sum_{i=1}^n Z_i\partial_i H=jH$, integration by parts shows that
        \begin{equation}\label{eq:mode-green}
        \sum_{i=1}^n\int_\B\overline{\partial_iG}\,\partial_iH\dd V
        =\int_\B\sum_{i=1}^n\partial_{\bar i}(\bar G\,\partial_iH)\dd V=\frac12\int_\sph\bar G\sum_{i=1}^n Z_i\partial_iH\dd V_S
        =\frac j2\int_\sph\bar G H\dd V_S.
        \end{equation}

        Considering first a single spherical harmonic mode, let $P_{j,k}$ be a nonzero complex harmonic polynomial on $\C^n$ of bidegree $(j,k)$ with $j+k\ge1$, and for $b\in C^\infty(\overline{\mathbb D})$ vanishing near $\pm1$ set
        \begin{equation*}
        G(Z)=P_{j,k}(Z')b(\zeta),\quad g=G|_{\sph}.
        \end{equation*}
        As the Euler operators in $Z'$ act on $P_{j,k}$ by $j$ and $k$ and $\sum_{i=1}^n\partial_i\partial_{\bar i}P_{j,k}=0$, both the ball operator and its boundary restriction reduce to the same disk operator,
        \begin{equation*}
        \begin{aligned}
            (\cL_{n/2}-pn^2F^{p-1})G(Z)&=P_{j,k}(Z')D_{j,k}b(\zeta)
            &&\text{for }Z\in\B,\\
            (\cA-pn^2v_S^{p-1})g(Z)&=P_{j,k}(Z')D_{j,k}b(\zeta)
            &&\text{for }Z\in\sph\setminus\{P_\pm\},
        \end{aligned}
        \end{equation*}
        where
        \begin{equation*}
        D_{j,k}=(\zeta\partial_\zeta+\frac n2+j)(\bar\zeta\partial_{\bar\zeta}+\frac n2+k)
        -\partial_\zeta\partial_{\bar\zeta}-pn^2 f(\zeta)^{p-1}.
        \end{equation*}

        When $j\ge1$, the relation $F=f(\zeta)$ and the commutator identities \eqref{eq:ball-commutators} with $b=n/2$ imply for $1\le i\le n$ that
        \begin{equation*}
        \mathcal J(\partial_iG)=\partial_i\left((\cL_{n/2}-pn^2F^{p-1})G\right),\quad
        \cD\log F=(1-|\zeta|^2)(\log f)_{\zeta\bar\zeta}.
        \end{equation*}
        Both $(\cL_{n/2}-pn^2F^{p-1})G$ and $(\cD\log F)G$ factor as $P_{j,k}(Z')$ times a smooth function of $\zeta$ vanishing near $\pm1$; applying Proposition~\ref{prop:square} to $\partial_iG$ with a cutoff equal to $1$ near $\operatorname{supp}G$ and vanishing near $P_\pm$, and using $\partial_i(\cD\log F)=0$ for $1\le i\le n$ together with \eqref{eq:mode-green} on both products, shows that
        \begin{equation*}
        \begin{aligned}
        \frac j2\int_\sph\bar g(\cA-pn^2v_S^{p-1})g\dd V_S
        &=\sum_{i=1}^n\int_\B\overline{\partial_iG}\,\mathcal J(\partial_iG)\dd V\\
        &\ge\frac p{n+1}\sum_{i=1}^n\int_\B\overline{\partial_iG}\,\partial_i\left((\cD\log F)G\right)\dd V=\frac{jp}{2(n+1)}\int_\sph(\cD\log F)|g|^2\dd V_S.
        \end{aligned}
        \end{equation*}
        Dividing by $j|\sph|/2$ proves \eqref{sphericalgap} for $j\ge1$, and the case $j=0$, $k\ge1$ follows by applying the same estimate to $\bar g$, under which both quadratic forms are invariant.

        For a general $g$ as in the lemma, the projection of $\operatorname{supp}g$ onto the last coordinate $\zeta=Z_{n+1}$ is a compact subset of $\overline{\mathbb D}\setminus\{\pm1\}$; choosing $\chi\in C_c^\infty(\C\setminus\{\pm1\})$ equal to $1$ near this projection and approximating a smooth extension of $g$ in $C^2(\overline\B)$ by polynomials $P_m$ in $(Z,\bar Z)$, we deduce from $\Pi_Ug=0$ and $\chi(Z_{n+1})g=g$ that
        \begin{equation*}
        g_m(Z)=\chi(Z_{n+1})(P_m-\Pi_U P_m)(Z)\to g(Z)
        \quad\text{in } C^2(\sph).
        \end{equation*}
        All $g_m$ vanish on a common neighborhood of $P_\pm$. In the harmonic decomposition of $P_m$ in $Z'$, subtracting $\Pi_U P_m$ removes the degree-zero component. Replacing $|Z'|^2$ by $1-|\zeta|^2$ on $\sph$, we can therefore write $g_m$ as a finite sum of modes $P_{j,k}^{(\alpha)}(Z')b_{j,k}^{(\alpha)}(Z_{n+1})$ with $j+k\ge1$, orthogonal in $L^2(S^{2n-1})$. Since $D_{j,k}$ acts only on the last variable, the cross terms vanish on both sides of \eqref{sphericalgap}. Summing over the modes and letting $m\to\infty$ completes the proof.
    \end{proof}

    \begin{proposition}\label{gap}
        There exists $\delta_*=\delta_*(n,\delta,M)>0$ such that for all $\psi\in C_c^\infty(\HH^n\setminus\{0\})$ satisfying $\Pi_U\psi=0$,
        \begin{equation*}
            Q_u[\psi]:=\int_{\HH^n}\left(|\nabla_H\psi|^2-4n^2pu^{p-1}|\psi|^2\right)\dd\xi
            \ge\delta_*\left(\|\nabla_H\psi\|_2^2+\|\rho^{-1}\psi\|_2^2\right),
        \end{equation*}
        where $\|\cdot\|_2$ denotes the norm in $L^2(\HH^n)$. In particular, with $b_*=b_*(n,\delta,M)>0$ as in \eqref{stricttrace}, every Jacobi field $h$ at $u$ satisfying
        \begin{equation}\label{eq:transverse-bound}
            \rho^n|h(\xi)|\le C e^{\sigma|x|},\quad
            0<\sigma<\sqrt{\frac{p b_*}{n+1}},\quad x=2\log\rho(\xi),
        \end{equation}
        is $U(n)$-invariant.
    \end{proposition}
    \begin{proof}
        \noindent\emph{Coercivity.}\enspace Representing $\psi=\Lambda^n(g\circ\mathscr C)$ with $g\in C^\infty(\sph)$ vanishing near $P_\pm$, unitary invariance of $\Lambda$ and $U(n)$-equivariance of $\mathscr C$ ensure $\Pi_Ug=0$, and \eqref{eq:cayley-intertwining} with $n(p-1)=2$ implies that
        \begin{equation*}
        (-\Delta_{\HH}-4n^2pu^{p-1})\psi
        =4\Lambda^{n+2}\left[(\cA-pn^2v_S^{p-1})g\right]\circ\mathscr C.
        \end{equation*}
        Integrating by parts and using $\mathscr C^*\dd V_S=\frac12\Lambda^Q\dd\xi$ shows that
        \begin{equation*}
        \begin{aligned}
        Q_u[\psi]
        &=\int_{\HH^n}\bar\psi(-\Delta_{\HH}-4n^2pu^{p-1})\psi\dd\xi\\
        &=4\int_{\HH^n}\Lambda^{2n+2}\left[\bar g(\cA-pn^2v_S^{p-1})g\right]\circ\mathscr C\dd\xi=8|\sph|\int_\sph\bar g(\cA-pn^2v_S^{p-1})g\dd\sigma_S.
        \end{aligned}
        \end{equation*}
        Setting $\zeta=\mathscr C_{n+1}(\xi)=(1-w)/(1+w)$ with $w=|z|^2-it$ on the right-hand side of \eqref{sphericalgap}, the relations $1-|\zeta|^2=\Lambda^2|z|^2$ and $|1-\zeta^2|=\Lambda^2\rho^2$ combine with \eqref{stricttrace} and the volume identity to imply that
        \begin{equation*}
        \begin{gathered}
            (1-|\zeta|^2)(\log f)_{\zeta\bar\zeta}(\zeta)
            \ge b_*\frac{1-|\zeta|^2}{|1-\zeta^2|^2}
            =b_*\Lambda^{-2}|z|^2\rho^{-4},\\
            |g\circ\mathscr C|^2\mathscr C^*\dd V_S
            =\frac12\Lambda^{Q-2n}|\psi|^2\dd\xi
            =\frac12\Lambda^2|\psi|^2\dd\xi,
        \end{gathered}
        \end{equation*}
        from which \eqref{sphericalgap} implies, with $\omega_\rho=|\nabla_H\log\rho|=|z|\rho^{-2}$, that
        \begin{equation}\label{radialgap}
            Q_u[\psi]\ge\frac{8pb_*}{n+1}\int_{\HH^n}\Lambda^{-2}|z|^2\rho^{-4}
            \frac{\Lambda^2}{2}|\psi|^2\dd\xi
            =\frac{4pb_*}{n+1}\|\omega_\rho\psi\|_2^2.
        \end{equation}

        To control $\rho^{-1}\psi$ near $\{z=0\}$ where $\omega_\rho$ vanishes, introduce the horizontal vector field
        \begin{equation*}
        X_0=\rho^{-2}\sum_{j=1}^n(x_jX_j+y_jY_j),\quad
        \operatorname{div}X_0=2n\rho^{-2}-2|z|^4\rho^{-6}\ge 2n\rho^{-2}-2\omega_\rho^2.
        \end{equation*}
        Integrating $\operatorname{div}(|\psi|^2X_0)$ by parts and applying $|X_0\psi|\le \omega_\rho|\nabla_H\psi|$ shows that
        \begin{equation*}
        n\|\rho^{-1}\psi\|_2^2
        \le\|\omega_\rho\psi\|_2^2-\operatorname{Re}\int_{\HH^n}\bar\psi\,X_0\psi\dd\xi
        \le\|\omega_\rho\psi\|_2^2+\|\omega_\rho\psi\|_2\|\nabla_H\psi\|_2,
        \end{equation*}
        which by Young's inequality and \eqref{radialgap} implies, for every $\varepsilon>0$, that
        \begin{equation*}
        n\|\rho^{-1}\psi\|_2^2
        \le C_\varepsilon Q_u[\psi]+\varepsilon\|\nabla_H\psi\|_2^2.
        \end{equation*}
        Combining the definition of $Q_u$ with the upper bound $u^{p-1}\le M^{p-1}\rho^{-2}$ shows that
        \begin{equation*}
        \|\nabla_H\psi\|_2^2
        =Q_u[\psi]+4n^2p\int_{\HH^n}u^{p-1}|\psi|^2\dd\xi
        \le Q_u[\psi]+4n^2pM^{p-1}\|\rho^{-1}\psi\|_2^2,
        \end{equation*}
        and substituting this estimate into the preceding inequality implies that
        \begin{equation*}
        \left(n-4n^2pM^{p-1}\varepsilon\right)\|\rho^{-1}\psi\|_2^2
        \le (C_\varepsilon+\varepsilon)Q_u[\psi].
        \end{equation*}
        Choosing $4n^2pM^{p-1}\varepsilon=n/2$ bounds $\|\rho^{-1}\psi\|_2^2$, and consequently $\|\nabla_H\psi\|_2^2$, by a constant multiple of $Q_u[\psi]$.

        \medskip\noindent\emph{Unitary invariance.}\enspace Let $h$ be a Jacobi field at $u$ satisfying \eqref{eq:transverse-bound} and put $h^\perp=h-\Pi_Uh$. The identity $|\nabla_H x|^2=4\omega_\rho^2$ accounts for the same weight in the cutoff error as in \eqref{radialgap}. For real $\chi\in C_c^\infty(\R)$, testing the Jacobi equation for $h^\perp$ against $\chi(x)^2\overline{h^\perp}$ and taking real parts, we obtain
        \begin{equation*}
        \begin{aligned}
            0&=\operatorname{Re}\int_{\HH^n}\chi^2\overline{h^\perp}\left(-\Delta_{\HH}h^\perp-4n^2pu^{p-1}h^\perp\right)\dd\xi\\
            &=\int_{\HH^n}\left[\chi^2\big(|\nabla_H h^\perp|^2
            -4n^2pu^{p-1}|h^\perp|^2\big)
            +\chi\,\nabla_H\chi\cdot\nabla_H|h^\perp|^2\right]\dd\xi\\
            &=Q_u[\chi h^\perp]-\int_{\HH^n}|\nabla_H\chi(x)|^2|h^\perp|^2\dd\xi.
        \end{aligned}
        \end{equation*}
        In view of $\Pi_U(\chi h^\perp)=0$, applying \eqref{radialgap} with $\dd\mu_h=\omega_\rho^2|h^\perp|^2\dd\xi$ shows that
        \begin{equation*}
        \frac{pb_*}{n+1}\int_{\HH^n}\chi(x)^2\dd\mu_h
        \le\frac14 Q_u[\chi h^\perp]
        =\int_{\HH^n}|\chi'(x)|^2\dd\mu_h.
        \end{equation*}
        Fixing $\sigma<\epsilon<\sqrt{pb_*/(n+1)}$ and substituting $\chi_L(x)=\eta(x/L)e^{-\epsilon\sqrt{1+x^2}}$ with $\eta\in C_c^\infty(\R)$ equal to $1$ on $[-1,1]$, the growth condition \eqref{eq:transverse-bound} bounds both $\chi_L^2\dd\mu_h$ and $|\chi_L'|^2\dd\mu_h$ uniformly for $L\ge1$ by $Ce^{-2(\epsilon-\sigma)|x|}\rho^{-Q}\dd\xi$, which is integrable over $\HH^n$ by the coarea formula as in \eqref{eq:lift-norm}; dominated convergence as $L\to\infty$ therefore implies that
        \begin{equation*}
        \left(\frac{pb_*}{n+1}-\epsilon^2\right)
        \int_{\HH^n}e^{-2\epsilon\sqrt{1+x^2}}\dd\mu_h\le 0.
        \end{equation*}
        Positivity of $pb_*/(n+1)-\epsilon^2$ requires $\mu_h=0$, implying $h^\perp=0$ throughout $\HH^n\setminus\{0\}$ by continuity.
    \end{proof}

    \subsection{Slowly growing Jacobi fields}\label{sec:jacobi}

    For a $U(n)$-invariant Jacobi field, comparison with $G_++G_-$ rules out the component odd in $\theta$, leaving an even field in the weighted Jacobi space of Section~\ref{sec:sections}.

    \begin{lemma}\label{lem:slow-invariant}
        Let $P\in\mathcal V$ be a Fowler profile and let $Y\in C^\infty(\R\times\overline I)$ solve $\mathscr L_P Y=-Y_{xx}+\mathscr A_PY=0$ with
        \begin{equation*}
        \sup_{\theta\in\overline I}|Y(x,\theta)|\le C e^{\sigma|x|},
        \quad 0\le\sigma<1.
        \end{equation*}
        Then $Y$ is even in $\theta$ and belongs to $\mathscr J_P$.
    \end{lemma}
    \begin{proof}
        By \eqref{eq:jacobi-transform}, $\rho^{-n}Y$ is a Jacobi field at $\rho^{-n}P$, and applying \eqref{eq:section-stability} on intervals of length two followed by \eqref{eq:whitney} implies that
        \begin{equation*}
        \|Y(x,\cdot)\|_{C^1(\overline I)}+\|Y_x(x,\cdot)\|_{C^0(\overline I)}
        \le C_P\sup_{|y-x|\le1}\|Y(y,\cdot)\|_{C^0(\overline I)}\le C e^{\sigma|x|}.
        \end{equation*}
        Its odd part $h(x,\theta)=\frac12\left(Y(x,\theta)-Y(x,-\theta)\right)$ likewise solves $\mathscr L_P h=0$ and vanishes at $\theta=0$, from which the $C^1$ bound implies $|h(x,\theta)|\le C e^{\sigma|x|}\sin\theta$ on $\R\times[0,\pi/2]$; comparing with the odd Jacobi field $G=G_++G_-$ of Lemma~\ref{lem:geometric-fields}, which satisfies
        \begin{equation*}
        G(x,\theta)\ge b_0e^{|x|}\sin\theta>0\quad\text{for }x\in\R,\quad 0<\theta\le\pi/2,
        \end{equation*}
        shows that the quotient $f=h/G$ extends smoothly across $\theta=0$ as an even function of $\theta$ with uniform endpoint decay
        \begin{equation*}
        \sup_{\theta\in[0,\pi/2]}|f(\pm R,\theta)|
        \le b_R:=C e^{-(1-\sigma)R}\quad\text{for }R>0.
        \end{equation*}
        Using $G^2\nabla f=G\nabla h-h\nabla G$ in $(x,\theta)$ shows that
        \begin{equation*}
        \partial_x(mG^2f_x)+\partial_\theta(mG^2f_\theta)
        =m(h\mathscr L_P G-G\mathscr L_P h)=0
        \quad\text{for }0<\theta<\pi/2,
        \end{equation*}
        with vanishing angular flux at $\theta=0$ by $G=0$ and at $\theta=\pi/2$ by $m=0$; testing the equation for $\pm f$ against $(\pm f-b_R)_+$, which vanishes at $x=\pm R$, implies that
        \begin{equation*}
        0=\int_{-R}^R\int_0^{\pi/2}mG^2\nabla(\pm f)\cdot\nabla(\pm f-b_R)_+\dd\theta\dd x=\int_{-R}^R\int_0^{\pi/2}mG^2|\nabla(\pm f-b_R)_+|^2\dd\theta\dd x,
        \end{equation*}
        from which $|f|\le b_R$ on $[-R,R]\times[0,\pi/2]$, and letting $R\to\infty$ shows that $h=0$ and that $Y$ is even in $\theta$. Finally, the pointwise bounds on $Y$, $Y_\theta$ and $Y_x$ imply $\mathcal E_Y(x)\le C e^{2\sigma|x|}$, which combined with \eqref{eq:weight-gap} bounds
        \begin{equation*}
        \Omega_0(x)\mathcal E_Y(x)\le C e^{-2(\sqrt K-\sigma)|x|}
        \end{equation*}
        and places $Y$ in $\mathscr J_P$ in view of $\sigma<1<\sqrt K$.
    \end{proof}

    With $b_*=b_*(n,\delta,M)$ from Lemma~\ref{lem:strict-disk}, set
    \begin{equation}\label{eq:sigma-P}
        \sigma_P=\min\left\{1,\,\sqrt{\frac{p b_*}{n+1}}\right\}>0,
    \end{equation}
    noting that translation invariance of the bounds $\delta$ and $M$ ensures $\sigma_{\tau_\alpha P}=\sigma_P$.

    \begin{proof}[Proof of Theorem~\ref{thm:linearized}]
        Whenever $0<\sigma<\sigma_P$, Proposition~\ref{gap} ensures unitary invariance of $h$, after which \eqref{eq:whitney} and \eqref{eq:jacobi-transform} show that $Y=\rho^n h$ is smooth up to the poles and solves $\mathscr L_P Y=0$, belonging to $\mathscr J_P$ by Lemma~\ref{lem:slow-invariant} in view of $\sigma<1$; at $P=V$ a basis of $\mathscr J_V$ is given by \eqref{eq:stationary-jacobi}, whereas for $P=\tau_\alpha v_E$ it follows from \eqref{eq:jacobi-translation} and \eqref{eq:energy-tangent} that
        \begin{equation*}
        \mathscr J_P=\operatorname{span}\{\tau_\alpha\partial_x v_E,\tau_\alpha\partial_E v_E\}.
        \end{equation*}

        Conversely, \eqref{eq:jacobi-transform} associates to each basis element $Y$ a Jacobi field $h=\rho^{-n}Y$ at $u$, with the two oscillatory fields in \eqref{eq:stationary-jacobi} and the translation mode $\partial_x v_E$ uniformly bounded, whereas for $\partial_E v_E$ differentiating at fixed $x$ as in \eqref{eq:profile-variation} produces
        \begin{equation*}
        \partial_Ev_E(x,\theta)
        =(\partial_E U_E)\left(\frac{2\pi x}{T(E)},\theta\right)
        -\frac{T'(E)}{T(E)}\,x\,\partial_xv_E(x,\theta).
        \end{equation*}
        Periodicity of $\partial_E U_E$ and $\partial_x v_E$ restricts $\partial_E v_E$ to at most linear growth in $x$, ensuring polynomial growth of every field in the stated span and therefore the exponential bound for every $\sigma>0$.
    \end{proof}

    Note that the two odd $U(n)$-invariant fields $\rho^{-n}G_\pm$ from Lemma~\ref{lem:geometric-fields} satisfy $|G_\pm|\le C e^{|x|}$, showing that the threshold $\sigma<1$ in Lemma~\ref{lem:slow-invariant} is sharp.

    \subsection{Convergence to a single translate}

    On each of a sequence of overlapping intervals we choose a best $L^2$ approximation by translates of a single Fowler profile; as each overlap covers a full period, the approximation errors on adjacent intervals control the distance between successive translates.

    For the local solution $u$ in Theorem~\ref{thm:local}, set $W=\rho^n u$ and $E=\mathscr H(u)$; along any sequence $s_j\to-\infty$, Theorem~\ref{thm:growth} and \eqref{eq:section-bounds} select a subsequence satisfying
    \begin{equation*}
    \tau_{s_j}W\to W_{\rm lim}\quad\text{in }C^\infty_{\mathrm{loc}}(\R\times\Sigma)
    \end{equation*}
    and therefore, via \eqref{eq:dilation-translation},
    \begin{equation*}
    u_{e^{s_j/2}}=\rho^{-n}\tau_{s_j}W\to u_{\rm lim}:=\rho^{-n}W_{\rm lim}
    \quad\text{in }C^\infty_{\mathrm{loc}}(\HH^n\setminus\{0\}).
    \end{equation*}
    Passing to the limit in \eqref{eq:cr-yamabe}, \eqref{eq:two-sided} and \eqref{eq:pohozaev-flux} confirms that
    \begin{equation*}
    -\Delta_{\HH}u_{\rm lim}=4n^2u_{\rm lim}^p,\quad
    0<\delta\le\rho^n u_{\rm lim}\le M,\quad \mathscr H(u_{\rm lim})=E,
    \end{equation*}
    so that $E\in[H_c,0)$ by Theorem~\ref{thm:classification}. In particular, the cylindrical profiles of all rescaling limits are translates of a single profile. We set
    \begin{equation*}
    (P,T):=
    \begin{cases}
        \left(v_E,T(E)\right),& H_c<E<0,\\
        (V,1),& E=H_c,
    \end{cases}
    \quad
    \mathcal O(P)=\left\{\tau_\alpha P:\alpha\in\R/T\mathbb Z\right\}.
    \end{equation*}
    When $P=V$ the orbit $\mathcal O(P)$ reduces to a singleton, with $T=1$ fixing the interval length below.

    Covering a half-line $(-\infty,-j_0T+T]\subset(-\infty,2\log R)$ by overlapping intervals of length $2T$,
    \begin{equation*}
    J=[-T,T],\quad x_j=-jT,\quad J_j=x_j+J\quad\text{for }j\ge j_0,
    \end{equation*}
    and writing $\|Y\|_\mathrm{per}=\|Y\|_{[0,T]}$ for $T$-periodic functions, compactness of $\mathcal O(P)$ guarantees for each $j\ge j_0$ an element $P_j\in\mathcal O(P)$ attaining
    \begin{equation*}
    d_j:=\|W-P_j\|_{J_j}=\min_{\widetilde P\in\mathcal O(P)}\|W-\widetilde P\|_{J_j}.
    \end{equation*}
    As every subsequence of $\tau_{x_j}W$ admits a further subsequence converging on $J\times\Sigma$ to an element of $\mathcal O(P)$ and $\tau_{x_j}\widetilde P=\widetilde P$ for all $\widetilde P\in\mathcal O(P)$, it follows that
    \begin{equation*}
    d_j=\min_{\widetilde P\in\mathcal O(P)}\|\tau_{x_j}W-\widetilde P\|_J\to0.
    \end{equation*}
    Applying the triangle inequality on the length-$T$ overlap $J_j\cap J_{j+1}$ bounds the distance between adjacent translates, whereas differentiating the squared distance at its minimum $\alpha=0$ produces the orthogonality condition:
    \begin{gather}\label{eq:phaseoverlap}
        \|P_j-P_{j+1}\|_\mathrm{per}
        =\|P_j-P_{j+1}\|_{J_j\cap J_{j+1}}\le d_j+d_{j+1},\\
    \label{eq:phase-orthogonality}
        0=-\frac12\left.\frac{d}{d\alpha}\right|_{\alpha=0}
        \|W-\tau_\alpha P_j\|_{J_j}^2
        =\int_{J_j\times\Sigma}(W-P_j)\partial_x P_j\dd x\dd S .
    \end{gather}

    \begin{lemma}\label{lem:phase}
        For every $0<\gamma<\sigma_P$, with $\sigma_P$ defined in \eqref{eq:sigma-P}, there exists a constant $C>0$ depending only on $u$ and $\gamma$ such that
        \begin{equation*}
            d_j\le Ce^{-\gamma jT}\quad\text{for all }j\ge j_0.
        \end{equation*}
    \end{lemma}
    \begin{proof}
        \noindent\emph{Normalization and growth estimates.}\enspace Suppose toward a contradiction that $e^{\gamma j_mT}d_{j_m}\to\infty$ along some sequence $j_m\to\infty$ for $0<\gamma<\sigma_P$; decay $d_i\to0$ ensures that the weighted quantity $e^{-\gamma T|i-j_m|}d_i$ attains its maximum over $i\ge j_0$ at some index $k_m$, with
        \begin{equation*}
        e^{-\gamma T|k_m-j_m|}d_{k_m}=\max_{i\ge j_0}e^{-\gamma T|i-j_m|}d_i,
        \quad \varepsilon_m=d_{k_m}.
        \end{equation*}
        Maximality combined with the triangle inequality implies for every $i\ge j_0$ that
        \begin{equation*}
        d_i\le\varepsilon_m e^{\gamma T(|i-j_m|-|k_m-j_m|)}
        \le\varepsilon_m e^{\gamma T|i-k_m|}.
        \end{equation*}
        Taking $i=j_m$ in the first inequality and using
        $j_m-|k_m-j_m|\le k_m$, we obtain
        \begin{equation*}
          e^{\gamma j_mT}d_{j_m}
          \le e^{\gamma T(j_m-|k_m-j_m|)}\varepsilon_m
          \le e^{\gamma k_mT}\varepsilon_m .
        \end{equation*}
        The left-hand side tends to infinity. Since $(d_i)$ is bounded
        and tends to zero, $k_m\to\infty$ and
        $0<\varepsilon_m\to0$ after discarding finitely many terms. Passing to a subsequence along which $P_{k_m}\to P_*\in\mathcal O(P)$ smoothly and normalizing the error at $x_{k_m}$ via
        \begin{equation*}
        h_m=\frac{\tau_{x_{k_m}}W-P_{k_m}}{\varepsilon_m},
        \end{equation*}
        we deduce from $\tau_{x_{k_m}}P_{k_m}=P_{k_m}$ and \eqref{eq:phase-orthogonality} at $j=k_m$ that
        \begin{equation}\label{eq:normalized-phase}
            \|h_m\|_J=1,\quad
            \int_{J\times\Sigma}h_m\partial_x P_{k_m}\dd x\dd S=0.
        \end{equation}

        For $l\in\mathbb Z$ with $i=k_m-l\ge j_0$, one has $x_{k_m}+lT+J=J_i$ and, as $J_i$ spans two periods, $\|P_i-P_{k_m}\|_{J_i}=\sqrt2\,\|P_i-P_{k_m}\|_\mathrm{per}$; telescoping \eqref{eq:phaseoverlap} then shows that
        \begin{equation*}
        \varepsilon_m\|h_m\|_{lT+J}
        =\|W-P_{k_m}\|_{J_i}
        \le d_i+\sqrt{2}\sum_{s=\min(i,k_m)}^{\max(i,k_m)-1}(d_s+d_{s+1}),
        \end{equation*}
        and substituting $d_s\le\varepsilon_m e^{\gamma T|s-k_m|}$ before summing the geometric series implies, with $C$ depending only on $\gamma$ and $T$, that
        \begin{equation}\label{eq:shifted-error}
            \|h_m\|_{lT+J}\le Ce^{\gamma T|l|}
            \quad\text{for }l\in\mathbb Z,\ k_m-l\ge j_0.
        \end{equation}

        \medskip\noindent\emph{The limiting Jacobi field.}\enspace On each bounded interval $D'$, the estimate \eqref{eq:shifted-error} bounds $\|h_m\|_{D'}$ uniformly for large $m$, where both $\tau_{x_{k_m}}W$ and $P_{k_m}$ are uniformly bounded above and away from zero; dividing \eqref{eq:section-stability} by $\varepsilon_m$ on $0\in D\Subset D'$ shows that
        \begin{equation*}
        \|h_m\|_{C^k(D\times\Sigma)}\le C_k\|h_m\|_{D'}.
        \end{equation*}
        Along a diagonal subsequence, $h_m\to h$ and $\tau_{x_{k_m}}W=P_{k_m}+\varepsilon_m h_m\to P_*$ smoothly on compact sets, and by \eqref{eq:lift-difference} with $n(p-1)=2$ the potential in the difference equation for $\rho^{-n}h_m$ satisfies
        \begin{equation*}
        4n^2p\,\rho^{-2}\int_0^1(P_{k_m}+t\varepsilon_m h_m)^{p-1}\dd t
        \to 4n^2p(\rho^{-n}P_*)^{p-1}
        \end{equation*}
        locally uniformly off the origin, ensuring that
        \begin{equation*}
        \left(-\Delta_{\HH}-4n^2p(\rho^{-n}P_*)^{p-1}\right)(\rho^{-n}h)=0
        \quad\text{in }\HH^n\setminus\{0\}.
        \end{equation*}
        Holding for every $l\in\mathbb Z$, the $L^2$ bound $\|h\|_{lT+J}\le C e^{\gamma T|l|}$ combines with \eqref{eq:section-stability} on $lT+\frac12 J$ and passage to the limit in \eqref{eq:normalized-phase} to show that
        \begin{equation*}
        |h(x,\eta)|\le C'e^{\gamma|x|},\quad \|h\|_J=1,\quad
        \int_{J\times\Sigma}h\,\partial_x P_*\dd x\dd S=0,
        \end{equation*}
        which places $h$ in $\mathscr J_{P_*}$ by Theorem~\ref{thm:linearized} in view of $\gamma<\sigma_P=\sigma_{P_*}$.

        \medskip\noindent\emph{The Hamiltonian constraint.}\enspace Evaluating at $x=0$, we deduce from \eqref{eq:pohozaev-flux} and \eqref{eq:flux-energy} that
        \begin{equation*}
        H(P_{k_m}+\varepsilon_m h_m)=E=H(P_{k_m}),
        \end{equation*}
        where $H(Y)=\mathscr H_1(\rho^{-n}Y)$ depends smoothly on positive $C^1$ section data at $x=0$ by \eqref{eq:flux-energy}. When $H_c<E<0$, convergence in $C^1$ at $x=0$ implies that
        \begin{equation*}
        DH_{P_*}[h]=\lim_{m\to\infty}
        \frac{H(P_{k_m}+\varepsilon_m h_m)-H(P_{k_m})}{\varepsilon_m}=0.
        \end{equation*}
        By \eqref{eq:energy-kernel}, $h$ is a multiple of $\partial_xP_*$. Being orthogonal to $\partial_xP_*$, it must vanish, contradicting $\|h\|_J=1$.

        When $E=H_c$, we have $P_{k_m}=P_*=V$. Although $h_m$ need not be $U(n)$-invariant, both the Pohozaev flux and $V$ are invariant. Averaging over $U(n)$ and using \eqref{eq:first-variation} with $V_x=0$, we obtain
        \begin{equation*}
        DH_V[Y]=DH_V[\Pi_UY]=0
        \end{equation*}
        for every smooth $Y$, in particular for $Y=h_m$. Applying Taylor's formula at $V$ and using the $C^1$ convergence of $h_m$ to $h$ near $x=0$, we find
        \begin{equation*}
        0=\lim_{m\to\infty}
        \frac{2\left(H(V+\varepsilon_m h_m)-H(V)\right)}{\varepsilon_m^2}
        =D^2H_V[h,h],
        \end{equation*}
        which for $h=\phi_c(b_1\cos(\nu_c x)+b_2\sin(\nu_c x))\in\mathscr J_V$ reduces via \eqref{eq:stationary-hessian} to $0=\nu_c^2(b_1^2+b_2^2)$ and again implies $h=0$, contradicting $\|h\|_J=1$.
    \end{proof}

    \begin{proof}[Proof of Theorem~\ref{thm:local}]
        Fix $0<\gamma<\sigma_P$. By Lemma~\ref{lem:phase} and \eqref{eq:phaseoverlap}, $\sum_{j\ge j_0}\|P_{j+1}-P_j\|_\mathrm{per}<\infty$, so $(P_j)$ is Cauchy in $L^2([0,T]\times\Sigma)$. By compactness of $\mathcal O(P)$ in $C^\infty$, every subsequence has a further subsequence converging smoothly to the same $L^2$ limit $P_\infty\in\mathcal O(P)$. Thus the whole sequence converges smoothly to $P_\infty$. Summing the estimates in \eqref{eq:phaseoverlap} from $j$ to infinity, we obtain
        \begin{equation*}
        \|W-P_\infty\|_{J_j}
        \le d_j+\sqrt2\sum_{i=j}^\infty(d_i+d_{i+1})
        \le Ce^{-\gamma jT}\quad\text{for }j\ge j_0.
        \end{equation*}
        Membership $P_\infty\in\mathcal O(P)$ makes $u_\infty=\rho^{-n}P_\infty$ a global singular solution of energy $E$, and for any compact set $K\Subset\HH^n\setminus\{0\}$ we choose bounded intervals $0\in D\Subset D'$ with $2\log\rho(K)\subset D$, for which $2\log r+D'$ intersects only boundedly many intervals $J_j$, each with $-jT=2\log r+O_{D',T}(1)$; combining the dilation identity
        \begin{equation*}
        u_r-(u_\infty)_r=\rho^{-n}\tau_{2\log r}(W-P_\infty)
        \end{equation*}
        from \eqref{eq:dilation-translation} with \eqref{eq:section-stability} then shows that
        \begin{equation*}
        \|u_r-(u_\infty)_r\|_{C^k(K)}
        \le C_k\|W-P_\infty\|_{2\log r+D'}\le C'_kr^{2\gamma},
        \end{equation*}
        proving \eqref{eq:rate} with $\beta=2\gamma$, and specializing to $K=\Sigma$ with $\inf P_\infty>0$ implies \eqref{eq:local-asymptotic}.

        For uniqueness, suppose that $u/\widetilde u\to1$ at $0$ for another global singular solution $\widetilde u$. By Theorem~\ref{thm:classification}, $\widetilde P=\rho^n\widetilde u$ is bounded and has a positive period $\widetilde T$. Thus $W-\widetilde P=\widetilde P(u/\widetilde u-1)\to0$ uniformly on $\Sigma$ as $x\to-\infty$. By periodicity,
        \begin{equation*}
        \tau_{-j\widetilde T}W\to\widetilde P
        \quad\text{locally uniformly as }j\to\infty,
        \end{equation*}
        whence $\widetilde P\in\mathcal O(P)$. In particular, $\widetilde P-P_\infty$ is $T$-periodic. As it tends to zero when $x\to-\infty$, it vanishes identically.
    \end{proof}

    \begin{corollary}
        Let $u$ solve \eqref{eq:cr-yamabe} in $B_R\setminus\{0\}$ and put $S(z,t)=(z,-t)$. The singularity at $0$ is removable if and only if $\mathscr H(u)=0$. If the singularity is nonremovable, then there exists $\beta>0$ such that
        \begin{equation*}
        \|u_r-u_r\circ S\|_{C^k(K)}
        +\left\|\frac{u_r\circ S}{u_r}-1\right\|_{C^k(K)}
        \le C_kr^\beta
        \quad\text{for }0<r<r_0(K)
        \end{equation*}
        for every compact $K\Subset\HH^n\setminus\{0\}$ and every integer $k\ge0$, including when $K$ intersects the vertical axis $\{z=0\}$. Here $C_k$ depends only on $u,\beta,K$ and $k$. At a removable singularity the left-hand side is $O(r^2)$ as $r\downarrow0$.
    \end{corollary}
    \begin{proof}
        If the singularity at $0$ is removable, the divergence theorem gives
        $\mathscr H(u)=0$. Since
        \begin{equation*}
          u(rz,r^2t)-u(rz,-r^2t)
          =r^2t\int_{-1}^1u_t(rz,sr^2t)\dd s,
        \end{equation*}
        smoothness of $u$ near $0$ gives an $O(r^2)$ bound in $C^k(K)$.
        As $u(rz,r^2t)\to u(0)>0$ smoothly on $K$, the same bound
        holds for the relative difference.

        Conversely, at a nonremovable singularity Theorem~\ref{thm:local} ensures $\mathscr H(u)=E\in[H_c,0)$ together with \eqref{eq:rate} on $K\cup S(K)$, and combining $u_\infty\circ S=u_\infty$ from Theorem~\ref{thm:global-symmetry} with \eqref{eq:rate} implies $\|u_r-u_r\circ S\|_{C^k(K)}=O(r^\beta)$; uniform positivity and $C^k(K)$ boundedness of $u_r$ from \eqref{eq:two-sided} and \eqref{eq:section-bounds} bound $1/u_r$ in $C^k(K)$ as well, implying the quotient estimate.
    \end{proof}

    \begin{remark}
        A local singular solution in $B_1\setminus\{0\}$ need not be $U(n)$-invariant, nor can the convergence exponent $\beta$ in \eqref{eq:rate} exceed $1$ in general: letting $u_*=\rho^{-n}V$ denote the stationary global singular solution, fix $\eta=(e_1,0)\in\HH^n$ and apply the CR Kelvin transform \eqref{eq:kelvin} to the translated solution $\xi\mapsto u_*(\eta^{-1}\circ\xi)$ by setting
        \begin{equation*}
        u_{\mathrm{loc}}(\xi)=\rho(\xi)^{-2n}u_*\left(\eta^{-1}\circ\iota(\xi)\right)
        \quad\text{for }0<\rho(\xi)<1.
        \end{equation*}
        Vanishing of $\eta^{-1}\circ\iota(\xi)$ solely at $\iota(\eta)=(-e_1,0)\in\partial B_1$ makes $u_{\mathrm{loc}}$ a smooth positive solution of \eqref{eq:cr-yamabe} on $B_1\setminus\{0\}$, and combining $\iota\circ\delta_r=\delta_{1/r}\circ\iota$ with homogeneity and the evenness of $V$ shows that
        \begin{equation*}
        r^n u_{\mathrm{loc}}(\delta_r\zeta)
        =u_*\left((\delta_r\eta)^{-1}\circ\iota(\zeta)\right)
        \to u_*(\iota(\zeta))=u_*(\zeta)
        \quad\text{for }\zeta\in\Sigma
        \end{equation*}
        uniformly as $r\downarrow0$. Thus $u_{\mathrm{loc}}/u_*\to1$ at the origin. At the points $(\pm re_1,0)$ with $0<r<1$, we have $\eta^{-1}\circ\iota(\pm re_1,0)=\left(-(1\pm r^{-1})e_1,0\right)$. By homogeneity of $u_*$,
        \begin{equation*}
        r^n\left(u_{\mathrm{loc}}(-re_1,0)-u_{\mathrm{loc}}(re_1,0)\right)
        =V(0)\left((1-r)^{-n}-(1+r)^{-n}\right)=2nV(0)r+O(r^3).
        \end{equation*}
        As $2nV(0)>0$, $u_{\mathrm{loc}}$ is not $U(n)$-invariant. Every Fowler solution takes equal values at $(\pm re_1,0)$, so \eqref{eq:rate} with $\beta>1$ would imply $r^n(u_{\mathrm{loc}}(-re_1,0)-u_{\mathrm{loc}}(re_1,0))=O(r^\beta)=o(r)$, a contradiction.
    \end{remark}

    \appendix

    \section{An alternative proof of the classification of entire solutions}\label{app:entire}

    As in Jungang Li \cite[Propositions~6.2 and~7.5]{Li26}, we use the isolation of bubbles to prove that every positive entire solution of \eqref{eq:cr-yamabe} is a Jerison--Lee bubble; neither Corollary~\ref{isolation} nor the rescaling leading to \eqref{eq:blowup-limit} in Section~\ref{sec:entire} uses this classification.

    Given a positive entire solution $u$, let $U$ be a smooth positive extension to $\Omega$ with continuous trace $u$ satisfying $\cL_\Omega U=n^2U^p$ and $\partial\bar\partial\log U\ge0$, as constructed via Lemma~\ref{caps} and Proposition~\ref{extension} with $\kappa=4n^2$, and set
    \begin{equation*}
    \widehat B_R(\xi)=B_R(\xi)\times(0,R^2),\quad
    d_U=(\cD_\Omega\log U)|U_w|^2\ge0,\quad
    B_U(R)=\int_{\widehat B_R(0)}|U_w|^2\dd V.
    \end{equation*}
    Nonvanishing of $U_w$ from \eqref{normalmono} reduces the classification via Lemma~\ref{flat} to proving $d_U\equiv0$.

    \begin{lemma}\label{lem:vertical-defect}
        The estimates below hold for every positive entire solution $u$
        and every smooth positive extension $U$ satisfying the conditions
        stated above.
        For every $R>0$, one has $B_U(R)<\infty$ and
        \begin{equation}\label{eq:vertical-caccioppoli}
            \int_{\widehat B_R(0)}d_U\dd V\le C_n R^{-2}B_U(2R).
        \end{equation}
        Moreover, there exist constants $M>1$ and $\epsilon_0>0$ depending only on $n$ such that if $u$ is not a Jerison--Lee bubble and satisfies $u(0)=1$ and $\sup_{B_M}u\le 2^n$, then
        \begin{equation}\label{eq:vertical-lower}
            \int_{\widehat B_M(0)}d_U\dd V\ge\epsilon_0.
        \end{equation}
    \end{lemma}
    \begin{proof}
        Since $u$ is bounded on $B_{3R}(0)$, Lemma~\ref{regomega} and a finite covering give a uniform bound for $U_w$ on $\widehat B_{2R}(0)$. In particular, $B_U(2R)<\infty$. Choose a smooth cutoff $\chi_1$ supported in $\overline{\widehat B_2(0)}$ and equal to $1$ on $\widehat B_1(0)$. By \eqref{gammaomega}, the rescaled cutoff $\chi_R(\xi,s)=\chi_1(\delta_{1/R}\xi,s/R^2)$ satisfies $\Gamma_\Omega(\chi_R)\le C_nR^{-2}$. As $\mathcal JU_w=0$ in $\Omega$ by \eqref{derivjac}, applying Proposition~\ref{prop:square} with $h=U_w$ and $\chi=\chi_R$, we obtain
        \begin{equation*}
        \frac{p}{n+1}\int_{\widehat B_R(0)}d_U\dd V
        \le\int_\Omega\Gamma_\Omega(\chi_R)|U_w|^2\dd V
        \le C_nR^{-2}B_U(2R),
        \end{equation*}
        which proves \eqref{eq:vertical-caccioppoli}.

        If \eqref{eq:vertical-lower} failed, taking $M=j$ and $\epsilon_0=1/j$ would produce positive entire non-bubble solutions $u_j$ with extensions $U_j$ satisfying
        \begin{equation*}
        u_j(0)=1,\quad \sup_{B_j}u_j\le 2^n,\quad
        \int_{\widehat B_j(0)}d_{U_j}\dd V<\frac{1}{j}.
        \end{equation*}
        By Lemma~\ref{lem:interior-reg}, a subsequence of $u_j$ converges in $C^\infty_\mathrm{loc}(\HH^n)$ to a positive entire solution $u_\infty$ with $u_\infty(0)=1$. On each compact set $K\subset\HH^n$, Lemma~\ref{regomega} and a finite covering imply $0\le u_j-U_j(\cdot,s)\le C_Ks$ for all sufficiently small $s>0$ and large $j$. In particular, $U_j(0,s_0)\ge1/2$ at some fixed height $s_0>0$.

        By \eqref{eq:extension-upper}, the $U_j$ are locally uniformly bounded above in $\Omega$. Applying the interior Harnack inequality to $\cL_\Omega U_j=n^2U_j^{p-1}U_j$, we obtain a uniform positive lower bound on each compact subset of $\Omega$. By interior elliptic estimates we may pass to a further subsequence converging in $C^\infty_\mathrm{loc}(\Omega)$ to a positive solution $U_\infty$ of the interior equation in \eqref{siegeleq} with $\partial\bar\partial\log U_\infty\ge0$. Passing to the limit in the boundary estimate, we have $0\le u_\infty-U_\infty(\cdot,s)\le C_Ks$ on $K$, so $U_\infty$ has continuous trace $u_\infty$.

        For every fixed $R>0$, Fatou's lemma implies that
        \begin{equation*}
        0\le\int_{\widehat B_R(0)}d_{U_\infty}\dd V
        \le\liminf_{j\to\infty}\int_{\widehat B_R(0)}d_{U_j}\dd V=0,
        \end{equation*}
        whence $d_{U_\infty}\equiv0$ on $\Omega$. Since $(U_\infty)_w\ne0$ by \eqref{normalmono}, we have $\cD_\Omega\log U_\infty\equiv0$. By Lemma~\ref{flat}, $u_\infty$ is a bubble. Corollary~\ref{isolation} with $S_j=\emptyset$ now implies that $u_j$ is itself a bubble for all large $j$, a contradiction.
    \end{proof}

    \begin{proof}[Proof of the classification of entire solutions]
        Assuming first that $u$ is bounded and is not a bubble, \eqref{eq:vertical-caccioppoli} reduces the proof to verifying $\sup_{R>0}B_U(R)<\infty$; fixing $M>1$ and $\epsilon_0>0$ from Lemma~\ref{lem:vertical-defect} and adapting the local scale of Li, Liu and Ma \cite[(4.16)]{LLM26}, define
        \begin{equation*}
        \lambda(y)=u(y)^{-1/n},\quad
        r(\xi)=\min_{y\in\HH^n}\left(\lambda(y)+\frac{d_H(\xi,y)}{2M}\right).
        \end{equation*}
        Continuity in $y$ together with coercivity as $d_H(\xi,y)\to\infty$ ensures that the minimum is attained, with $\|u\|_\infty^{-1/n}\le r(\xi)\le\lambda(\xi)$ and $r$ being $1/(2M)$-Lipschitz with respect to $d_H$; in particular $\lambda(y)\ge r(\xi)-d_H(\xi,y)/(2M)\ge r(\xi)/2$ on $B_{r(\xi)/2}(\xi)$, bounding the boundary trace of the rescaled extension $U_{\xi,r(\xi)/2}$ by $1$ on $B_1(0)$, for which Lemma~\ref{regomega} implies that
        \begin{equation*}
        |U_w(\xi,s)|\le C_n
        \begin{cases}
            r(\xi)^{-n-2},&0<s\le c_0r(\xi)^2,\\
            s^{-(n+2)/2},&s>c_0r(\xi)^2.
        \end{cases}
        \end{equation*}
        Integrating first in $s$ with $r=r(\xi)$ and then over $B_R$ shows that
        \begin{gather}
        \int_0^\infty |U_w(\xi,s)|^2\dd s
        \le C_n\left(r^{-2n-4}\int_0^{c_0r^2}\dd s+
        \int_{c_0r^2}^\infty s^{-n-2}\dd s\right)
        \le C_n' r^{-Q},\notag\\
            B_U(R)\le C_n\int_{B_R}r(\xi)^{-Q}\dd\xi\le C_u R^Q .
        \label{eq:vertical-mass}
        \end{gather}

        To bound the integral in \eqref{eq:vertical-mass}, define the sublevel sets
        \begin{equation*}
        E_t=\{\xi\in B_R:r(\xi)<t\}\quad\text{for }t>0.
        \end{equation*}
        For each $\xi\in E_t$, choosing $q\in\HH^n$ attaining the minimum defining $r(\xi)$ ensures $\lambda(q)<t$, $d_H(\xi,q)<2Mt$ and, for every $y\in B_{M\lambda(q)}(q)$,
        \begin{equation*}
        \lambda(y)\ge\lambda(q)+\frac{d_H(\xi,q)-d_H(\xi,y)}{2M}
        \ge\lambda(q)-\frac{d_H(q,y)}{2M}\ge\frac{\lambda(q)}2,
        \end{equation*}
        from which, with $D=3M$,
        \begin{equation*}
        \sup_{B_{M\lambda(q)}(q)}u\le2^n u(q),\quad
        \widehat B_{M\lambda(q)}(q)\subset\widehat B_{Dt}(\xi).
        \end{equation*}
        Setting $T_{\eta,r}(\xi,s)=(\eta\circ\delta_r\xi,r^2s)$, it follows from \eqref{rescaleomega} and $Q=2n+2$ that
        \begin{gather*}
        \cD_\Omega\log U_{\eta,r}=r^2(\cD_\Omega\log U)\circ T_{\eta,r},\quad
        (U_{\eta,r})_w=r^{n+2}U_w\circ T_{\eta,r},\\
        d_{U_{\eta,r}}=r^{Q+4}d_U\circ T_{\eta,r},\quad T_{\eta,r}^*\dd V=r^{Q+2}\dd V.
        \end{gather*}
        Having non-bubble trace equal to $1$ at $0$ and bounded by $2^n$ on $B_M$, the rescaled extension $U_{q,\lambda(q)}$ satisfies the hypotheses of \eqref{eq:vertical-lower}, and changing variables shows that
        \begin{equation*}
        \int_{\widehat B_{Dt}(\xi)}d_U\dd V
        \ge\int_{\widehat B_{M\lambda(q)}(q)}d_U\dd V
        =\lambda(q)^{-2}\int_{\widehat B_M(0)}d_{U_{q,\lambda(q)}}\dd V
        \ge\epsilon_0\lambda(q)^{-2}>\epsilon_0 t^{-2}.
        \end{equation*}
        Whenever $0<t\le R/D$ and $\xi\in E_t$, one has $\widehat B_{Dt}(\xi)\subset\widehat B_{2R}(0)$, and Fubini's theorem implies that
        \begin{gather}
        \begin{aligned}
            \epsilon_0t^{-2}|E_t|
            &\le\int_{E_t}\int_{\widehat B_{Dt}(\xi)}d_U(\eta,s)\dd\eta\dd s\,\dd\xi\\
            &\le\int_{\widehat B_{2R}(0)}
            d_U(\eta,s)|E_t\cap B_{Dt}(\eta)|\dd\eta\dd s
            \le C_nt^Q\int_{\widehat B_{2R}(0)}d_U\dd V,
        \end{aligned}\notag\\
            |E_t|
            \le C_n t^{Q+2}\int_{\widehat B_{2R}(0)}d_U\dd V
            \quad\text{for }0<t\le R/D.
        \label{eq:small-scales}
        \end{gather}

        For $0<\epsilon<1/D$, the layer-cake representation shows that
        \begin{equation*}
        \int_{B_R}r(\xi)^{-Q}\dd\xi
        =Q\int_0^\infty t^{-Q-1}|E_t|\dd t
        \le(\epsilon R)^{-Q}|B_R|+Q\int_0^{\epsilon R}t^{-Q-1}|E_t|\dd t.
        \end{equation*}
        Combining \eqref{eq:vertical-mass} with \eqref{eq:small-scales} and then applying \eqref{eq:vertical-caccioppoli} at radius $2R$ implies that
        \begin{equation*}
        B_U(R)\le C_n\epsilon^{-Q}
        +C_n'\left(\int_0^{\epsilon R}t\dd t\right)\int_{\widehat B_{2R}(0)}d_U\dd V
        \le C_n\epsilon^{-Q}+C_1\epsilon^2 B_U(4R).
        \end{equation*}
        Choosing $\epsilon$ with $4^QC_1\epsilon^2\le1/2$, iterating $j$ times and inserting $B_U(4^jR)\le C_u(4^jR)^Q$ from \eqref{eq:vertical-mass} shows that
        \begin{equation*}
        B_U(R)\le C_n\epsilon^{-Q}\sum_{i=0}^{j-1}(C_1\epsilon^2)^i
        +C_u R^Q(4^QC_1\epsilon^2)^j,
        \end{equation*}
        and letting $j\to\infty$ we obtain $\sup_{R>0}B_U(R)\le 2C_n\epsilon^{-Q}$. Letting $R\to\infty$ in \eqref{eq:vertical-caccioppoli}, we conclude that $d_U\equiv0$. By \eqref{normalmono} and Lemma~\ref{flat}, $u$ is a bubble, a contradiction.

        Finally, suppose that $u(\xi_j)\to\infty$ along some sequence. Rescaling on $B_1(\xi_j)$ as in \eqref{eq:blowup-limit} and passing to a subsequence, we obtain
        \begin{equation*}
        u_j(\xi)=\mu_j^n u(y_j\circ\delta_{\mu_j}\xi)\to u_\infty(\xi)
        \quad\text{in }C^\infty_{\mathrm{loc}}(\HH^n),\quad
        \mu_j\to0,\quad u_\infty(0)=\sup_{\HH^n}u_\infty=1,
        \end{equation*}
        so $u_\infty$ is a bubble by the bounded case. Applying Corollary~\ref{isolation} with empty singular sets, we conclude that $u_j$ is a bubble for all large $j$, contradicting the unboundedness of $u$. Setting $\kappa=4n^2$ in \eqref{bubbles}, we recover \eqref{eq:jl-bubbles}.
    \end{proof}

    \section*{AI usage statement}
    The authors selected the overall approach and used GPT-6.2 Sol to assist with mathematical calculations, the development of proofs, and language editing. The authors reviewed, verified, and substantially revised all adopted material. They take full responsibility for the correctness and final content of this paper.

    \bigskip
    \begin{samepage}
        \noindent Yuxuan Liao\par
        \noindent School of Mathematical Sciences, Beijing Normal University\\
        Beijing 100875, China. \quad \textsf{Email: \href{mailto:yxliao@mail.bnu.edu.cn}{yxliao@mail.bnu.edu.cn}}\par
    \end{samepage}

    \medskip
    \begin{samepage}
        \noindent Ning Zhou\par
        \noindent Department of Mathematics and LPMC, Nankai University\\
        Tianjin 300071, China. \quad \textsf{Email: \href{mailto:zhouning@nankai.edu.cn}{zhouning@nankai.edu.cn}}\par
    \end{samepage}

\end{document}